\documentclass[12pt]{amsart}
\usepackage{amssymb,amsfonts,mathtools,bm,url}
\usepackage[thmtools-compat]{keytheorems}
\usepackage{geometry}
\usepackage{newpxtext}
\usepackage[
  colorlinks=true,
  linkcolor=magenta,
  citecolor=magenta,
  urlcolor=magenta
]{hyperref}
\usepackage[backend=bibtex,style=alphabetic,maxnames=99,maxalphanames=6,doi=false,url=false]{biblatex}
\usepackage[capitalize]{cleveref}
\usepackage{tikz-cd}
\declaretheorem[parent=section]{theorem}
\declaretheorem[sibling=theorem]{definition}
\declaretheorem[sibling=theorem]{lemma}
\declaretheorem[sibling=theorem]{proposition}
\declaretheorem[sibling=theorem]{corollary}
\declaretheorem[sibling=theorem,refname={Conjecture,Conjectures}]{conjecture}
\declaretheorem[sibling=theorem,style=remark]{remark}
\declaretheorem[sibling=theorem,style=remark]{example}

\newcommand{\Z}{{\mathbb{Z}}}
\newcommand{\Q}{{\mathbb{Q}}}
\newcommand{\R}{{\mathbb{R}}}
\newcommand{\C}{{\mathbb{C}}}
\newcommand{\M}{\mathsf{M}}

\DeclareMathOperator{\ind}{in}
\DeclareMathOperator{\Loop}{Loop}
\DeclareMathOperator{\rk}{rk}
\DeclareMathOperator{\relint}{relint}
\DeclareMathOperator{\spn}{span}
\DeclareMathOperator{\rec}{rec}
\DeclareMathOperator{\OS}{OS}
\DeclareMathOperator{\Res}{Res}
\DeclareMathOperator{\sgn}{sgn}
\newcommand{\rOS}{\overline{\OS}}

\title{Positivity of the \(g\)-polynomial}
\author{Yiyu Wang}
\address{Department of Mathematics, The Ohio State University, 231 W. 18th Ave., Columbus, OH 43210}
\email{wang.20315@osu.edu}
\date{December 31, 2026}

\begin{document}
\begin{abstract}
  We prove Speyer's conjecture on the nonnegativity of the coefficients of the \(g\)-polynomial for arbitrary matroids. We reduce the conjecture to a topological vanishing statement for the product of the Bergman fans of the matroid and its dual, by applying Grothendieck weights on the permutohedral variety to the tautological classes of matroids defined by Berget, Eur, Spink, and Tseng. For matroids realizable over a field of arbitrary characteristic, we prove this statement by a Bochner-type argument together with an analogue of Kodaira's lemma, which we call the weak Kodaira decomposition. In the general case, we deduce it from a partition theorem for the Orlik--Solomon algebra.
\end{abstract}
\maketitle
\setcounter{tocdepth}{1}
\tableofcontents

\section{Introduction}
\subsection{Main results}
Let \(n\) be a positive integer, and let \(E=[n]=\{1,2,\ldots,n\}\). Let \(\R^E=\R^n\) be the vector space of functions from \(E\) to \(\R\). Let \(e_i\) be the standard basis for \(\R^n\). For \(S\subset E\), let \(e_S=\sum_{i\in S}e_i\). We do not distinguish \(\{i\}\) from \(i\) in this paper.

Speyer \cite{speyer2009matroid} (see also \cite{fink2012kclasses}) introduced the following covaluative invariant of matroids, called the \emph{\(g\)-polynomial}. It is the unique covaluative polynomial that is invariant under series and parallel extensions, is multiplicative, vanishes for matroids with loops or coloops, and satisfies \(g_{\mathsf{U}_{1,2}}(t)=t\); see \cite[Theorem~9.15]{ferroni2024valuative} for the uniqueness. We exclude series extensions at loops and parallel extensions at coloops. For example, for uniform matroids \cite[Proposition~10.1]{speyer2009matroid},
\[
  g_{\mathsf{U}_{r,n}}(t)=\sum_{i=1}^{\min\{r,n-r\}}\frac{(n-i-1)!}{(r-i)!(n-r-i)!(i-1)!}t^i.
\]

The main purpose of this paper is to prove Speyer's conjecture on the positivity of the \(g\)-polynomial in full generality.

\begin{theorem}[Speyer's conjecture {\cite[Conjecture~11.1]{speyer2006matroidarxiv}}; see also {\cite[Conjecture~1.2]{fink2024omega}}]\label{thm:Speyer-conjecture}
  For any matroid \(\M\), the coefficients of \(g_\M(t)\) are nonnegative.
\end{theorem}

Speyer introduced the \(g\)-polynomial with the goal of proving his \(f\)-vector conjecture, which we now recall.
Let \(\M\) be a matroid on \(E\). Its \emph{base polytope} \(P(\M)\) is the convex hull of the vectors
\[
  e_S,\qquad S\text{ is a basis of }\M.
\]

Speyer asked the following question in \cite{speyer2008tropical}. If we decompose the hypersimplex, that is, the base polytope of the uniform matroid \(\mathsf{U}_{r,n}\), into pieces each of which is the base polytope of a matroid, what is the upper bound on the \(f\)-vector of the decomposition? Such a decomposition is called a \emph{matroidal decomposition}.

Based on his computations with tropical linear spaces, Speyer conjectured the upper bound stated below, known as the \emph{\(f\)-vector conjecture}. It was shown in \cite{speyer2009matroid} that the \(f\)-vector conjecture is implied by \cref{thm:Speyer-conjecture}. Hence we obtain the following corollary.
\begin{corollary}[\(f\)-vector conjecture {\cite{speyer2008tropical}}]
  In any matroidal decomposition of \(P(\mathsf{U}_{r,n})\), the number of interior faces of dimension \(n-i\) is at most
  \[
    \frac{(n-i-1)!}{(r-i)!(n-r-i)!(i-1)!}.
  \]
\end{corollary}
Note that these numbers are exactly the coefficients of \(g_{\mathsf{U}_{r,n}}(t)\). Speyer also conjectured that equality holds simultaneously if and only if each maximal cell in the decomposition is a series-parallel matroid (i.e., a series-parallel extension of \(\mathsf{U}_{1,2}\)), which was proved by Speyer in \cite{speyer2008tropical,speyer2009matroid}.

We now recall earlier results on Speyer's conjecture. Speyer proved the conjecture for matroids realizable over a field of characteristic zero \cite[Proposition~3.3]{speyer2009matroid}. A crucial ingredient in Speyer's proof is the Kawamata--Viehweg vanishing theorem. Fink, Shaw, and Speyer \cite{fink2024omega} introduced the invariant \(\omega(\M)\), defined as the coefficient of \(t^{\rk\M}\) in \(g_\M(t)\). They showed that the nonnegativity of \(\omega\) for all matroids implies the conjecture for matroids \(\M\) such that \(\M/F\) is connected for every proper flat \(F\) of \(\M\) \cite[Theorem~1.5]{fink2024omega}. The nonnegativity of \(\omega\) was subsequently proved by Berget and Fink \cite[Theorem~E]{berget2025externalactivitycomplexpair}, and a different proof was given by Eur, Fink, and Larson \cite[Corollary~1.2]{eur2025vanishingtheoremscombinatorialgeometries}. These results also imply the conjecture for matroids of rank at most three \cite[Corollary~5.39]{larson2026aspects}. Other cases of the conjecture were established by Ferroni and Schr\"oter for sparse paving matroids \cite[Theorem~9.21]{ferroni2024valuative}, by the author for paving matroids \cite{wang2026paving}, and by Gao and Xie for split matroids \cite{gao2026nonnegativity}.

The rest of the introduction outlines the proof. In \crefrange{subsec:intro-topology}{subsec:intro-bochner}, we reduce \cref{thm:Speyer-conjecture} to a topological vanishing statement, \cref{thm:topology-vanishing-additive-map}. We then explain how to prove this statement, for realizable matroids in \cref{subsec:intro-realizable} and for arbitrary matroids in \cref{subsec:intro-general}.

\subsection{From positivity of the \texorpdfstring{\(g\)}{g}-polynomial to a topological vanishing statement}\label{subsec:intro-topology}
Since \(g_{\M_1\oplus \M_2}=g_{\M_1}g_{\M_2}\), it suffices to prove nonnegativity for connected matroids. The case of rank less than \(2\) is trivial.

Quite surprisingly, the proof is mainly about a topological vanishing statement for the Bergman fan. To see the connection between the \(g\)-polynomial and the topology of the Bergman fan, we need to introduce two more ingredients: the tautological classes of matroids, developed in \cite{BergetEurSpinkTseng2023}, and Grothendieck weights on the permutohedral variety, developed in \cite{wang2026grothendieckweights}.

Suppose \(\M\) is a loopless and coloopless matroid of rank \(r\) on \(E=[n]\), and let \(X_E\) be the permutohedral variety. When \(\M\) is realized by a subspace \(L\subseteq \C^n\), the \emph{tautological subbundle} \(\mathcal{S}_L\) of \(L\) is a torus-equivariant vector bundle on \(X_E\) whose fiber at the identity is \(L\). Similarly, the \emph{tautological quotient bundle} \(\mathcal{Q}_L\) of \(L\) is a torus-equivariant vector bundle on \(X_E\) whose fiber at the identity is \(\C^n/L\).

When \(\M\) is not realizable, there is no actual vector bundle, but the definitions of the \(K\)-classes \(\mathcal{S}_\M=[\mathcal{S}_L]\) and \(\mathcal{Q}_\M=[\mathcal{Q}_L]\) extend to all matroids. They are called the \emph{tautological classes} of \(\M\).

Combining \cite[Theorem~6.5]{fink2012kclasses} with \cite[Section~10.5]{BergetEurSpinkTseng2023}, we have the following expression for \(g_\M\):
\[
  g_{\M}(t)=(-1)^c \chi(X_E; \lambda_{-1-t}\mathcal{S}_\M \lambda_{-1}\mathcal{Q}_\M^\vee).
\]
Here \(c\) is the number of connected components of \(\M\).

Grothendieck weights on the permutohedral variety offer a way of rewriting the \(K\)-theoretic Euler characteristic as a topological Euler characteristic. We leave the details to \cref{sec:topological-reduction,sec:symmetric-model}. As a result, Speyer's conjecture follows from the theorem below. Write \(N=\Z^E/\Z \mathbf{1}\) and \(N_\R=N\otimes \R\), and let
\[
  \mu:N_\R\oplus N_\R\to N_\R, \qquad \mu(x,y)=x+y
\]
be the additive map. Moreover, for any proper \(S\subset E\), let \(C_S\) be the cone generated by \(\bar{e}_i\in N_\R\), \(i\in S\), where \(\bar{e}_i\) is the image of \(e_i\) in \(N_\R\). We also write
\[
  \partial C_S=\bigcup_{i\in S} C_{S\setminus i}.
\]

\begin{theorem}[see \cref{cor:X_S-vanishing}]\label{thm:intro-X_S-vanishing}
  Let \(\M\) be a connected matroid of rank at least \(2\), and let \(w\in N_\R\) be a sufficiently generic vector.
  For any nonempty proper \(S\subset E\),
  \[
    H_i((|\Sigma_\M|\times |\Sigma_{\M^*}|)\cap \mu^{-1}(C_S-w),(|\Sigma_\M|\times |\Sigma_{\M^*}|)\cap \mu^{-1}(\partial C_S-w);\Q)=0
  \]
  for all \(i\neq |S|-1\).
\end{theorem}

This homological vanishing statement gives us the desired sign. Indeed, writing \((X_S,\partial X_S)\) for the pair of spaces above, we have
\begin{align*}
  g_\M(t)&=\sum_{\varnothing\neq S\subsetneq E}(-1)^{|S|-1}\chi(X_S,\partial X_S) \,t^{|S|}\\
  &=\sum_{\varnothing\neq S\subsetneq E}\dim_\Q H_{|S|-1}(X_S,\partial X_S;\Q) \,t^{|S|}.
\end{align*}

\subsection{Reducing to a local vanishing statement}
The vanishing above degree \(|S|-1\) is relatively easy: the pair of spaces has a polyhedral complex structure whose cells have dimension at most \(|S|-1\); see \cref{lem:X_S-dimension}.

To deal with the pair of spaces, we prove the following local-to-global vanishing theorem, which we believe is of independent interest. We use the convention that \(\widetilde{H}_{-1}(\varnothing;\Q)=\Q\).

\begin{theorem}[name={Local-to-global vanishing}, store=thm:local-to-global]\label{thm:local-to-global}
  Suppose \(\Sigma\) is a fan in the ambient vector space \(V\). Let \(\phi:V\to W\) be a linear map.
  For any given integer \(s\geq 1\), the following statements are equivalent.
  \begin{enumerate}
    \item For any pointed polyhedral cone \(K\subset W\),
      \[\widetilde{H}_j\bigl(\Sigma\setminus \phi^{-1}(K);\Q\bigr)=0\qquad \text{for all } j<s-1.\]
    \item For any pointed \emph{full-dimensional} polyhedron \(Q\subset W\),
      \[
        H_j\bigl(\Sigma\cap \phi^{-1}(Q),\Sigma\cap \phi^{-1}(\partial Q);\Q\bigr)=0 \qquad \text{for all } j<s.
      \]
    \item For any pointed polyhedron \(Q\subset W\), if \(k=\operatorname{codim}_W Q\),
      \[
        H_j\bigl(\Sigma\cap \phi^{-1}(Q),\Sigma\cap \phi^{-1}(\partial Q);\Q\bigr)=0 \qquad \text{for all } j<s-k.
      \]
  \end{enumerate}
  Here \(\partial Q\) is the relative boundary of \(Q\), or the union of all proper faces of \(Q\).
\end{theorem}

This step is an elementary chain-level comparison, but it allows us to deal only with pointed polyhedral cones. We call a statement like (1) a \emph{local vanishing} statement.

\subsection{Local vanishing as an analogue of Artin vanishing}
The local vanishing statement is certainly not true for an arbitrary fan. To prove the local vanishing statement, we note that \(\phi^{-1}(K)\) can be realized as the zero set of a nonnegative piecewise linear convex function. Thus this is an Artin-type vanishing statement for tropical fans.

This analogy can be made precise. Suppose \(D\) is a simple normal crossing divisor on a \(d\)-dimensional smooth projective variety \(X\). Just as the convex function labels each ray as ``zero'' or ``positive'', we fix an ample divisor \(L\) and suppose that
\[
  L=\sum_{i=1}^m b_i[D_i],\qquad b_i\geq 0,
\]
where the \(D_i\) are the irreducible components of \(D\). Let \(A\) be the support of \(L\), and denote the \emph{dual complex} of \(A\) by \(\Delta(A)\). Since \(L\) is ample, \(X\setminus A\) is affine, and Artin vanishing gives
\[
  H^p(X\setminus A;\Q)=0\qquad \text{for all }p>d.
\]

To restate the vanishing as a combinatorial statement, recall that the top row of Deligne's weight spectral sequence gives a canonical isomorphism
\[
  \operatorname{Gr}_{2d}^WH^{2d-i}(X\setminus A;\Q)\cong \widetilde{H}_{i-1}(\Delta(A);\Q)
\]
of rational vector spaces; see \cite[Theorem~3.1]{hacking2008homology} and \cite[Theorem~4.4]{payne2013boundary}. Here \(\widetilde{H}\) denotes reduced homology. The Artin vanishing above gives
\[
  \widetilde{H}_{i-1}(\Delta(A);\Q)=0\qquad\text{for all }i<d.
\]

Our local vanishing statement for tropical fans is an exact analogue. Indeed, for any nonnegative piecewise linear (strictly) convex function \(b\), we may write
\[
  [b]=\sum_{\rho\in \Sigma(1)}b(u_\rho)x_\rho,
\]
where \(u_\rho\) is the primitive generator of the ray \(\rho\). The dual complex of \(A\) here is simply the subcomplex of the spherical complex of \(\Sigma\) generated by the positive rays.

In fact, this approach has already been pursued by Hiatt, Simpson, Wang, and Wu \cite{hiatt2026topology}. Their main local result \cite[Theorem~1.2]{hiatt2026topology} is exactly a local vanishing statement, and its proof uses precisely the Artin vanishing theorem. In particular, they prove the local vanishing statement for Bergman fans of matroids realizable over \(\C\), in the case of a halfspace cut out by a linear functional that does not vanish on any ray of the fan \cite[Corollary~1.3]{hiatt2026topology}.

\subsection{A Bochner-type argument}\label{subsec:intro-bochner}
To the best of our knowledge, the following method is new, although it originates from several classical ideas.

In classical complex geometry, the Artin vanishing theorem can be deduced from the Kodaira--Akizuki--Nakano (KAN for short) vanishing theorem. The proof of the KAN vanishing theorem uses a Bochner-type technique on differential forms. More specifically, the key identities are the K\"ahler identities and the Cartan identity; see \cite[Chapter~VII]{demailly2012complex}.

It is unclear how to carry out such a Bochner-type argument directly on tropical fans. There is no suitable model of ``differential forms'' on a tropical fan, even in the case of the Bergman fan. However, instead of differential forms, the Deligne--Morgan algebra \cite{deligne1971hodge,morgan1978algebraic} provides another way. Roughly speaking, the first page of Deligne's weight spectral sequence can be used to construct a cdga (commutative differential graded algebra) that carries the information of the rational homotopy type, with differential given by the Gysin maps. The advantage of the Deligne--Morgan algebra is that we can use Hodge theory. The K\"ahler package for Bergman fans is one of the most important ingredients in the proof of the Heron--Rota--Welsh conjecture in \cite{adiprasito2018hodge}.

The idea discussed above suggests that one should prove the vanishing directly on the \(E_1\) page of Deligne's weight spectral sequence. In the tropical setting, we replace the cohomology groups of the boundary strata by the Chow rings of the star fans. Note that \(A^0\) is just the coefficient field; hence (the dual of) the top row in the weight spectral sequence
\[
  C_0^i=\bigoplus_{\sigma\in \Sigma_+(i)}A^0(\Sigma^\sigma)
\]
with differential provided by the restriction maps is exactly the augmented cellular cochain complex for the spherical complex of \(\Sigma_+\) (here \(\Sigma_+\) is the full subfan generated by the positive rays), whose cohomology directly computes the desired reduced cohomology.

In the proof, only the degree one part of the Hodge--Riemann relations is used. In \cite{ross2023lorentzian}, fans with degree one Hodge--Riemann relations are called \emph{Lorentzian fans}. See \cref{subsec:lorentzian-fans} for more details. The Hodge--Riemann relations provide an appropriate inner product on the cochain complex, so that we can define harmonic representatives and prove the K\"ahler identities and the Cartan identity (\cref{lem:adjoint-relation,lem:Cartan-identity}).

This method is enough to prove the local vanishing statement in the case where \(\phi^{-1}(K)\) is the zero set of a nonnegative piecewise linear \emph{strictly convex} function. In other words, we need ampleness to make sure that the spectral argument gives us a \emph{strictly positive} gap.

On the other hand, our method can be used to prove an injectivity theorem, which reduces the case of an arbitrary pointed polyhedral cone to that of the trivial cone \(\{0\}\).

\begin{theorem}[store=thm:kernel-injection]\label{thm:kernel-injection}
  Suppose \(\Sigma\) is a Lorentzian \(d\)-fan in the ambient vector space \(V\). Let \(\phi:V\to W\) be a linear map, and let \(K\subset W\) be a pointed polyhedral cone. Then the inclusion map \(\Sigma\setminus \phi^{-1}(K)\hookrightarrow \Sigma\setminus \ker\phi\) induces an injection
  \[
    \widetilde{H}_j\bigl(\Sigma\setminus\phi^{-1}(K);\Q\bigr) \hookrightarrow \widetilde{H}_j(\Sigma\setminus\ker\phi;\Q)
  \]
  for every \(j\).
\end{theorem}

Combining \cref{thm:local-to-global,thm:kernel-injection}, the vanishing statement in \cref{thm:intro-X_S-vanishing}, and hence Speyer's conjecture, is reduced to the following topological statement.

\begin{theorem}[store=thm:topology-vanishing-additive-map]\label{thm:topology-vanishing-additive-map}
  Let \(\M\) be a connected matroid of rank \(r\geq 2\) on \(E=[n]\). Then
  \[
    \widetilde{H}_j\bigl((\Sigma_\M\times \Sigma_{\M^*})\setminus \ker \mu;\Q\bigr)=0\qquad\text{for all }j<n-3.
  \]
  Here \(\mu:N_\R\times N_\R\to N_\R\) is the additive map \(\mu(x,y)=x+y\).
\end{theorem}

We prove \cref{thm:topology-vanishing-additive-map} for realizable matroids in \cref{part:realizable}, and for arbitrary matroids in \cref{part:general}. The two proofs are outlined in the next two subsections.

\subsection{The realizable case: the weak Kodaira decomposition}\label{subsec:intro-realizable}
Recall that the harmonic argument proves the local vanishing statement only under an ampleness assumption. This is, however, not the case in the application to Speyer's conjecture: the divisor arising there is merely big and nef, and not ample in general.

In classical algebraic geometry, the big and nef generalization of Kodaira vanishing is Kawamata--Viehweg vanishing, and a key ingredient in its proof is Kodaira's lemma on big divisors, which asserts that any big and nef divisor can be numerically decomposed into an ample divisor plus an effective divisor. The situation here is the same.

\begin{definition}[store=def:wkd]\label{def:wkd}
  For a quasi-projective marked tropical \(d\)-fan \(\Sigma\) and any \(B\in A^1_\R(\Sigma)\), we say that the \emph{weak Kodaira decomposition} (or WKD) holds for \(B\) if there is a quasi-projective subdivision \(\pi:\Sigma'\to \Sigma\) such that
  \[
    \pi^* B=A+D+F, \qquad A,D,F \in A^1_\R(\Sigma'),
  \]
  where \(A\) is ample,
  \[
    D=\sum_{\rho\in \Sigma'(1)}c_\rho x_\rho, \qquad c_\rho\geq 0,
  \]
  and \(F\cap[\Sigma']\geq 0\), i.e.,
  \[
    \deg(Fx_\tau)\geq 0 \qquad\text{for every }\tau\in \Sigma'(d-1).
  \]
\end{definition}

We use the word ``weak'' because we need two components, \(D\) and \(F\). They handle the boundary part and the interior part of an imaginary effective divisor, respectively.

\begin{theorem}[name={Local vanishing}, store=thm:local-vanishing]\label{thm:local-vanishing}
  Suppose \(\Sigma\) is a Lorentzian \(d\)-fan, and \(b\geq0\) is a PL convex function on the ambient space that is linear on each cone of \(\Sigma\). If WKD holds for \([b]\), then
  \[
    H_i(\Sigma,\Sigma\setminus\{b=0\};\Q)=0 \qquad\text{for all }i<d.
  \]
  Equivalently,
  \[
    \widetilde{H}_i(\Sigma\cap \mathbb{S}\cap\{b>0\};\Q)=0 \qquad \text{for all }i<d-1.
  \]
  Here \(\mathbb{S}\) is the unit sphere.
\end{theorem}

Unfortunately, the author is not able to prove that WKD holds for arbitrary Bergman fans, but only for Bergman fans of matroids realizable over some field, not necessarily of characteristic \(0\).

\begin{theorem}[store=thm:wkd-realizable]\label{thm:wkd-realizable}
  Let \(\M\) be a loopless matroid of rank \(r\) on \(E=[n]\), realized by \(L\subseteq \Bbbk^n\). Let \(\Sigma\) be a rational quasi-projective subdivision of \(\Sigma_\M\). Let \(b\) be a nonnegative convex PL function on \(N_\R\) that is linear on each cone of \(\Sigma\). If \(\deg_\Sigma([b]^{r-1})>0\), then WKD holds for \([b]\).
\end{theorem}

We call a tropical divisor \(B\) on a tropical \(d\)-fan \(\Sigma\) \emph{big and nef} if \(B\) is nef in the sense of \cite{adiprasito2018hodge} (see also \cref{subsec:tropical-divisors}) and \(\deg_\Sigma(B^d)>0\). We conjecture that \cref{thm:wkd-realizable} extends to arbitrary Bergman fans, in the following form.

\begin{conjecture}[store=conj:wkd]\label{conj:wkd}
  For any loopless matroid \(\M\), WKD holds for any rational quasi-projective subdivision of \(\Sigma_\M\) and any big and nef divisor \(B\) on it.
\end{conjecture}

\begin{remark}\label{rmk:wkd-implies-speyer}
  Let \(\M\) be a connected matroid of rank at least \(2\), and write \(\Sigma_{\M,\M^*}\) for the conormal fan of \(\M\) defined in \cite{ardila2023lagrangian}. We will see in \cref{sec:wkd-implies-speyer} that the convex function controlling \(\ker \mu\) represents exactly the class \(\delta\in A^1(\Sigma_{\M,\M^*})\) of \cite{ardila2023lagrangian}.
  Thus, the weak Kodaira decomposition for \(\delta\) implies
  \[
    g_{\M}(t)\in \Z_{\geq 0}[t].
  \]
\end{remark}

The conormal fan of \(\M\) is a subdivision of \(\Sigma_\M\times \Sigma_{\M^*}\), whose support is also the support of another Bergman fan, namely that of the parallel connection of \(\M\) and \(\M^*\). Thus, when \(\M\) is realizable, \(\Sigma_{\M,\M^*}\) has the same support as the Bergman fan of a realizable matroid.

On the other hand, a remarkable identity of Ardila, Denham, and Huh \cite[Proposition~4.9]{ardila2023lagrangian} gives
\[
  \deg(\delta^{n-2})=\beta(\M),
\]
where \(\beta\) is Crapo's beta invariant \cite{crapo1967higher}. Since \(\M\) is connected, the right-hand side is positive. Thus \(\delta\) is big and nef.

In conclusion, combining \cref{thm:wkd-realizable,rmk:wkd-implies-speyer}, the WKD method proves Speyer's conjecture for all realizable matroids, and \cref{conj:wkd} would extend this proof to all matroids.

Since \cref{part:general} proves \cref{thm:topology-vanishing-additive-map} for all matroids, the proof of WKD in the realizable case, given in \cref{sec:wkd-realizable}, is logically not needed for \cref{thm:Speyer-conjecture}, and the reader may skip it. We include it because it is our original approach, and because we believe that the weak Kodaira decomposition is of independent interest.

\subsection{The general case: an Orlik--Solomon partition theorem}\label{subsec:intro-general}
Although WKD is not known for arbitrary Bergman fans, we have shown, without assuming WKD, that Speyer's conjecture is implied by \cref{thm:topology-vanishing-additive-map}. The main purpose of \cref{part:general} is to prove this theorem for arbitrary matroids. The proof in \cref{part:general} originates from an AI-generated proof obtained by Luis Ferroni. With the help of GPT-6.3~Astra, the author digested the proof and reorganized it in a very different way; see the AI disclosure below. The main idea nevertheless belongs to the AI-generated proof. The author claims no credit for the results of \cref{part:general}.

The starting point of the proof in the general case is that, although the harmonic argument does not complete the proof, it still shows that all harmonic cochains lie in the kernel of \(\delta\), the differential consisting of the Gysin maps.

Recall that in Deligne's weight spectral sequence, or more precisely in the Deligne--Morgan algebra, the kernel of the Gysin differential plays a very important role. Since the Gysin differential is exactly the differential of the \(E_1\) page, and since the term in question is the leftmost one in its row, taking the kernel amounts to passing to the \(E_2\) page, which is the top-weight part of the cohomology. When \(\M\) is realized by \(L\subseteq \C^n\), the top-weight part of the cohomology of the complement \(U_L\) of the complex hyperplane arrangement recovers the reduced Orlik--Solomon algebra \cite{orlik1980combinatorics,shapiro1993mixed}:
\[
  \operatorname{Gr}_{2i}^W H^i(U_L;\R)\cong \rOS^i(\M;\R).
\]

We prove in \cref{part:general} that, for a simplicial fan \(\Sigma\), the kernel of the Gysin differential, which we call the \emph{top-weight algebra} \(\Omega^\bullet(\Sigma)\), does not depend on the subdivision, and that it recovers the reduced Orlik--Solomon algebra for Bergman fans (\cref{thm:top-weight-algebra,thm:os-top-weight}).

The discussion above suggests that the space of harmonic cochains should embed into the top-weight algebra \(\Omega^\bullet(\Sigma)\), and that, for Bergman fans, there should be extra constraints on the image.

\begin{proposition}[store=prop:cohomology-to-ann]\label{prop:cohomology-to-ann}
  Let \(W\) be a real vector space equipped with a rational structure, and let \(\phi:N_\R\to W\) be a rational linear map. For every \(i\geq 1\), extension by zero of harmonic representatives gives an injection
  \[
    \widetilde{H}^{i-1}(\Sigma_\M\setminus \ker \phi;\R)\hookrightarrow \Omega^i(\Sigma_\M)\cong\rOS^i(\M;\R).
  \]
  Moreover, the image is annihilated by the image of \(\phi^*W^\vee\subseteq N_\R^\vee\) in \(\rOS^1(\M;\R)\).
\end{proposition}

Recall that the Orlik--Solomon algebra is defined by
\[
  \OS(\M;\Bbbk)=\frac{\bigwedge^\bullet(x_i\mid i\in E)}{\langle\partial x_C\mid C \text{ a circuit of }\M\rangle},
\]
where \(\partial\) is the boundary operator, and that \(\rOS^\bullet(\M)=\ker \partial\). Here \(x_S=\prod_{i\in S}x_i\) for \(S\subset E\).
To complete the proof in the general case, all we need is the following matroidal input.

\begin{theorem}[store=thm:OS-partition]\label{thm:OS-partition}
  Let \(\M\) be a loopless matroid on \(E=[n]\) with rank function \(\rk\). Let \(\Bbbk\) be any field, and let \(0\neq z\in \rOS^p(\M;\Bbbk)\). Define a partition \(\mathcal{P}_z\) by
  \[
    i\sim j\Longleftrightarrow (x_i-x_j) z= 0.
  \]
  Then each block of \(\mathcal{P}_z\) is a flat, and
  \[
    \sum_{S\in \mathcal{P}_z}(\rk(S)-1)\leq p.
  \]
\end{theorem}

The proof of Speyer's conjecture is now completed by applying the theorem above to the parallel connection of \(\M\) and \(\M^*\). The connectivity assumption gives the lower bound \(n-2\) for the left-hand side. For more details, see \cref{sec:general-overview}.

We emphasize that \cref{thm:OS-partition} has an elementary proof when \(\M\) is realizable over \(\Bbbk\). We give a prototype argument here, and leave the details to the interested reader. Consider a free exterior algebra \(\bigwedge^\bullet V\) with a nonzero element \(z\) of degree \(p\). Suppose that
\[
  v_1\wedge z=\cdots=v_k\wedge z=0
\]
and that \(v_1,\ldots, v_k\) are linearly independent. Then \(z\) is divisible by \(v_1\wedge v_2\wedge\cdots \wedge v_k\). Indeed, extending \(v_1,\ldots, v_k\) to a basis and writing \(z\) as a linear combination of the monomials \(v_{i_1}\wedge\cdots \wedge v_{i_p}\), we conclude that each term must be divisible by \(v_1\wedge v_2\wedge\cdots \wedge v_k\). Hence \(p\geq k\).

Now let the \(x_i\) form a basis of \(V\), and consider the partition \(\mathcal{P}_z\) defined by \(i\sim j\Longleftrightarrow (x_i-x_j)z=0\). Then \(Uz=0\), where \(U\) is spanned by the elements \(x_i-x_j\) that annihilate \(z\). From the argument above, we conclude
\[
  p\geq \dim U=\sum_{S\in \mathcal{P}_z} (|S|-1).
\]

In the full proof of the realizable case, one embeds the Orlik--Solomon algebra into the space of rational logarithmic differential forms; see \cite[Theorem~3.126]{orlik1992arrangements}. The additional ingredient is to show that the spaces spanned by the differences within distinct blocks of \(\mathcal{P}_z\) form a direct sum over the function field of the hyperplane arrangement complement. We omit the proof in this paper since it is not needed.

The following closely related conjecture arose in a communication between Karim Adiprasito and the author.
\begin{conjecture}
  Let \(\M\) be a loopless matroid on \(E=[n]\). Let \(U\subseteq \rOS^1(\M;\R)\) and \(0\neq z\in \rOS^p(\M;\R)\). Then
  \[
    Uz=0\implies U^{p+1}=0.
  \]
\end{conjecture}

For matroids realizable over a field of characteristic \(0\), the conjecture follows immediately from the exterior algebra argument above, applied over the function field of the hyperplane arrangement complement.

We emphasize that, in the general case, the characteristic zero assumption in the conjecture cannot be dropped, as the following example shows.
\begin{example}
  Let \(\M\) be the non-Fano matroid. It is the rank \(3\) matroid on \([7]\) whose nonbases are
  \[
    125,\quad345,\quad136,\quad246,\quad147,\quad 237.
  \]
  Take \(\Bbbk=\mathbb{F}_2\), and
  \begin{align*}
    z&=x_1+x_2+x_3+x_4\\
    u&=x_3+x_4+x_6+x_7\\
    v&=x_2+x_4+x_5+x_7.
  \end{align*}
  Then one can verify that
  \begin{align*}
    zu&=\partial(x_{136}+x_{246}+x_{147}+x_{237})\\
    zv&=\partial(x_{125}+x_{345}+x_{147}+x_{237})\\
    uv&\neq 0.
  \end{align*}
  For the last claim, one only needs to track the coefficient of \(x_5x_6\), as there are no circuits of size \(3\) containing \(\{5,6\}\).
\end{example}

\subsection{Further results}
Due to length constraints, we postpone the proofs of the following results to a later work. The proof of \cref{thm:mixed-g-positivity} below is, however, nearly identical to the proof given in this paper.

For two loopless matroids \(\M,\mathsf{N}\) on the same ground set \(E=[n]\), define their \emph{mixed \(g\)-polynomial} by
\[
  g_{\M,\mathsf{N}}(t)\coloneqq \chi\!\left(X_E; \lambda_{-1-t}\mathcal S_{\mathsf{N}^*} \lambda_{-1}\mathcal Q_\M^\vee\right).
\]

The following statements describe the positivity of this polynomial.
Recall that the \emph{diagonal Dilworth truncation} \(D(\M,\mathsf{N})\), introduced by Berget and Fink \cite[Definition~4.1]{berget2025externalactivitycomplexpair}, is the matroid on the same ground set \(E\) whose rank function is
\[
  \rk_{D(\M,\mathsf{N})}(A) =\min_{\mathcal P} \sum_{S\in\mathcal P} \bigl(\rk_\M(S)+\rk_{\mathsf{N}}(S)-1\bigr),
\]
where the minimum is taken over all partitions \(\mathcal P\) of \(A\).
Following \cite[Definition~4.6]{berget2025externalactivitycomplexpair}, we say that \(D(\M,\mathsf{N})\) has \emph{expected rank} if
\[
  \rk D(\M,\mathsf{N})=\rk\M+\rk\mathsf{N}-1.
\]

\begin{theorem}\label{thm:mixed-g-positivity}
  Let \(\M,\mathsf{N}\) be two loopless matroids on \(E=[n]\). Suppose that \(D(\M,\mathsf{N})\) has expected rank. Then
  \[
    (-1)^{n-\rk D(\M,\mathsf{N})} g_{\M,\mathsf{N}}(t) \in \Z_{\geq 0}[t].
  \]
\end{theorem}
When \(\mathsf{N}=\M^*\) and \(\M\) is connected, the diagonal Dilworth truncation \(D(\M,\M^*)\) is exactly the uniform matroid \(\mathsf{U}_{n-1,n}\), and hence has expected rank. In this case,
\[
  \rk D(\M,\mathsf{N})=\rk\M+\rk\M^*-1.
\]
Since \(g_{\M, \mathsf{N}}=-g_\M\) in this case, the theorem above generalizes Speyer's conjecture.

The preceding positivity result implies the following deletion--contraction inequality for Speyer's \(g\)-polynomial.

\begin{theorem}
  Let \(\M\) be a connected matroid on \(E=[n]\) with \(n\geq 3\). Suppose that \(e\in E\) and that both \(\M/e\) and \(\M\setminus e\) are connected. Then \(D(\M/e,(\M\setminus e)^*)\) has expected rank, and
  \[
    g_\M(t)-g_{\M\setminus e}(t)-g_{\M/e}(t)=g_{\M/e,(\M\setminus e)^*}(t)\in \Z_{\geq 0}[t].
  \]
\end{theorem}

The proof of the equality above is an application of the deletion--contraction formula for tautological classes in \cite[Section~4]{BergetEurSpinkTseng2023}.

\subsection{Relation to other work}

In October 2026, the author communicated the spectral argument underlying \cref{sec:local-vanishing} to Karim Adiprasito. Adiprasito and Bj\"orner \cite[Theorem~9.1]{adiprasito2026morse} prove a halfspace vanishing theorem for the tropical \((p,q)\)-homology of Bergman fans. The argument communicated by the author covered only constant coefficients, not the \((p,q)\)-homology version.

In forthcoming joint work of the author with Seungkyu Lee and Botong Wang, we develop a tropical analogue of the Artin vanishing theorem for K\"ahler fans with multitangent coefficients. We also treat more general strictly convex piecewise linear functions in place of linear functions.

A different proof of Speyer's conjecture has been announced by Gupta \cite{GuptaPointedChambers}. Like the proof in this paper, it uses the product rule for Grothendieck weights \cite[Theorem~1.2]{wang2026grothendieckweights}.

\subsection*{Acknowledgement}
The author thanks Botong Wang for various conversations about the Artin vanishing theorem, for his encouragement to understand the local vanishing statement in a different way, and for his suggestions on exposition.

The author thanks Karim Adiprasito for various conversations about this problem, and in particular for proposing several approaches to the generalization of Kawamata--Viehweg type required by Speyer's conjecture. These approaches apply to matroids realizable over a field of characteristic \(0\), and are very interesting in their own right.

The author thanks his mentor Eric Katz for helpful discussions and for his advice on exposition. The author also thanks David Speyer, Matt Larson, Alex Fink, and Andrew Berget for helpful discussions. Finally, the author thanks Luis Ferroni for sharing the AI-generated proof.

\subsection*{AI disclosure}
The following account focuses on the main mathematical ideas. AI was also used throughout the project to suggest auxiliary lemmas, to explore alternative arguments, and to identify gaps in proofs.

The reduction of Speyer's conjecture to a topological vanishing statement in \cref{sec:topological-reduction,sec:symmetric-model} is the author's own work. For the rest of \cref{part:realizable}, the key idea of using harmonic cochain arguments arose during a conversation between the author and GPT-5.6~Sol. The Cartan identity was originally proposed by GPT-5.6~Sol as a complicated identity involving primitive parts, Gysin maps, and degrees of tropical divisors. The author soon realized that the proof used only the Hodge--Riemann relations, and recovered the full argument in the course of reproving the Artin vanishing theorem for smooth affine varieties.

The author noticed that Speyer's conjecture requires a generalization of Kawamata--Viehweg type, and that Kodaira's lemma, a key ingredient in the proof of the Kawamata--Viehweg vanishing theorem, does not require characteristic \(0\). During a conversation with GPT-6~Astra, the author prompted it to find a replacement for Kodaira's lemma in the tropical setting. GPT-6~Astra then gave the statement of WKD in an equivalent form and, surprisingly, also proved in the same conversation that WKD implies the local vanishing statement. For WKD in the realizable case (\cref{thm:wkd-realizable}), GPT-6~Astra briefly sketched the idea, and the author worked out the proof.

A proof of the local-to-global theorem was also first proposed by GPT-6~Astra, with arguments that the author was unable to understand. The arguments involve delicate constructions of explicit homotopies. The author decided to reprove this step on his own. The author noted that when \(0\) is an interior point, the whole statement is merely a relabelling of the chain complex. The author then asked GPT-6.2~Astra to complete the proof in the general case, and it came up with the auxiliary cone \(J\) of \cref{lem:cone-J}. With these hints, the author was able to complete the proof.

The author then finished the proof of Speyer's conjecture in the realizable case, with essential help from AI. On the day GPT-6.3~Astra was released, Luis Ferroni informed the author, as well as other people who had worked on Speyer's conjecture, that GPT-6.3~Astra was able to prove Speyer's conjecture in one shot. The author found that the AI-generated proof had a large overlap with his proof of the realizable case. The author then used GPT-6.3~Astra to digest the proof and to organize it in its current form. The proof in \cref{part:general} is not a faithful translation of the AI's proof, but it uses the same central idea: translating the statement into a statement about the Orlik--Solomon algebra.

Finally, Claude Fable~5.2 and GPT-6.3~Astra were used for language editing, for locating references, for restructuring the text, and for checking the arguments, including pointing out errors and gaps, which the author then fixed. All mathematical text in this paper was written by the author.

\part{Realizable case}\label{part:realizable}

\section{Preliminaries}

\subsection{Polyhedral conventions}
Let \(V\) be an \(n\)-dimensional vector space over \(\R\), equipped with an inner product and the topology of \(\R^n\). We call such a space a \emph{Euclidean space}. Let \(V^\vee\) denote the dual space of \(V\).

Let \(\varphi\in V^\vee\) be a nonzero element. We call a subset of the form \(\{\varphi=0\}\) a \emph{hyperplane}, and a subset of the form \(\{\varphi\geq 0\}\) a \emph{halfspace}. A \emph{polyhedral cone} is an intersection of finitely many halfspaces.

Let \(\sigma\subset V\) be a polyhedral cone. The smallest subspace containing \(\sigma\) is the \emph{span} of \(\sigma\), denoted by \(\spn \sigma\). The \emph{dimension} of \(\sigma\) is the dimension of \(\spn \sigma\). The \emph{relative interior} of \(\sigma\), denoted by \(\relint \sigma\) or \(\sigma^\circ\), is the topological interior of \(\sigma\) as a subset of \(\spn \sigma\).

A subset of \(V\) of the form \(\{\varphi\geq a\}\), where \(a\) is a real number, is called an \emph{affine halfspace}. A \emph{polyhedron} is an intersection of finitely many affine halfspaces. As for polyhedral cones, we define the span (using affine subspaces instead), the dimension, and the relative interior of a polyhedron. We use the convention that \(\dim\varnothing=-1\). A polyhedron \(Q\) is \emph{pointed} if it does not contain any line. Such a polyhedron is sometimes called \emph{strongly convex}.

Given any polyhedron \(Q\), its \emph{recession cone}, denoted by \(\rec(Q)\), is defined as
\[
  \rec(Q)\coloneqq\{v\in V\mid x+tv\in Q\text{ for all }x\in Q,\ t\geq 0\}.
\]
It is a polyhedral cone in \(V\).

A \emph{polytope} is a nonempty bounded polyhedron, or equivalently, a nonempty polyhedron with trivial recession cone \(\{0\}\).

An affine halfspace \(\{\varphi\geq a\}\) is a \emph{supporting affine halfspace} of a polyhedron \(Q\) if \(Q\) is contained in it.
A \emph{face} of \(Q\) is the intersection of \(Q\) and \(\{\varphi=a\}\) for a supporting affine halfspace \(\{\varphi\geq a\}\). In particular, \(\varnothing\) is also a face of \(Q\). We also regard \(Q\) as a face of itself. We write \(F\leq Q\) if \(F\) is a face of \(Q\), and we write \(F\lessdot Q\) if \(F\leq Q\) and \(\dim F=\dim Q-1\). Such an \(F\) is called a \emph{facet} of \(Q\).

A \emph{polyhedral complex} \(\mathcal{P}\) is a collection of polyhedra in \(V\) such that
\begin{enumerate}
  \item if \(Q\in \mathcal{P}\) and \(F\leq Q\), then \(F\in \mathcal{P}\);
  \item if \(P,Q \in \mathcal{P}\), then \(P\cap Q\) is a common face of \(P\) and \(Q\).
\end{enumerate}

A polyhedral complex is \emph{finite} if there are only finitely many polyhedra in the collection. It is a \emph{polytopal complex} if every nonempty polyhedron in the collection is a polytope. It is \emph{pointed} if every polyhedron in the collection is pointed. An element of \(\mathcal{P}\) is called a \emph{cell} of \(\mathcal{P}\). The \emph{support} of \(\mathcal{P}\) is the union of all its members. We do not distinguish a complex from its support.

For a polyhedral complex \(\mathcal{P}\), or simply a polyhedron, we write \(\mathcal{P}(k)\) for the collection of all its \(k\)-dimensional faces. A one-dimensional face of a polyhedral cone is also called a \emph{ray}.
A polyhedral cone \(\sigma\) is \emph{simplicial} if it is pointed and \(\dim \sigma=|\sigma(1)|\). A \emph{fan} is a finite polyhedral complex \(\Sigma\) in \(V\) such that each nonempty member is a pointed polyhedral cone. It is \emph{simplicial} if every polyhedral cone in it is simplicial. The dimension of \(\Sigma\) is the maximal dimension of its cones.

Finally, a \emph{marking} of \(\Sigma\) is a choice of vectors \(u_\rho\in \rho^\circ\) for every \(\rho\in \Sigma(1)\). We denote it by \(u=(u_\rho)_{\rho\in \Sigma(1)}\), following \cite[Section~2.1]{ross2023lorentzian}.

\subsection{Chow ring of marked fans}
We follow the convention of \cite{ross2023lorentzian} here.
Let \(\Sigma\) be a simplicial fan in a Euclidean space \(V\), with a marking \(u\). We call the pair \((\Sigma,u)\) a \emph{marked fan}. A \emph{\(d\)-fan} is a fan of pure dimension \(d\), i.e., every maximal cone has dimension \(d\). A \(d\)-fan with a marking is a \emph{marked \(d\)-fan}.

If \(\Sigma\) has a rational structure, i.e., there is a lattice \(N\subset V\) and each ray contains some nonzero lattice point, then there is a \emph{primitive marking} \(u\), obtained by choosing \(u_\rho\) to be the generator of \(\rho\cap N\).

The Chow ring of \((\Sigma,u)\) is defined by
\[
  A^\bullet(\Sigma,u)\coloneqq\frac{\R[x_\rho\mid \rho\in \Sigma(1)]}{I_\Sigma+J_{\Sigma,u}}.
\]
Here the ideal \(I_\Sigma\) is the \emph{Stanley--Reisner ideal} of \(\Sigma\),
\[
  I_\Sigma\coloneqq \langle x_{\rho_1}\cdots x_{\rho_k}\mid \{\rho_1,\ldots, \rho_k\}\text{ does not form a cone in }\Sigma\rangle,
\]
while \(J_{\Sigma,u}\) is the ideal of linear relations,
\[
  J_{\Sigma,u}\coloneqq \left\langle \sum_{\rho\in \Sigma(1)}\varphi(u_\rho)x_\rho\mid \varphi\in V^\vee \right\rangle.
\]

Both ideals are homogeneous; hence \(A^\bullet(\Sigma,u)\) is a graded ring.

Given a cone \(\sigma\in \Sigma(k)\), we define its \emph{cone monomial} by
\[
  x_\sigma=\prod_{\rho\in \sigma(1)}x_\rho,
\]
with the convention \(x_\varnothing=1\). We also write \(x_{\sigma,u}\) if we want to emphasize the marking \(u\). Since \(\Sigma\) is simplicial, \(A^k(\Sigma,u)\) is spanned by \(x_\sigma\) for \(\sigma\in\Sigma(k)\). In particular, \(A^k(\Sigma,u)=0\) if \(k>d\), where \(d\) is the dimension of \(\Sigma\).

In this paper, we will simply write \(A^\bullet(\Sigma)\) when the marking is clear from the context.

\begin{remark}
  The Chow ring of \(\Sigma\) does not depend on the choice of \(u\). A \emph{change of marking} induces an isomorphism. Two markings \(u\) and \(u'\) differ by some \(\lambda:\Sigma(1)\to \R_{>0}\); more precisely,
  \[
    u'_\rho=\lambda(\rho)u_\rho.
  \]
  We write \(u'=\lambda u\).

  Two Chow classes \(X\in A^\bullet(\Sigma,u)\) and \(X'\in A^\bullet(\Sigma,u')\) are said to be \emph{equivalent} if there is a function \(\lambda:\Sigma(1)\to \R_{>0}\) such that
  \[
    u'=\lambda u, \qquad X'=\lambda X,
  \]
  where the action on the right is defined on generators \(x_{\rho,u}\) by \(\lambda x_{\rho,u}=\lambda(\rho)x_{\rho,u'}\). The map \(X\mapsto X'\) is an isomorphism.
\end{remark}

\subsection{Star fans and the restriction map}
Let \((\Sigma,u)\) be a marked fan in \(V\). For \(\tau\in \Sigma\), let \(q_\tau:V\to V/\spn \tau\) be the projection map. For \(\sigma\geq\tau\), write \(\sigma/\tau=q_\tau(\sigma)\).
The \emph{star fan} at \(\tau\) is defined to be
\[
  \Sigma^\tau=\{\sigma/\tau\mid\tau\leq \sigma\in \Sigma\},
\]
with the \emph{induced marking} \(u^\tau=\{u^\tau_{(\tau+\rho)/\tau}\}=\{q_\tau(u_\rho)\}\), where \(\rho\) runs over the rays in \(\Sigma(1)\setminus \tau(1)\) such that \(\tau+\rho\in \Sigma\). The choice of the induced marking is important here. Recall that a rational fan has a primitive marking. However, \emph{the primitive marking of the star fan is not necessarily the induced marking.}

With the induced marking, the restriction map has a simple description. For simplicity, for \(\rho\in \Sigma(1)\), we write \(\rho/\tau=(\rho+\tau)/\tau\) if \(\rho+\tau\in \Sigma\).
\begin{lemma}\label{lem:restriction-map}
  The restriction map \(R_{0\tau}:A^\bullet(\Sigma)\to A^\bullet(\Sigma^\tau)\) is the unique surjective map of graded rings such that, for every ray \(\rho\) outside \(\tau\),
  \[
    R_{0\tau}(x_\rho)=
    \begin{cases}
      x_{\rho/\tau},& \rho+\tau\in \Sigma,\ \rho\not\in \tau(1),\\
      0,& \text{otherwise.}
    \end{cases}
  \]
  Moreover, the kernel of \(R_{0\tau}\) is generated by \(x_\gamma\) with \(\gamma+\tau\notin \Sigma\).
\end{lemma}
\begin{proof}
  We only sketch the proof, as this is well known (see \cite[Section~3.6]{amini2020hodge}), perhaps except for the last claim.
  Let \(K\) be the ideal generated by these monomials. Let
  \[
    R_\tau=\{\rho\in \Sigma(1)\setminus \tau(1):\rho+\tau\in \Sigma\}.
  \]
  It is clear that \(R_\tau\) is in one-to-one correspondence with \(\Sigma^\tau(1)\). After taking the quotient by \(K\), the Stanley--Reisner ideal \(I_\Sigma\) becomes exactly \(I_{\Sigma^\tau}\), as all other monomials are killed by \(K\). Therefore,
  \[
    A^\bullet(\Sigma,u)/K\cong \frac{\R[x_\rho\mid \rho\in R_\tau\cup\tau(1)]}{I_{\Sigma^\tau}+(J_{\Sigma,u}/K)}.
  \]
  The isomorphism above sends each \(x_\rho\) as described in the statement. It remains to show that the right-hand side is isomorphic to \(A^\bullet(\Sigma^\tau,u^\tau)\).

  A linear relation in \(J_{\Sigma,u}\) is of the form
  \begin{equation}\label{eq:linear-relation}
    \sum_{\rho\in\Sigma(1)} m(u_\rho)x_\rho
  \end{equation}
  for some \(m\in V^\vee\). Since \(\tau\) is simplicial, writing \(\tau(1)=\{\rho_1,\ldots,\rho_k\}\), there are \(k\) linear functionals \(m_1,\ldots,m_k\in V^\vee\) such that
  \[
    m_i(u_{\rho_j})=\mathbf{1}_{i=j}.
  \]

  We only need to consider two types of \(m\). If \(m=m_i\) for some \(i\), then
  \[
    \ell_i\coloneqq \sum_{\rho\in\Sigma(1)} m_i(u_\rho)x_\rho=x_{\rho_i}+\sum_{\rho\in R_\tau}m_i(u_\rho)x_\rho.
  \]
  If \(m|_{\spn \tau}=0\), then it descends to a linear functional on \(V/\spn \tau\); hence it is of the form \(\overline{m}\circ q_\tau\). In this case,
  \[
    \sum_{\rho\in\Sigma(1)} m(u_\rho)x_\rho=\sum_{\rho\in R_\tau} \overline{m}(q_\tau(u_\rho))x_\rho.
  \]

  Note that \(q_\tau(u_\rho)\) is exactly the induced marking.
  We conclude that
  \[
    J_{\Sigma,u}/K=J_{\Sigma^\tau,u^\tau}+(\ell_1,\ldots,\ell_k).
  \]

  We can now eliminate each \(x_{\rho_i}\) by using the linear relation \(\ell_i\). Thus we obtain an isomorphism
  \[
    \frac{\R[x_\rho\mid \rho\in R_\tau\cup\tau(1)]}{I_{\Sigma^\tau}+(J_{\Sigma,u}/K)}\cong A^\bullet(\Sigma^\tau,u^\tau).
  \]

  The uniqueness of the restriction map is due to the linear relations \(\ell_i\), which express \(x_{\rho_i}\) in terms of \(x_\rho\) with \(\rho\) outside \(\tau\).
\end{proof}

For \(\tau\leq \sigma\), \(\Sigma^\sigma\) is a star fan of \(\Sigma^\tau\). Therefore the restriction map
\[
  R_{\tau\sigma}:A^\bullet(\Sigma^\tau)\to A^\bullet(\Sigma^\sigma)
\]
is well-defined.

\begin{lemma}\label{lem:restriction-composition}
  Suppose \(\eta\leq \tau\leq \sigma\). Then
  \[
    R_{\tau\sigma}\circ R_{\eta\tau}=R_{\eta\sigma}.
  \]
\end{lemma}
\begin{proof}
  Check on the generators.
\end{proof}

\subsection{Gysin maps}
For a marked fan \((\Sigma,u)\) and \(\tau\leq \sigma\), there is a \emph{Gysin map} between the Chow rings.
\begin{lemma}\label{lem:gysin-map}
  There is a unique linear map
  \[
    G_{\sigma\tau}:A^k(\Sigma^\sigma)\to A^{k+\dim \sigma-\dim \tau}(\Sigma^\tau)
  \]
  such that
  \[
    G_{\sigma\tau}R_{\tau\sigma}(a)=x_{\sigma/\tau}a.
  \]
\end{lemma}
\begin{proof}
  Again, this is a standard fact (see \cite[Section~3.6]{amini2020hodge}), so we only sketch the proof. For any \(y\in A^k(\Sigma^\sigma)\), since the restriction map is surjective, we can choose \(z\in A^k(\Sigma^\tau)\) such that \(y=R_{\tau\sigma}(z)\). Then we define \(G_{\sigma\tau}(y)=x_{\sigma/\tau}z\). It is clear that \(G_{\sigma\tau}R_{\tau\sigma}(a)=x_{\sigma/\tau}a\).

  The definition does not depend on the choice of \(z\): by the description of the kernel, we only need to verify that \(x_{\sigma/\tau}x_{\gamma/\tau}=0\) whenever \((\gamma+\sigma)/\tau\not\in \Sigma^\tau\). But this is exactly a nonface.

  The uniqueness is due to the surjectivity of the restriction map.
\end{proof}

\begin{lemma}[Projection formula; cf.\ {\cite[Proposition~3.16]{amini2020hodge}}]\label{lem:projection-formula}
  For \(\tau\leq\sigma\), \(y\in A^\bullet(\Sigma^\sigma)\) and \(a\in A^\bullet(\Sigma^\tau)\), we have
  \[
    G_{\sigma\tau}(y R_{\tau\sigma}(a))=G_{\sigma\tau}(y)a.
  \]
\end{lemma}
\begin{proof}
  Choose a lift \(z\) of \(y\). Then
  \[
    G_{\sigma\tau}(R_{\tau\sigma}(za))=x_{\sigma/\tau}za= G_{\sigma\tau}(y)a.\qedhere
  \]
\end{proof}

\begin{lemma}\label{lem:gysin-composition}
  For \(\eta\leq\tau\leq\sigma\), we have
  \[
    G_{\tau\eta}\circ G_{\sigma\tau}=G_{\sigma\eta}.
  \]
\end{lemma}
\begin{proof}
  By the uniqueness statement and \cref{lem:restriction-composition}.
\end{proof}

\begin{lemma}\label{lem:gysin-restriction}
  Suppose \(\tau=\eta+\rho\) and \(\tau'=\eta+\rho'\) are distinct cofaces of \(\eta\). If \(\sigma=\eta+\rho+\rho'\in \Sigma\), then
  \[
    R_{\eta\tau}\circ G_{\tau'\eta}=G_{\sigma\tau}\circ R_{\tau'\sigma}.
  \]
\end{lemma}
\begin{proof}
  Let \(y\in A^\bullet(\Sigma^{\tau'})\), and lift it to \(z\in A^\bullet(\Sigma^\eta)\). Then the left-hand side is
  \[
    R_{\eta\tau}(x_{\tau'/\eta}z)=x_{\rho'/\tau}R_{\eta\tau}(z).
  \]

  On the right-hand side, since \(R_{\tau'\sigma}(y)=R_{\tau'\sigma}(R_{\eta\tau'}(z))=R_{\eta\sigma}(z)=R_{\tau\sigma}R_{\eta\tau}(z)\), \(R_{\eta\tau}(z)\) is a lift of \(R_{\tau'\sigma}(y)\). Hence the right-hand side is
  \[
    x_{\sigma/\tau}R_{\eta\tau}(z)=x_{\rho'/\tau}R_{\eta\tau}(z).\qedhere
  \]
\end{proof}

\subsection{Tropical fans}
Let \((\Sigma,u)\) be a marked \(d\)-fan in \(V\). A \emph{Minkowski \(d\)-weight} on \((\Sigma,u)\) is a function \(\omega:\Sigma(d)\to \R\) such that for every \(\tau\in \Sigma(d-1)\), the following \emph{balancing condition} holds:
\[
  \sum_{\sigma\gtrdot \tau}\omega(\sigma)u_{\sigma\setminus\tau}\in \spn(\tau).
\]
Here \(\sigma\setminus\tau\) refers to the unique ray \(\rho\) such that \(\sigma=\tau+\rho\). Such a weight is \emph{positive} if \(\omega(\sigma)>0\) for every \(\sigma\in\Sigma(d)\). As for the Chow ring, if one changes the marking \(u\) to \(\lambda u\), then the weight \(\omega\) changes to \(\lambda^{-1}\omega\), where
\[
  \lambda^{-1}\omega(\sigma)=\Bigl(\prod_{\rho\in\sigma(1)}\lambda(\rho)^{-1}\Bigr)\omega(\sigma).
\]

A \emph{marked tropical \(d\)-fan} is a triple \((\Sigma,u,\omega)\) such that \((\Sigma,u)\) is simplicial and \(\omega\) is a positive Minkowski \(d\)-weight on \((\Sigma,u)\).

For any marked tropical \(d\)-fan \(\Sigma\), its Chow ring is equipped with an extra structure, the \emph{degree map}
\[
  \deg_\Sigma:A^d(\Sigma,u)\to \R.
\]
By \cite[Section~2.3]{ross2023lorentzian}, the balancing condition above ensures that there is a unique linear map \(\deg_\Sigma:A^d(\Sigma,u)\to\mathbb R\) satisfying
\[
  \deg_\Sigma(x_\sigma)=\omega(\sigma)\qquad\text{for every }\sigma\in\Sigma(d).
\]

For \(\tau\in \Sigma\), \(\omega\) also induces a positive Minkowski weight \(\omega^\tau\) on \(\Sigma^\tau\), defined by
\[
  \omega^\tau(\sigma/\tau)=\omega(\sigma).
\]
By the choice of the induced marking on \(\Sigma^\tau\), \(\omega^\tau\) is balanced. We write \(\deg_\tau=\deg_{\Sigma^\tau}\).

\begin{lemma}\label{lem:degree-projection-formula}
  For \(\tau\leq \sigma\) and classes \(y,z\) of complementary degrees,
  \[
    \deg_\tau(G_{\sigma\tau}(y)z)=\deg_\sigma(y R_{\tau\sigma}(z)).
  \]
\end{lemma}
\begin{proof}
  By \cref{lem:projection-formula}, we only need to verify that
  \[
    \deg_\tau(G_{\sigma\tau}(a))=\deg_\sigma(a)
  \]
  for a top-degree element \(a\in A^{d-\dim \sigma}(\Sigma^\sigma)\). Since both sides are linear, we may furthermore assume \(a=x_{\gamma/\sigma}\) for some maximal cone \(\gamma\geq \sigma\). In this case the right-hand side is \(\omega(\gamma)\). For the left-hand side, a lift of \(x_{\gamma/\sigma}\) is given by
  \[
    \prod_{\rho\in \gamma(1)\setminus \sigma(1)}x_{\rho/\tau}.
  \]
  Multiplying by \(x_{\sigma/\tau}\), we obtain \(x_{\gamma/\tau}\), hence the left-hand side is also \(\omega(\gamma)\).
\end{proof}

\subsection{Tropical divisors}\label{subsec:tropical-divisors}
Let \(\Sigma\) be a simplicial \(d\)-fan in \(V\). A \emph{piecewise linear function} on \(\Sigma\) is a continuous function \(\varphi:|\Sigma|\to \R\) that is linear on each cone. More precisely, for each cone \(\sigma\in \Sigma\), there is a linear function \(\ell_\sigma\) such that \(\varphi|_\sigma=\ell_\sigma\).

Let \(\operatorname{PL}(\Sigma)\) be the vector space of piecewise linear functions on \(\Sigma\), and let \(L(\Sigma)\) be the subspace of restrictions of global linear functions to \(|\Sigma|\). The vector space of \emph{tropical divisors} on \(\Sigma\) is
\[
  D(\Sigma)=\frac{\operatorname{PL}(\Sigma)}{L(\Sigma)}.
\]

Now let \((\Sigma,u)\) be a marked \(d\)-fan. There is a natural map
\[
  \operatorname{PL}(\Sigma)\to A^1(\Sigma,u)
\]
defined by mapping each \(\varphi\) to
\[
  \sum_{\rho\in \Sigma(1)}\varphi(u_\rho)x_\rho.
\]
By the definition of the Chow ring, it induces an isomorphism \(D(\Sigma)\xrightarrow{\sim} A^1(\Sigma)\).

Following \cite[Definition~4.1]{adiprasito2018hodge}, we say that a PL function \(\varphi\in \operatorname{PL}(\Sigma)\) is \emph{convex} (resp.\ \emph{strictly convex}) if for every \(\sigma\in \Sigma\), there exists a linear function \(\ell\) such that \(\varphi-\ell\) vanishes on \(\sigma\) and is nonnegative (resp.\ positive) on the rays of the \emph{link} of \(\sigma\), where
\[
  \operatorname{link}(\sigma)\coloneqq \{\tau\in\Sigma\mid \tau\cap\sigma=\{0\}, \sigma+\tau\in \Sigma\}.
\]

A tropical divisor \(D\) is \emph{nef} (resp.\ \emph{ample}) if it has a convex (resp.\ strictly convex) PL representative. A simplicial \(d\)-fan is \emph{quasi-projective} if it admits at least one ample divisor.

It is a standard fact that the restriction of a nef (resp.\ ample) divisor to a star fan is again nef (resp.\ ample); see \cite[Proposition~4.4]{adiprasito2018hodge} for the ample case.

We recall another standard fact here.

\begin{lemma}[cf.\ {\cite[Section~2.7]{ross2023lorentzian}}]\label{lem:nef-product}
  If \(A_1,\ldots, A_k\) are nef (resp.\ ample) and \(\tau\in \Sigma\), then \(A_1A_2\cdots A_k x_\tau\) is a nonnegative (resp.\ positive) combination of \(x_\sigma\) with \(\sigma\geq \tau\) and \(\dim \sigma=\dim \tau+k\).
\end{lemma}
\begin{proof}
  We only prove the nef case here; the ample case is identical.
  We argue by induction on \(k\). First assume \(k=1\).
  Choose a convex representative \(a_1\) for \(A_1\) such that \(a_1\) vanishes on \(\tau\) and is nonnegative on the rays of the link of \(\tau\). By the nonface relations of the Chow ring,
  \[
    A_1x_\tau=\sum_{\sigma\gtrdot \tau} a_1(u_{\sigma\setminus \tau})x_\sigma.
  \]
  Since \(a_1(u_{\sigma\setminus \tau})\) is nonnegative, the case \(k=1\) is proved.

  Assume \(k>1\) and that the statement is true for all smaller \(k\). We apply the induction hypothesis to \(A_2\cdots A_k x_\tau\), and use the formula above, with \(\eta\) in place of \(\tau\), for each \(x_\eta\) that appears in the expression of \(A_2\cdots A_k x_\tau\).
\end{proof}

\subsection*{Positivity of intersection numbers}
Let \(\Sigma\) be a marked tropical \(d\)-fan. By the lemma above, every mixed degree of nef divisors is nonnegative, and every mixed degree of ample divisors is positive. Here, by ``mixed degree'', we mean
\[
  \deg_\Sigma(D_1D_2\cdots D_d).
\]

The proof applies \cref{lem:nef-product} to the \(D_i\) and \(x_\varnothing=1\). We omit the details here.

\subsection{Subdivisions}

A \emph{subdivision} \(\pi:\Sigma'\to \Sigma\) of a simplicial fan \(\Sigma\) is another simplicial fan \(\Sigma'\) with the same support as \(\Sigma\) such that each cone \(\sigma'\in \Sigma'\) is contained in a cone \(\sigma\in \Sigma\). The pullback \(\pi^*[b]\) is represented by the same function \(b\), now viewed as a PL function on \(\Sigma'\).

We will often need to make several PL functions on the support linear on each cone while retaining quasi-projectivity. By \cite[Lemmas~7.10 and~7.11]{ross2023lorentzian}, stellar subdivisions preserve quasi-projectivity, and two simplicial fans with the same support admit a common refinement obtained by stellar subdivisions of the first. Thus, starting with a quasi-projective fan, we can take a common refinement with a triangulation of the domains of linearity of the given functions.

Let \(\Sigma\) be a marked tropical \(d\)-fan, and let \(\Sigma'\) be a subdivision of \(\Sigma\). A marking \(u'\) on \(\Sigma'\) is \emph{compatible} with \(\Sigma\) if \(u'_\rho=u_\rho\) for \(\rho\in \Sigma(1)\).

For any compatible marking \(u'\), we define the \emph{induced} top-dimensional Minkowski weight \(\omega'\) as follows. For any \(\sigma'\in \Sigma'(d)\), let \(\sigma\) be the unique cone in \(\Sigma\) that contains \(\sigma'\). The uniqueness follows from the maximality of \(\sigma'\). Write \(u_1',\ldots, u_d'\) for the marked rays of \(\sigma'\), and \(u_1,u_2,\ldots,u_d\) for the marked rays of \(\sigma\). Let \(A\) be the base change matrix defined by
\[
  (u_1',\ldots, u_d')=(u_1,\ldots,u_d)A.
\]
Then
\[
  \omega'(\sigma')=\frac{\omega(\sigma)}{|\det(A)|}.
\]
In applying \cite[Section~6]{ross2023lorentzian}, we invert the volume ratios starting with (6.1). This agrees with Section~2.3 of the same paper, where rescaling one marked vector by \(\lambda>0\) divides the weight of each maximal cone containing that ray by \(\lambda\).

With these weights, mixed degrees are unchanged by subdivision. Indeed, \cite[Proposition~6.11]{ross2023lorentzian} computes the mixed degree on a weighted fan set using any simplicial representative on which all the divisors are defined. Applying this to \(\Sigma\) and \(\Sigma'\) gives
\[
  \deg_{\Sigma'}(\pi^*D_1\cdots\pi^*D_d)=\deg_\Sigma(D_1\cdots D_d).
\]

\subsection{Lorentzian fans}\label{subsec:lorentzian-fans}

A marked tropical \(d\)-fan \(\Sigma\) is said to be \emph{Lorentzian} \cite[Definition~3.1]{ross2023lorentzian} if \(\Sigma\) is quasi-projective and, for each \(\tau\in \Sigma\) and all ample divisors \(D_3,\ldots, D_{d-\dim \tau}\) on \(\Sigma^\tau\), the quadratic form \(A^1(\Sigma^\tau)\times A^1(\Sigma^\tau)\to \R\)
\[
  (D_1,D_2)\mapsto \deg_\tau(D_1\cdots D_{d-\dim \tau})
\]
has at most one positive eigenvalue (possibly degenerate).
When \(d-\dim \tau<2\), the condition is vacuous.

We need the following facts, established in \cite{ross2023lorentzian}.
\begin{enumerate}
  \item If \(\Sigma\) is Lorentzian, then all its star fans are also Lorentzian \cite[Section~3]{ross2023lorentzian}.
  \item The Lorentzian property does not depend on the marking \cite[Section~3]{ross2023lorentzian}.
  \item For any subdivision \(\pi:\Sigma'\to \Sigma\), with compatible marking and induced tropical weight, suppose both fans are quasi-projective, then \(\Sigma\) is Lorentzian if and only if \(\Sigma'\) is Lorentzian \cite[Theorem~7.2]{ross2023lorentzian}.
\end{enumerate}

\subsection{Matroids and Bergman fans}\label{subsec:bergman-fans}
Let \(\M\) be a loopless matroid of rank \(r\) on \(E=[n]\). Write
\[
  N=N_E=\Z^E/\Z \mathbf{1}
\]
and \(N_\R=N\otimes_\Z \R\). Let \(e_i\) be the image of the \(i\)-th standard basis vector of \(\Z^E\). For a subset \(S\subset E\), write \(e_S=\sum_{i\in S} e_i\). In particular, \(e_E=0\).

Let \(x\in N_\R\). The \emph{initial matroid} \(\ind_x \M\) of \(\M\) at \(x\) is the matroid whose bases are the \(x\)-maximal bases of \(\M\). Here a basis \(B\) is \emph{\(x\)-maximal} if, for every other basis \(B'\),
\[
  \sum_{i\in B}x_i\geq\sum_{i\in B'}x_i.
\]
Note that both sums involve the same number of coordinates, so the inequality is well defined on \(N_\R\).

By definition, we have
\[
  (\ind_x \M)^*=\ind_{-x} \M^*,
\]
where \(\M^*\) is the dual matroid.

The \emph{permutohedral fan} \(\Sigma_E\) is the normal fan of the regular permutohedron. Its cones are indexed by the flags \(\mathcal{F}:F_1\subsetneq \cdots\subsetneq F_k\) of nonempty proper subsets of \(E\):
\[
  e_\mathcal{F}=\operatorname{cone}(e_{F_1},\ldots,e_{F_k}).
\]

The \emph{fine Bergman fan} \(\Sigma_\M\) (we reverse the sign convention of \cite{ardila2006bergman}), or simply the \emph{Bergman fan} in this paper, is the subfan of \(\Sigma_E\) whose support is
\[
  |\Sigma_\M|=\{x\in N_\R\mid \ind_x\M\text{ is loopless}\}.
\]
Equivalently, \(x\) lies in \(|\Sigma_\M|\) if and only if \(\min_{i\in C} x_i\) is attained at least twice for each circuit \(C\) of \(\M\).

It is a standard fact that \(\Sigma_\M\) is unimodular and that its cones are indexed by the flags of nonempty proper flats of \(\M\); see \cite[Proposition~3.2]{ardila2023lagrangian}. Equip \(\Sigma_\M\) with the primitive marking and the weight \(\omega(\sigma)=1\) for each maximal cone \(\sigma\). The following theorem is a corollary of the celebrated results of \cite{adiprasito2018hodge}; see \cite[Theorem~4.12]{ross2023lorentzian} for the Lorentzian property and \cite[Theorem~5.20]{ardila2023lagrangian} for the nondegeneracy.
\begin{theorem}\label{thm:bergman-lorentzian}
  \(\Sigma_\M\) is a Lorentzian fan. Moreover, the quadratic form in the definition is nondegenerate.
\end{theorem}

\subsection*{Relaxed Bergman fans}
Let \(S\) be a nonempty proper subset of \(E\). We set
\[
  C_S=\operatorname{cone}(e_i\mid i\in S)
\]
and \(C_\varnothing=\{0\}\). We also write
\[
  \partial C_S=\bigcup_{i\in S} C_{S\setminus i}
\]
and \(\partial C_\varnothing=\varnothing\).

Write
\[
  \Sigma_{\M,S}=\{x\in N_\R\mid\Loop(\ind_x \M)\subseteq S\},
\]
and write \(\Sigma_{\M,<S}\) for the set of those \(x\) for which the containment is strict.
We call them the \emph{relaxed} Bergman fans \cite[Section~2.3]{wang2026ktheoreticpositivity}; compare the thickened Bergman fan of \cite[Section~3.4]{fink2024omega}.

\begin{lemma}[cf.\ {\cite[Lemma~2.3]{wang2026ktheoreticpositivity}}]\label{lem:relaxed-bergman-fan}
  For every proper subset \(S\) of \(E\), we have
  \[
    \Sigma_{\M,S}=\Sigma_\M-C_S,\qquad \Sigma_{\M,<S}=\Sigma_\M-\partial C_S.
  \]
\end{lemma}

We need the following standard fact.
\begin{lemma}[cf.\ {\cite[proof of Proposition~2.5]{feichtner2005matroid}}]\label{lem:initial-loop}
  Let \(x\in N_\R\) and \(e\in E\). The following three statements are equivalent.
  \begin{enumerate}
    \item \(e\) is a loop of \(\ind_x \M\).
    \item There is a circuit \(C\ni e\) of \(\M\) such that \(x_e<x_f\) for all \(f\in C\setminus e\).
    \item \(e\in\operatorname{cl}_\M(\{f\mid x_f>x_e\})\).
  \end{enumerate}
\end{lemma}
\begin{proof}
  \((1)\implies (2)\). Suppose that \(e\) is a loop of \(\ind_x \M\). Then no \(x\)-maximal basis contains \(e\). Take any \(x\)-maximal basis \(B\), and consider the fundamental circuit \(C(B,e)\ni e\). For any element \(f\in C(B,e)\setminus e\), \(B-f+e\) is another basis of \(\M\). Since \(B-f+e\) contains \(e\), it cannot be \(x\)-maximal. On the other hand, \(B\) is \(x\)-maximal, so
  \[
    x(B-f+e)< x(B),
  \]
  where \(x(B)=\sum_{i\in B}x_i\); that is, \(x_e< x_f\) for every \(f\in C(B,e)\setminus e\).

  \((2)\implies (1)\). Suppose that such a circuit \(C\) exists. To prove that \(e\) is a loop of \(\ind_x \M\), we show that no \(x\)-maximal basis contains \(e\). Suppose, to the contrary, that there is an \(x\)-maximal basis \(B\ni e\).

  We claim that there is some \(f\in C\setminus e\) such that \(B-e+f\) is a basis. Otherwise, no such \(B-e+f\) is a basis, so every such \(f\) lies in the closure of \(B-e\); that is, \(C\setminus e\subseteq \operatorname{cl}_\M(B-e)\). But this implies \(e\in C\subseteq \operatorname{cl}_\M(B-e)\), contradicting the fact that \(B\) is a basis.

  Now
  \[
    x(B-e+f)>x(B),
  \]
  contradicting the \(x\)-maximality of \(B\).

  The equivalence of \((2)\) and \((3)\) is clear from the definition.
\end{proof}

\begin{proof}[Proof of \cref{lem:relaxed-bergman-fan}]
  The case where \(S\) is empty is clear, so we assume that \(S\) is nonempty.
  Let \(x\in \Sigma_{\M,S}\). We need to show that \(x\in \Sigma_\M-C_S\).

  By \cref{lem:initial-loop}~(3), we have \(x\in \Sigma_\M\) if and only if, for every real number \(c\), the set
  \[
    \{f\mid x_f\geq c\}
  \]
  is a flat. For any \(x\in N_\R\), define
  \[
    F_c=\operatorname{cl}_\M(\{f\mid x_f\geq c\}).
  \]

  Lift \(x\in \Sigma_{\M,S}\) to a vector of \(\R^n\) whose minimal coordinate is \(0\), and define
  \[
    x'_e=\max\{c\mid e\in F_c\}.
  \]
  This is a finite number, since \(F_c=\varnothing\) if \(c>\max_i x_i\) and \(F_c=E\) if \(c<\min_{i} x_i=0\).

  First note that, for every \(e\in E\), we have \(x'_e\geq c\) if and only if \(e\in F_c\). Since
  \[
    e\in F_{x_e},
  \]
  we have \(x'_e\geq x_e\). Moreover, \(x'_e>x_e\) if and only if there exists \(c>x_e\) such that \(e\in F_c\subseteq\operatorname{cl}(\{f\mid x_f>x_e\})\), if and only if \(e\) is a loop of \(\ind_x \M\). Thus \(x_e=x_e'\) for \(e\notin S\).

  We verify that \(x'\) is in the support of the Bergman fan. By the observation above, \(\{f\mid x'_f\geq c\}=F_c\), which is a flat. When \(c>\max x_i\), \(F_c=\operatorname{cl}(\varnothing)=\varnothing\) since \(\M\) is loopless.

  We conclude that \(x'-x\in C_S\) after passing to \(N_\R\), hence \(x\in \Sigma_\M-C_S\).

  Conversely, let \(x\in \Sigma_\M-C_S\). After lifting to \(\R^n\), we may assume that there exists \(x'\in \Sigma_\M\) such that \(x\leq x'\) and \(x'_e=x_e\) for \(e\not\in S\). Again, we define
  \[
    F_c\coloneqq \{f\mid x'_f\geq c\}.
  \]
  This is a flat since \(x'\in \Sigma_\M\). Now we verify that if \(e\not\in S\), then \(e\) is not a loop of \(\ind_x \M\). Suppose that \(e\) is a loop. Then
  \[
    e\in\operatorname{cl}_\M(\{f\mid x_f>x_e\}).
  \]
  Take a real number \(c\) such that \(\{f\mid x_f\geq c\}=\{f\mid x_f> x_e\}\). In particular \(x_e<c\). Since \(x'\geq x\), this set is contained in the flat \(F_c\). Thus \(e\in F_c\), so \(x_e=x'_e\geq c\), a contradiction.

  The statement for \(\Sigma_{\M,<S}\) follows by taking the union over the sets \(S\setminus i\) for \(i\in S\).
\end{proof}

\subsection*{Tropical convexity}
A subset \(U\) of \(N_\R\) is \emph{tropically convex} \cite{develin2004tropical} if, for all \(x,y\in U\) and all representatives \((x_i)_{i\in E}\) and \((y_i)_{i\in E}\) of \(x\) and \(y\) in \(\R^n\), the point whose coordinates are
\[
  \min(x_i,y_i)
\]
is still in \(U\).

We need the following facts.
\begin{proposition}[cf.\ {\cite[Theorem~2]{develin2004tropical}}]\label{prop:tropical-convexity}
  Translations and intersections of tropically convex sets are tropically convex.
  Every nonempty tropically convex set is contractible.
\end{proposition}

\begin{proposition}[{\cite[Proposition~2.2]{wang2026ktheoreticpositivity}}]\label{prop:bergman-tropically-convex}
  The support of \(\Sigma_\M\) is tropically convex.
\end{proposition}

\begin{lemma}\label{lem:cone-tropically-convex}
  For any nonempty proper subset \(S\) of \(E\), both \(C_S\) and \(\partial C_S\) are tropically convex.
\end{lemma}
\begin{proof}
  A point \(x\) lies in \(C_S\) if and only if all coordinates of \(x\) outside \(S\) are equal to the minimal coordinate of \(x\), i.e.
  \[
    \min_{i\in E}x_i = x_j \qquad\text{for all }j\not\in S.
  \]
  Take any points \(x\) and \(y\) in \(C_S\) and any representatives of them, still denoted by \(x\) and \(y\). Then the coordinates of the coordinate-wise minimum outside \(S\) are still equal to each other, and their common value is \(\min_{i\in E}\min\{x_i,y_i\}\). Similarly, a point \(x\) lies in \(\partial C_S\) if and only if all coordinates of \(x\) outside \(S\) are equal to the minimal coordinate of \(x\) in \(S\), i.e.
  \[
    \min_{i\in S}x_i = x_j \qquad\text{for all }j\not\in S.
  \]
  Taking coordinate-wise minima preserves this equality.
\end{proof}

\subsection{A convex avoidance lemma}
The following statements are used in many different places, and similar statements can be found in the literature. For \cref{lem:convex-deletion} and \cref{cor:fan-minus-cone}, see \cite[Observation~4.1 and Proposition~4.2]{bux2013higher}, where the removed set is open, and \cite[Observation~2.2]{schulz2013spherical}. For \cref{cor:bounded-subcomplex}, see \cite[Lemma~3.4]{elias2025categoricalvaluative} and the proof of \cite[Theorem~5.1]{grigoriev2018upper}. Since we could not find a reference for the exact form needed here, we give proofs for the sake of completeness.

\begin{lemma}\label{lem:convex-deletion}
  Let \(P\) be a polytope, and let \(C\subset P\) be a nonempty closed convex subset. Then \(\partial P\setminus C\) is a strong deformation retract of \(P\setminus C\).
\end{lemma}
\begin{proof}
  We use a line projection to construct the retraction. Without loss of generality, assume \(P\) is not contained in \(C\). Choose a continuous convex function \(b:P\to [0,1]\), such that \(\{b=0\}=P\cap C\). For instance, one can use a positive multiple of the distance function to \(P\cap C\).

  For each point \(x\in P\setminus C\), we want to choose a projection center \(p_x\) that depends continuously on \(x\), such that the line through \(x\) and \(p_x\) meets \(\partial P\setminus C\). In other words, we need the whole line segment to have positive \(b\) value.

  Choose any \(p\in P\cap C\) and \(u\in \operatorname{relint}P\), and define
  \[
    p_x=\Bigl(1-\frac{b(x)}{2}\Bigr)p+\frac{b(x)}{2}u.
  \]
  This choice of \(p_x\) ensures that
  \begin{itemize}
    \item \(p_x\in\operatorname{relint}P\). Since \(b(x)>0\), \(p_x\) is on the open line segment \((p,u)\), and the claim follows from \(p\in P\) and \(u\in \operatorname{relint} P\).
    \item \(b(p_x)<b(x)\). This is because \(b\) is a convex function, and \(b(p)=0\), so
      \[
        b(p_x)\leq \frac{b(x)}{2}b(u)<b(x).
      \]
  \end{itemize}

  Let \(r(x)\) be the unique intersection point of \(\partial P\) with the ray starting from \(p_x\) and passing through \(x\). Since \(p_x\) depends continuously on \(x\), \(r\) is continuous, and \(r(x)=x\) for \(x\in \partial P\).

  Let
  \[
    H(x,t)=(1-t)x+tr(x).
  \]
  It is clear that \(H\) fixes \(\partial P\setminus C\). To see that \(H\) is a strong deformation retraction of \(P\setminus C\) onto \(\partial P\setminus C\), we need to check that no point of the line segment \([x,r(x)]\) lies in \(C\).

  For every \(y\in [x,r(x)]\), we need to show that \(y\notin C\), that is, \(b(y)>0\). Since \(x\in [p_x,y]\), by the convexity of \(b\),
  \[
    b(x)\leq \max\{b(p_x),b(y)\}.
  \]
  Since \(b(x)>b(p_x)\), we have
  \[
    b(y)\geq b(x)>0.\qedhere
  \]
\end{proof}

\begin{corollary}\label{cor:bounded-subcomplex}
  Let \(V\) be a Euclidean space, and let \(P\subset V\) be a finite pointed polyhedral complex. Let \(P^b\) be the union of all bounded cells of \(P\). Then \(P^b\) is a strong deformation retract of \(P\). The deformation retraction maps each cell into itself.
\end{corollary}
\begin{proof}
  We first consider the case where \(P\) is a single unbounded polyhedron, and claim that \(\partial P\) is a strong deformation retract of \(P\).
  Consider the homogenization of \(P\) in \(V\oplus \R\):
  \[
    \widehat{P}\coloneqq \overline{\operatorname{cone}(P\times \{1\})}\subset V\oplus \R.
  \]
  Let \(t\) be the last coordinate. Then
  \[
    \widehat{P}\cap \{t=1\}=P\times \{1\},
  \]
  and
  \[
    \widehat{P}\cap \{t=0\}=\operatorname{rec}(P)\times\{0\}.
  \]

  Since \(P\) is pointed, so is \(\widehat{P}\). Hence there is a linear functional \(\ell\) such that
  \[\ell(v)>0\qquad\text{for all }v\in\widehat{P}\setminus\{0\}.\]

  Let
  \[
    \overline{P}=\widehat{P}\cap \{\ell=1\}.
  \]
  The set \(\overline{P}\) is a polytope, since \(\ell\) is strictly positive on \(\widehat{P}\setminus\{0\}\).
  Conceptually speaking, this is a projective compactification of \(P\). The hyperplane \(\{t=0\}\) plays the role of the hyperplane at infinity.

  Let \(C=\overline{P}\cap \{t=0\}\). Since \(P\) is unbounded, \(\widehat{P}\cap\{t=0\}\) is a nontrivial cone, hence \(C\) is nonempty.

  The homeomorphism \(P\cong\overline{P}\setminus C\) is provided by the map
  \[
    x\mapsto \frac{(x,1)}{\ell(x,1)}.
  \]
  Under this homeomorphism, the nonempty faces \(F\) of \(P\) correspond bijectively to the nonempty faces of \(\overline{P}\) not contained in \(C\), via
  \[
    F\mapsto \overline{F}=\widehat{F}\cap \{\ell=1\}.
  \]
  In particular, \(\partial P\) corresponds to \(\partial \overline{P}\setminus C\).
  The strong deformation retraction is now provided by \cref{lem:convex-deletion}.

  Now assume that \(P\) is a polyhedral complex. Since the deformation retraction fixes the relative boundary pointwise, we may remove the relative interiors of all unbounded cells \(F\) of \(P\) in decreasing order of dimension. The order of the deformations ensures that, when dealing with \(F\), \(F\) is maximal among the remaining cells, since any cell that contains \(F\) must also be unbounded. The deformation retraction then extends to the whole complex by the identity.
\end{proof}

\begin{corollary}\label{cor:fan-minus-cone}
  Let \(\Sigma\) be a fan in a Euclidean space \(V\), and let \(K\subset V\) be a subset such that \(K\cap \sigma\) is a closed convex cone for each \(\sigma\in\Sigma\). Let
  \[
    \Sigma_K=\{\sigma\in \Sigma\mid \sigma\cap K=\{0\}\}.
  \]
  Then \(\Sigma_K\cap \mathbb{S}\) is a strong deformation retract of \(\Sigma\setminus K\), where \(\mathbb{S}\) is the unit sphere of \(V\).
\end{corollary}
\begin{proof}
  By radial projection, it suffices to show that \(\Sigma_K\cap \mathbb{S}\) is a strong deformation retract of
  \[
    (\Sigma\cap \mathbb{S})\setminus K.
  \]

  Each spherical cell \(P_\sigma=\sigma\cap \mathbb{S}\) is homeomorphic to a polytope. This is because \(\sigma\) is pointed, so we can choose a linear functional \(\ell\) that is strictly positive on \(\sigma \setminus\{0\}\). Then \(P_\sigma=\sigma\cap \mathbb{S}\) is homeomorphic to \(\sigma\cap\{\ell=1\}\).

  By \cref{lem:convex-deletion}, when \(\sigma\cap K\neq \{0\}\),
  \[
    \partial P_\sigma\setminus K
  \]
  is a strong deformation retract of \(P_\sigma\setminus K\). Since the deformation retraction fixes the relative boundary pointwise, we may, as in the proof of \cref{cor:bounded-subcomplex}, remove the relative interiors of all such cells \(P_\sigma\) in decreasing order of dimension. The remaining subcomplex is precisely \(\Sigma_K\cap \mathbb{S}\).
\end{proof}

\begin{remark}\label{rem:retraction-pairs}
  Since the deformation retractions in the previous corollaries map each cell into itself, the conclusions also hold for pairs of spaces.
\end{remark}

\section{From positivity of the \texorpdfstring{\(g\)}{g}-polynomial to topological vanishing}\label{sec:topological-reduction}
Throughout the paper, we assume that \(\M\) is a connected matroid of rank \(r\) on the ground set \(E=[n]=\{1,2,\ldots,n\}\). We use the following definition of the \(g\)-polynomial of \(\M\) \cite{speyer2009matroid,fink2012kclasses,BergetEurSpinkTseng2023}:
\[
  g_\M(t)=-\chi(X_E, \lambda_{-1-t}\mathcal{S}_\M\lambda_{-1}\mathcal{Q}_\M^{\vee}).
\]
Here \(X_E\) is the permutohedral variety on \(E\). We denote the permutohedral fan by \(\Sigma_E\).

We represent an element \(a\in K(X_E)\) by the function
\[
  g_a:\Sigma_E\to \Z,\qquad g_a(\sigma)=\chi(a[\mathcal{O}_{V(\sigma)}]),
\]
called the \emph{Grothendieck weight} of \(a\) \cite{wang2026grothendieckweights}. Here \(V(\sigma)\) is the orbit closure corresponding to \(\sigma\).

We use the following product rule for Grothendieck weights \cite[Theorem~1.2]{wang2026grothendieckweights}. For any two Grothendieck weights \(g_1,g_2\) on \(X_{E}\), we have
\[
  \chi(g_1g_2)=\sum_{\substack{(\sigma+w)\cap \tau\neq\varnothing\\\sigma\cap\tau=\{0\}}}(-1)^{\dim(\sigma+w)\cap\tau}g_1(\sigma)g_2(\tau),
\]
where \(w\in N_\R\) is a generic vector.

\begin{lemma}
  The Grothendieck weights of \(\lambda_{-1-t}\mathcal{S}_\M\) and \(\lambda_{-1}\mathcal{Q}_\M^\vee\) are
  \[
    \tau\mapsto (-t)^{C(\ind_\tau \M)}
  \]
  and
  \[
    \sigma\mapsto \mathbf{1}_{\sigma\in \Sigma_\M}.
  \]
  Here \(\ind_\tau \M\) is the initial matroid, and \(C\) denotes the number of coloops.
\end{lemma}
\begin{proof}
  By \cite[Proposition~5.11]{BergetEurSpinkTseng2023}, the Cremona involution \(\operatorname{crem}\) of \(X_E\) satisfies
  \[
    \operatorname{crem}[\mathcal{S}_\M]=[\mathcal{Q}_{\M^*}^\vee].
  \]
  By \cite[Corollary~9.1(2)]{wang2026grothendieckweights}, the Grothendieck weight of \(\lambda_{-1-t}\mathcal{Q}_\M^\vee\) is
  \[
    \tau\mapsto (-t)^{|\Loop(\ind_\tau \M)|}.
  \]
  Taking \(t=0\) gives the second statement. The Cremona involution maps \(\tau\) to \(-\tau\), so the Grothendieck weight of \(\lambda_{-1-t}\mathcal{S}_\M\) is
  \[
    \tau\mapsto (-t)^{|\Loop(\ind_{-\tau} \M^*)|}.
  \]
  Since \(\ind_{-\tau} \M^*=(\ind_\tau \M)^*\), the first statement follows.
\end{proof}

To shorten the notation, let
\[
  \Gamma_w=\{(\sigma,\tau)\in \Sigma_\M\times \Sigma_E|(\sigma+w)\cap\tau\neq\varnothing,\sigma\cap\tau=\{0\}\}.
\]
Putting everything together, we have
\[
  g_\M(t)=-\sum_{(\sigma,\tau)\in \Gamma_w} (-1)^{\dim (\sigma+w)\cap\tau}(-t)^{C(\ind_\tau \M)}.
\]

If we write
\[
  g_\M(t)=\sum_i g_i t^i,
\]
then
\[
  g_i=(-1)^{i-1}\sum_{\substack{(\sigma,\tau)\in \Gamma_w\\C(\ind_\tau\M)=i}} (-1)^{\dim (\sigma+w)\cap\tau}.
\]

We further split the sum by the coloop set itself. For any \(S\subseteq E\), define
\[
  g_S=(-1)^{|S|-1}\sum_{\substack{(\sigma,\tau)\in \Gamma_w\\\operatorname{Coloop}(\ind_\tau\M)=S}} (-1)^{\dim (\sigma+w)\cap\tau}.
\]
Then it is clear that \(g_i=\sum_{|S|=i} g_S\). If one can prove that all the \(g_S\) are nonnegative, then the positivity of the \(g\)-polynomial follows. The quantity \(g_S\) depends on \(w\) in general, but we omit \(w\) for simplicity.

Next, we rewrite \(g_S\) as the Euler characteristic of a pair of spaces. Guided by the sum above, we define
\[
  Y_{\leq S}=\bigcup_{\substack{\sigma\in \Sigma_\M,\tau\in\Sigma_E\\(\sigma+w)\cap \tau\neq \varnothing\\\operatorname{Coloop}(\ind_\tau\M)\subseteq S}}(\sigma^\circ+w)\cap\tau^\circ
\]
and
\[
  Y_{<S}=\bigcup_{e\in S} Y_{\leq S\setminus \{e\}}.
\]

Equivalently,
\[
  Y_{\leq S}=\{z\in w+\Sigma_\M|\operatorname{Coloop}(\ind_z \M)\subseteq S\}.
\]

The description in terms of \((\sigma,\tau)\) gives a polyhedral structure on the space \(Y_{\leq S}\). Note that \(\sigma\cap \tau=\{0\}\) if and only if \((\sigma+w)\cap \tau\) is a bounded polytope. Thus the quantity \(g_S\) is nothing but
\[
  (-1)^{|S|-1}\chi(Y_{\leq S}^b,Y_{<S}^b).
\]
Here the superscript \(b\) denotes the union of the bounded cells.

Since every polyhedral cell in \(Y_{\leq S}\) is pointed, we have, by \cref{cor:bounded-subcomplex},
\[
  \chi(Y_{\leq S}^b,Y_{<S}^b)=\chi(Y_{\leq S},Y_{<S}).
\]

The inequality \(g_S\geq 0\) is equivalent to saying that \((-1)^{|S|-1}\chi(Y_{\leq S}, Y_{<S})\geq 0\). It is natural to strengthen it to a homological vanishing statement. In particular, the following proposition implies \cref{thm:Speyer-conjecture}.

\begin{proposition}\label{prop:Y_S-vanishing}
  For any nonempty proper subset \(S\subset E\),
  \[
    H_i(Y_{\leq S},Y_{<S};\Q)=0 \qquad \text{for all }i\neq |S|-1.
  \]
\end{proposition}

The proof of \cref{prop:Y_S-vanishing} will be completed at the end of \cref{sec:general-overview}.

\section{A symmetric model}\label{sec:symmetric-model}

The pair we obtained in the previous section has an obvious drawback: it does not treat \(\M\) and \(\M^*\) symmetrically, although \(g_\M=g_{\M^*}\) \cite{speyer2009matroid}. To fix this, we introduce another pair of spaces, which is homotopy equivalent to the original pair.

Recall that \(N=N_E\) is the lattice in which the Bergman fans live. Take two copies of \(N\), and denote by
\[
  \mu:N_\R\times N_\R\to N_\R,\quad \mu(x,y)=x+y
\]
the addition map. For a nonempty proper subset \(S\) of \(E\), let \(C_S\subset N_\R\) be the coordinate cone generated by \(\bar{e}_i\), \(i\in S\).

Consider the following pair:
\[
  X_S=\{z\in \Sigma_\M\times \Sigma_{\M^*}|\mu(z)+w\in C_S\}, \quad \partial X_{ S}=\{z\in \Sigma_\M\times \Sigma_{\M^*}|\mu(z)+w\in \partial C_S\}.
\]

In other words,
\[
  X_S=(\Sigma_\M\times \Sigma_{\M^*})\cap \mu^{-1}(C_S-w).
\]

\begin{proposition}\label{prop:sym-model}
  For any nonempty proper subset \(S\subsetneq E\), the projection map \(\pi:(x,y)\mapsto w+x\) is a homotopy equivalence of pairs
  \[
    (X_S,\partial X_S)\simeq (Y_{\leq S},Y_{<S}).
  \]
\end{proposition}

\begin{remark}
  Such a model is constructed by an \emph{incidence resolution}. Recall the relaxed Bergman fan \(\Sigma_{\M,S}\) from \cref{subsec:bergman-fans}. It is clear that
  \[
    Y_{\leq S}=(-\Sigma_{\M^*,S})\cap(w+\Sigma_\M).
  \]

  By \cref{lem:relaxed-bergman-fan}, we have \(\Sigma_{\M,S}=\Sigma_\M-C_S\). Thus, to separate \(\Sigma_{\M^*}\), \(C_S\) and \(\Sigma_\M\), we consider the larger space
  \[
    \{(x,y,s)\in \Sigma_\M\times\Sigma_{\M^*}\times C_S|w+x=-y+s\}.
  \]
  Eliminating the variable \(s\), we obtain the symmetric model.
\end{remark}

\begin{lemma}\label{lem:projection-fibers}
  The map \(\pi:X_S\to Y_{\leq S}\) is cell-wise affine and surjective, and its fibers are contractible. The same conclusion holds for \(\pi|_{\partial X_S}:\partial X_S\to Y_{<S}\).
\end{lemma}
\begin{proof}
  Note that the fiber of the projection over \(a\in Y_{\leq S}\) is
  \begin{align*}
    \pi^{-1}(a)&=\{(x,y)\in\Sigma_\M\times\Sigma_{\M^*}|x+y+w\in C_S,a=w+x\}\\
    &=\{(a-w,y)\in\Sigma_\M\times\Sigma_{\M^*}|a+y\in C_S\}\\
    &\simeq C_S \cap (a+\Sigma_{\M^*}).
  \end{align*}
  Similarly, for \(a\in Y_{<S}\),
  \[
    \pi^{-1}(a)\cap \partial X_S \simeq \partial C_S \cap (a+\Sigma_{\M^*}).
  \]

  It is clear that \(\pi\) is cell-wise affine.
  To show that \(\pi\) is surjective, it suffices to show that \(\Sigma_{\M^*,S}=\Sigma_{\M^*}-C_S\) and \(\Sigma_{\M^*,<S}=\Sigma_{\M^*}-\partial C_S\). This is \cref{lem:relaxed-bergman-fan} applied to \(\M^*\).

  Since \(C_S\), \(\partial C_S\) and \(\Sigma_{\M^*}\) are tropically convex by \cref{lem:cone-tropically-convex,prop:bergman-tropically-convex}, so are their intersections. Thus both spaces are tropically convex. In particular, they are contractible by \cref{prop:tropical-convexity}.
\end{proof}

We need the following general lemma.

\begin{lemma}\label{lem:contractible-fiber-homotopy-equivalence}
  Let \(f:X\to Y\) be a surjection between two finite polyhedral complexes such that \(f\) restricts to an affine linear map on every cell of \(X\). If each fiber of \(f\) is contractible, then \(f\) is a homotopy equivalence.
\end{lemma}
\begin{proof}
  By Whitehead's theorem \cite[Theorem~4.5]{hatcher2002algebraic}, we only need to show that \(f\) is a weak homotopy equivalence. By McCord's theorem \cite[Theorem~6, p.~467]{mccord1966singular}, if \(Y\) admits a topological basis \(\mathcal U\) such that for each \(U\in \mathcal{U}\), both \(U\) and \(f^{-1}(U)\) are weakly contractible, then \(f\) is a weak homotopy equivalence. In fact, McCord's theorem only requires that \(f^{-1}(U)\to U\) be a weak homotopy equivalence.

  To show that such a topological basis exists, for any \(y\in Y\), choose \(\varepsilon>0\) sufficiently small such that for every closed cell \(\sigma\in X\),
  \begin{equation}\label{eq:nerve-condition}
    f(\sigma)\cap \overline{B}_\varepsilon(y)\neq \varnothing \Longleftrightarrow y\in f(\sigma).
  \end{equation}
  In other words, \(\overline{B}_\varepsilon(y)\) avoids every \(f(\sigma)\) for \(\sigma\in X\) such that \(y\not\in f(\sigma)\). This is possible since there are only finitely many closed cells \(\sigma\), and each \(f(\sigma)\) is a closed polyhedron.

  We claim that \(\{{B}_\varepsilon(y)\cap Y\}\) is the desired basis, where \(y\) ranges over all points of \(Y\) and \(\varepsilon\) ranges over all sufficiently small positive numbers such that \cref{eq:nerve-condition} holds. It is clear that each \({B}_\varepsilon(y)\cap Y\) is contractible as it is star-shaped. We need to show that
  \[
    f^{-1}(\overline{B}_\varepsilon(y)) \text{ is contractible.}
  \]

  We use the nerve theorem \cite[Theorem~10.7]{bjorner1995topological} (see also \cite[Theorem~3.1]{bauer2023unified} for finite covers by closed convex sets) to show this. We claim that
  \[
    \{\sigma\cap f^{-1}(\overline{B}_\varepsilon(y))\}_\sigma
  \]
  has the same nerve as
  \[
    \{\sigma\cap f^{-1}(y)\}_\sigma.
  \]
  But this is exactly \cref{eq:nerve-condition}, since the intersection of closed cells is another closed cell. Moreover, we claim that each nonempty intersection is a closed convex set, hence contractible. This is because \(f\) is cell-wise affine, so for any cell \(\tau\in X\),
  \[
    \tau\cap f^{-1}(\overline B_\varepsilon(y)) =(f|_\tau)^{-1}(\overline B_\varepsilon(y))
  \]
  is convex, as \(\overline B_\varepsilon(y)\) is convex.

  We conclude that
  \[
    f^{-1}(\overline{B}_\varepsilon(y))\simeq f^{-1}(y)
  \]
  and the latter is contractible. To pass from the closed balls to open balls, note that
  \[
    f^{-1}({B}_\varepsilon(y))=\bigcup_{0<\delta<\varepsilon}f^{-1}(\overline{B}_\delta(y)),
  \]
  thus any continuous map from a sphere to \(f^{-1}({B}_\varepsilon(y))\) must have image in some \(f^{-1}(\overline{B}_\delta(y))\), so any such map is null-homotopic. In other words, \(f^{-1}({B}_\varepsilon(y))\) is weakly contractible.
\end{proof}

Finally, we need a standard result.
\begin{lemma}\label{lem:homotopy-equivalence-of-pairs}
  Suppose
  \[
    f:(X,A)\to(Y,B)
  \]
  is a continuous map between CW pairs. If
  \[
    f:X\to Y,\qquad f|_A:A\to B
  \]
  are both homotopy equivalences, then \(f\) is a homotopy equivalence of pairs.
\end{lemma}
\begin{proof}
  This is the second proposition of \cite[Chapter~6, \S5]{may1999concise}.
\end{proof}

\begin{proof}[Proof of \cref{prop:sym-model}]
  By \cref{lem:contractible-fiber-homotopy-equivalence,lem:homotopy-equivalence-of-pairs}, we only need to show that the fibers \(\pi^{-1}(a)\) and \(\pi^{-1}(a)\cap \partial X_S\) are contractible. This was established in \cref{lem:projection-fibers}.
\end{proof}

As a corollary, the following proposition implies \cref{prop:Y_S-vanishing}, and hence \cref{thm:Speyer-conjecture}.
\begin{proposition}\label{cor:X_S-vanishing}
  For any nonempty proper subset \(S\subset E\),
  \[
    H_i(X_S,\partial X_S;\Q)=0 \qquad\text{for all }i\neq |S|-1.
  \]
\end{proposition}

The proof of \cref{cor:X_S-vanishing} will be completed at the end of \cref{sec:general-overview}. For \(i>|S|-1\), the vanishing follows from the following dimension bound.
\begin{lemma}\label{lem:X_S-dimension}
  For sufficiently generic \(w\),
  \[
    \dim X_S\leq |S|-1.
  \]
\end{lemma}
\begin{proof}
  By definition, \(X_S\) is a finite union of polyhedra of the form
  \[
    \gamma\cap \mu^{-1}(C_S-w),\qquad \gamma\in \Sigma_\M\times \Sigma_{\M^*}.
  \]
  We want to show that such cells have dimension at most \(|S|-1\).

  Since \(w\) is sufficiently generic, we can assume \(\mu(\gamma)\) and \(C_S-w\) are transverse to each other. More precisely, we may assume that \(w\) avoids all proper subspaces of \(N_\R\) of the form
  \[
    \mu(\spn\gamma)+\spn C_S,\qquad \gamma\in\Sigma_\M\times\Sigma_{\M^*}.
  \]
  There are only finitely many such subspaces as \(\gamma\) and \(S\) vary.

  If \(\gamma\) meets \(X_S\), then \(w\in\mu(\spn\gamma)+\spn C_S\), so this sum equals \(N_\R\). In other words, the composite
  \[
    \varphi:\spn\gamma\xrightarrow{\mu} N_\R\longrightarrow N_\R/\spn C_S
  \]
  is surjective. Note that \(\gamma\cap X_S\) lies in \(\varphi^{-1}([-w])\), so its dimension is at most \(\dim \ker\varphi\). Since the product fan has dimension \((r-1)+(n-r-1)=n-2\), we obtain
  \[
    \dim(\ker \varphi)= \dim\gamma-(n-1-|S|)\leq (n-2)-(n-1-|S|)=|S|-1.
  \]
  Since \(X_S\) is a finite union of these polyhedra, \(\dim X_S\leq |S|-1\).
\end{proof}

\section{A local vanishing theorem}\label{sec:local-vanishing}
\subsection{The statement}
To see that the local vanishing statement arises naturally in proving the vanishing statement in \cref{cor:X_S-vanishing}, we first consider the case \(S=E\setminus e\) (we identify \(e\) with \(\{e\}\) for convenience), where \(e\in E\) is defined by
\[
  w_e=\min_{i\in E}w_i.
\]

In this case, \(C_S\) is a full-dimensional pointed cone. More precisely, \(C_S\) is now defined by \(x_i\geq x_e\) for every \(i\in E\). In particular, \(w\in \operatorname{int}C_S\), or \(0\in \operatorname{int}(C_S-w)\). Therefore, the space
\[
  X_S=(\Sigma_\M\times \Sigma_{\M^*})\cap \mu^{-1}(C_S-w)
\]
is star-shaped about \(0\).

To use the radial projection, we need to check when a ray hits \(\partial X_S\). Let \(v\in (\Sigma_\M\times\Sigma_{\M^*})\cap \mathbb{S}\), where \(\mathbb{S}\) is the unit sphere. Then
\[
  tv\in X_S,\quad t>0
\]
is equivalent to saying that
\[
  \mu(tv)+w\in C_S\quad \text{or equivalently}\quad t\mu(v)_i+w_i\geq t\mu(v)_e+w_e.
\]
Rewrite the inequality as
\begin{equation}\label{eq:ray-in-X_S}
  t(\mu(v)_e-\mu(v)_i)\leq w_i-w_e,\qquad\text{for all }i\in E\setminus e.
\end{equation}

We claim that there is a finite \(t>0\) such that the inequality becomes an equality if and only if
\[
  b_e(v)\coloneqq \mu(v)_e-\min_{i\in E}\mu(v)_i>0.
\]

Indeed, for each \(i\in E\setminus e\), there are only two possibilities for the inequality \cref{eq:ray-in-X_S}: either \(\mu(v)_e-\mu(v)_i\leq 0\), in which case the inequality always holds strictly; or \(\mu(v)_e-\mu(v)_i>0\), in which case the inequality holds only for small \(t\) and becomes an equality at a finite \(t\), after which the ray leaves \(X_S\). The ray hits \(\partial X_S\) if and only if all inequalities hold and one of them becomes an equality. This is equivalent to saying that \(\mu(v)_e-\mu(v)_i>0\) for at least one \(i\), that is, \(b_e(v)>0\).

Since the ray leaves \(X_S\) once some inequality becomes an equality, every ray with \(b_e(v)>0\) meets \(\partial X_S\) in exactly one point, which depends continuously on \(v\). Thus the radial projection \(z\mapsto \tfrac{z}{|z|}\) restricts to a homeomorphism
\[
  \partial X_S\cong (\Sigma_\M\times \Sigma_{\M^*})\cap \mathbb{S}\cap \{b_e>0\}.
\]

Combined with the fact that \(X_S\) is contractible, the long exact sequence shows that the vanishing statement in \cref{cor:X_S-vanishing} is nothing but the following statement
\[
  \widetilde{H}_i\bigl((\Sigma_\M\times \Sigma_{\M^*})\cap \mathbb{S}\cap \{b_e>0\};\Q\bigr)=0\qquad\text{for all }i\neq |S|-2.
\]

Note that \(\delta=[b_e]\) is exactly the class \(\delta\) on the conormal fan of Ardila, Denham, and Huh \cite[Section~1.2]{ardila2023lagrangian}.

\getkeytheorem{def:wkd}

We will choose the marking to simplify the cochain calculations below.

\begin{remark}\label{rem:wkd-marking}
  The existence of WKD is independent of the marking. In fact, a change of marking preserves all properties of \(A,D,F\).
\end{remark}

A divisor \(B\) is \emph{nef} if it is represented by a PL convex function on \(\Sigma\), where convexity is understood in the sense of Adiprasito, Huh, and Katz \cite{adiprasito2018hodge}. It is \emph{big} if \(\deg(B^d)>0\). Note that the \(\delta\) class is big and nef. Nefness is clear from the representative \(b_e\), and bigness follows from
\[
  \deg(\delta^{n-2})=\beta(\M)>0,
\]
since \(\M\) is connected; see \cite[Proposition~4.9]{ardila2023lagrangian} for the equality and \cite{crapo1967higher} for the positivity.

\getkeytheorem{conj:wkd}

\begin{remark}
  For an ample divisor \(B\), take \(A=B\) and \(D=F=0\) on the original fan. In \cref{thm:wkd-realizable}, we prove WKD for big divisors represented by ambient convex PL functions on rational quasi-projective subdivisions of realizable Bergman fans.
\end{remark}

\getkeytheorem{thm:local-vanishing}

Note that in the preceding example, \(d=\dim(\Sigma_\M\times \Sigma_{\M^*})=(r-1)+(n-r-1)=n-2\), so \(|S|-2=n-1-2=d-1\).

\subsection{The idea of the proof}

The proof of \cref{thm:local-vanishing} is based on the idea of carrying out a Bochner-type argument on the \(E_1\) page of Deligne's weight spectral sequence \cite{deligne1971hodge}. The same idea can be used to prove a \(pq\) version of the local vanishing theorem, which will be carried out in forthcoming joint work with Seungkyu Lee and Botong Wang.

To make sure every step is motivated, we start from the most basic fact that the homology group of \(\Sigma\cap \mathbb{S}\cap \{b>0\}\) can be computed by cellular chains, or by cellular cochains by duality. To simplify the argument, we first assume the following lemma, which will be proved at the end of the section.

\begin{lemma}[store=lem:positive-fan-reduction]\label{lem:positive-fan-reduction}
  Suppose \(\Sigma\) is a tropical \(d\)-fan, and \(b\geq0\) is a PL convex function on the ambient space that is linear on each cone of \(\Sigma\). Let \(\Sigma_+\) be the full subfan generated by the rays \(\rho\) of \(\Sigma\) such that \(b(u_\rho)>0\), where \(u_\rho\) is a vector in that ray. Then the inclusion map induces a homotopy equivalence
  \[
    \Sigma_+\cap \mathbb{S}\simeq\Sigma\cap \mathbb{S}\cap \{b>0\}.
  \]
\end{lemma}

To write down the cellular cochain complex of \(\Sigma_+\), we first need to choose orientations; here we fix a linear order on \(\Sigma_+(1)\). For a cone \(\sigma\in \Sigma_+\) and its codimension \(1\) face \(\tau\), the \emph{incidence number} \([\sigma:\tau]\) is defined to be \((-1)^i\), where \(i\) is the index in the following expression:
\[
  \sigma(1)=\{\rho_0<\rho_1<\cdots<\rho_k\},\qquad \tau(1)=\{\rho_0<\rho_1<\cdots<\widehat{\rho_i}<\cdots<\rho_k\}.
\]
We also define \([\sigma:\tau]=0\) if \(\tau\) is not a codimension \(1\) face of \(\sigma\), and \([\rho:\{0\}]=1\) for each \(\rho\in \Sigma_+(1)\).

Each \(k\)-dimensional cone corresponds to a \((k-1)\)-dimensional cell in the spherical complex. Define
\[
  C^i=\operatorname{Hom}\left(\bigoplus_{\sigma\in \Sigma_+(i)} \R [\sigma],\R\right)
\]
and \(d:C^i\to C^{i+1}\) by
\[
  d(c)(\sigma)=\sum_{\tau\lessdot \sigma}[\sigma:\tau]c(\tau).
\]
Here \(\tau\lessdot \sigma\) means that \(\tau\) is a codimension \(1\) face of \(\sigma\). Note that the map \(C^0\to C^1\) is exactly the augmentation map. We conclude that
\[
  H^i(C^\bullet)=\widetilde{H}^{i-1}(\Sigma_+\cap \mathbb{S};\R).
\]

Our goal is to show that the complex \(C^\bullet\) is exact in degrees \(i<d\). A basic tool is Eckmann's combinatorial Hodge theorem for chain complexes \cite{eckmann1944harmonische}: if we choose an inner product on each \(C^i\), then each cohomology class is represented by a unique \emph{harmonic element}, i.e., an element \(c\) such that \(dc=d^\dagger c=0\), where \(d^\dagger\) is the adjoint of \(d\).

The problem is to choose an appropriate inner product on \(C^\bullet\) such that \(d^\dagger\) carries enough information to conclude the vanishing.

The naive choice of the inner product on \(C^i\)
\[
  (c,c')=\sum_{\sigma\in\Sigma_+(i)}c(\sigma)c'(\sigma)
\]
does not work: the adjoint of \(d\) does not say anything about \(\Sigma_+\).

For the proof of \cref{thm:local-vanishing}, we work on a quasi-projective subdivision on which \(B=[b]\) admits a weak Kodaira decomposition. This preserves the Lorentzian property (see \cref{subsec:lorentzian-fans}) and leaves the space \(\Sigma\cap\mathbb S\cap\{b>0\}\) unchanged. We denote the subdivided fan again by \(\Sigma\) and form \(\Sigma_+\) on this fan.

We want each positive ray to contribute with coefficient one in the expression for \(B\). By \cref{rem:wkd-marking}, we may replace \(u_\rho\) by \(u_\rho/b(u_\rho)\) on each positive ray, leaving the other marked vectors unchanged. We use the induced markings and weights on all stars. Then
\[
  B=\sum_{\rho\in\Sigma_+(1)}x_\rho.
\]

We use an arbitrary ample class \(A\) for flexibility. Let \(a_\sigma\in A^1(\Sigma^\sigma)\) be the restriction of \(A\) to the star fan \(\Sigma^\sigma\), and let
\[
  V_\sigma=\frac{\deg_\sigma(a_\sigma^{s})}{s!},\qquad s=d-\dim\sigma.
\]
Here \(\deg_\sigma\) is the degree map of \(\Sigma^\sigma\).

We define an inner product on \(C^i\) by
\[
  (c,c')=\sum_{\sigma\in \Sigma_+(i)} V_\sigma c(\sigma)c'(\sigma).
\]

\begin{remark}
  Compare this with the \(L^2\) inner product in K\"ahler geometry: for two functions \(f\) and \(g\),
  \[
    (f,g)=\int f \star g=\int fg \ d\mathrm{vol}, \qquad d\mathrm{vol}=\frac{\omega^d}{d!}.
  \]
\end{remark}

Under this inner product, the adjoint of \(d\) has a beautiful interpretation: it is related to the Gysin maps between Chow rings. To state it, we introduce an auxiliary complex
\[
  C_1^i=\bigoplus_{\sigma\in \Sigma_+(i)} A^1(\Sigma^\sigma)_\R,
\]
whose differential \(d:C_1^i\to C_1^{i+1}\) is given by the restriction maps:
\[
  dc(\sigma)=\sum_{\tau\lessdot \sigma}[\sigma:\tau] R_{\tau\sigma}c(\tau),\qquad R_{\tau\sigma}:A^1(\Sigma^\tau)_\R\to A^1(\Sigma^\sigma)_\R.
\]

The Lorentzian property of \(\Sigma\) is used only to provide an ``inner product'' (a positive semidefinite symmetric bilinear form) on \(C_1^i\), via the Hodge--Riemann relation. Since each \(\Sigma^\sigma\) is Lorentzian, we only describe the bilinear form on one summand; the full bilinear form is the sum of those on the summands.

Suppose \(\Sigma\) is a Lorentzian tropical \(d\)-fan and \(a\in A^1(\Sigma)\) is an ample class. Since \(\Sigma\) is Lorentzian, the bilinear form
\[
  Q(x,y)=\deg(a^{d-2}xy)
\]
is well-defined when \(d\geq 2\) and has at most one positive eigenvalue.

Since \(\deg(a^d)>0\), every element \(x\in A^1(\Sigma)_\R\) admits a primitive decomposition
\[
  x=\lambda a+p,\qquad \deg(pa^{d-1})=0.
\]

Define
\[
  \star:A^1(\Sigma)_\R\to A^{d-1}(\Sigma)_\R
\]
by
\[
  \star a = \frac{a^{d-1}}{(d-1)!},\qquad \star p=-p \frac{a^{d-2}}{(d-2)!},
\]
extended to all \(x\) by linearity. When \(d=1\), we define \(\star p=0\). Then we define
\[
  (x,y)=\deg(x\star y).
\]

\begin{lemma}[store=lem:Lorentzian-to-form]\label{lem:Lorentzian-to-form}
  If \(\Sigma\) is Lorentzian, then the form defined above is positive semidefinite.
\end{lemma}

We also write \(C_0^i\) for \(C^i\), since \(A^0\) is just the group of constants. We define a Gysin map \(\delta:C_0^i\to C_1^{i-1}\) by
\[
  \delta c(\tau)=\sum_{\sigma\gtrdot \tau}[\sigma:\tau] G_{\sigma\tau}c(\sigma),\qquad G_{\sigma\tau}:A^0(\Sigma^\sigma)_\R\to A^1(\Sigma^\tau)_\R.
\]

Finally, we denote by \(L:C^i_0\to C^i_1\) the Lefschetz operator of \(A\):
\[
  Lc (\sigma)=c(\sigma)a_\sigma.
\]
The adjoint of \(L\), denoted by \(\Lambda:C^i_1\to C^i_0\), has the following expression:
\[
  \Lambda c(\sigma) = \frac{\deg_\sigma(c(\sigma)a_\sigma^{s-1})}{(s-1)!V_\sigma},\qquad s=d-i,
\]
and \(\Lambda c=0\) when \(i=d\).
This formula can be checked directly from the definitions of the star operator and of the adjoint operator.

We also set \(\Lambda c=0\) if \(c\in C_0^i\). Now we can state the relations between these operators. The proof is postponed to the next subsection. As before, \(\dagger\) denotes the adjoint operator.

\begin{remark}
  Note that the existence of the adjoint operators relies only on the nondegeneracy of the inner product on \(C_0^i\). More conceptually, if \(T:V\to W\) is a linear map, \(V\) and \(W\) are both equipped with bilinear forms, and the form on \(V\) is nondegenerate, then the operator \(T^\dagger\) given by
  \[
    (Tx,y)=(x,T^\dagger y)
  \]
  is well defined, by the nondegeneracy of the form on \(V\).
\end{remark}

\begin{lemma}[name={K\"ahler identities}, store=lem:adjoint-relation]\label{lem:adjoint-relation}
  We have
  \[
    d^\dagger=[\Lambda,\delta],\qquad \delta^\dagger = [d,\Lambda].
  \]
\end{lemma}

In the statement above, \(d^\dagger\) refers to the adjoint of the differential map on \(C_0^\bullet\).

Similarly to \(L\), we write \(B\) for the operator of multiplication by \(B_\sigma\). The following identity is the key fact.

\begin{lemma}[name={Cartan's identity}, store=lem:Cartan-identity]\label{lem:Cartan-identity}
  We have
  \[
    d\delta+\delta d = B.
  \]
\end{lemma}

\begin{remark}
  The proof of Cartan's identity will show that
  \[
    d\delta_\rho+\delta_\rho d=x_\rho,\qquad \rho\in \Sigma_+(1),
  \]
  where \(x_\rho\) denotes multiplication by \((x_\rho)_\tau\) on the \(\tau\) component, and \(\delta_\rho\) denotes the \(\sigma=\tau+\rho\) part of \(\delta\):
  \[
    \delta_\rho c(\tau)=\sum_{\sigma=\tau+\rho}[\sigma:\tau] G_{\sigma\tau}c(\sigma).
  \]

  This will be used in the proof below.
\end{remark}

The vanishing is a formal consequence of the identities above.

\begin{proof}[Proof of \cref{thm:local-vanishing}]
  We now let \(A\) be the ample class in the WKD for \(B\).
  By \cref{lem:positive-fan-reduction} and Eckmann's result, we only need to show that every harmonic element of \(C_0^i\) vanishes for \(i<d\). Let \(f\) be a harmonic element of \(C_0^i\), \(i<d\), that is, \(df=d^\dagger f=0\).

  By \cref{lem:adjoint-relation}, \(\Lambda\delta f=0\). Cartan's identity shows that
  \[
    \delta^\dagger \delta f=[d,\Lambda]\delta f=-\Lambda (Bf).
  \]
  Thus,
  \[
    \|\delta f\|^2=-(\Lambda Bf, f).
  \]
  But
  \[
    (\Lambda Bf,f)=\sum_{\sigma\in \Sigma_+(i)}\frac{\deg_\sigma(B_\sigma a_\sigma^{s-1})}{(s-1)!}f(\sigma)^2\geq 0,
  \]
  since \(B\) is nef and \(A\) is ample. Thus \(\delta f\) is in the radical, so \((\Lambda Bf,f)=0\). However,
  \[
    (\Lambda Bf,f)=(Bf,Lf)=(Lf,Lf)+(Df,Lf)+(Ff,Lf).
  \]
  Suppose \(f\neq 0\). It is clear that \((Lf,Lf)>0\), and we claim that both \((Df,Lf)\) and \((Ff,Lf)\) are nonnegative.

  We first show that \((Ff,Lf)\geq 0\). By the same calculation,
  \[
    (Ff,Lf)=\sum_{\sigma\in \Sigma_+(i)}\frac{\deg_\sigma(F_\sigma a_\sigma^{s-1})}{(s-1)!}f(\sigma)^2.
  \]
  We have \(\deg_\sigma(F_\sigma a_\sigma^{s-1})=\deg(FA^{s-1}x_\sigma)\), and by \cref{lem:nef-product},
  \[
    A^{s-1}x_\sigma\text{ is a nonnegative linear combination of }x_\tau,\quad \tau\in \Sigma(d-1).
  \]
  Thus \((Lf,Ff)\geq 0\).

  For \((Lf,Df)\geq 0\), since \(D\) is a nonnegative linear combination of \(x_\rho\), we only need to show that \((Lf,x_\rho f)\geq 0\).

  When \(\rho\not\in\Sigma_+(1)\),
  \begin{align*}
    (Lf,x_\rho f)&=\sum_{\sigma\in \Sigma_+(i)}\frac{\deg_\sigma\bigl((x_\rho)_\sigma a_\sigma^{s-1}\bigr)}{(s-1)!}f(\sigma)^2\\
    &=\sum_{\substack{\sigma\in \Sigma_+(i)\\\sigma+\rho\in\Sigma}}\frac{\deg_{\sigma+\rho}(a_{\sigma+\rho}^{s-1})}{(s-1)!}f(\sigma)^2\geq 0.
  \end{align*}
  When \(\rho\in\Sigma_+(1)\),
  \begin{align*}
    (Lf,x_\rho f)&=\bigl(f,\Lambda (d\delta_\rho+\delta_\rho d)f\bigr)\\
    &=(f,\Lambda d \delta_\rho f)\\
    &=\bigl(f, (d\Lambda-\delta^\dagger)\delta_\rho f\bigr)\\
    &=(d^\dagger f,\Lambda\delta_\rho f)-(\delta f,\delta_\rho f)=0.
  \end{align*}
  The first equality is Cartan's identity for \(x_\rho\) from the preceding remark, the second holds because \(df=0\), the third because \(\delta^\dagger=[d,\Lambda]\), and the last because \(d^\dagger f=0\) and \(\delta f\) is in the radical, as shown above.

  We have shown that \((Lf,Lf)>0\) and that the remaining terms are nonnegative, while \((Lf,Bf)=0\), a contradiction. Thus \(f=0\).
\end{proof}

\subsection{The proofs}

In this subsection, we prove the lemmas stated in the preceding subsection.

\getkeytheorem{lem:positive-fan-reduction}
\begin{proof}
  Consider the auxiliary space \(\Sigma\cap \{b=1\}\). Since \(b\) is linear on each cone, each ray \(tv\), \(t>0\), with \(v\in \Sigma\cap\mathbb{S}\cap \{b>0\}\), hits \(\{b=1\}\) exactly once. The intersection point depends continuously on \(v\), and this defines a homeomorphism
  \[
    \Sigma\cap\mathbb{S}\cap \{b>0\}\cong \Sigma\cap \{b=1\}.
  \]

  The space \(\Sigma\cap \{b=1\}\) carries a natural polyhedral complex structure, whose cells are \(\sigma\cap \{b=1\}\) for \(\sigma\in \Sigma\). The recession cone of \(\sigma\cap \{b=1\}\) is
  \[
    \sigma\cap \{b=0\}.
  \]
  In particular, each cell is pointed.

  A cell \(\sigma\cap \{b=1\}\) is bounded if and only if its recession cone is the trivial cone, i.e.,
  \[
    \sigma\cap \{b=0\}=\{0\}.
  \]
  In other words, \(b\) is positive on every ray of \(\sigma\), that is, \(\sigma\in \Sigma_+\). Since a pointed polyhedral complex is homotopy equivalent to its bounded subcomplex (\cref{cor:bounded-subcomplex}),
  \[
    \Sigma\cap \{b=1\}\simeq \Sigma_+\cap \{b=1\}.
  \]
  By the same argument as above, \(\Sigma_+\cap \{b=1\}\cong \Sigma_+\cap \mathbb{S}\). Combining these equivalences finishes the proof.
\end{proof}

\getkeytheorem{lem:Lorentzian-to-form}
\begin{proof}
  First we show that the bilinear form
  \[
    (x,y)=\deg(x\star y)
  \]
  is symmetric. This is clear when \(d=1\). When \(d\geq 2\), write
  \[
    x=\lambda a+p, \qquad \deg(pa^{d-1})=0,
  \]
  and
  \[
    y=\mu a+q, \qquad \deg(qa^{d-1})=0.
  \]
  Then
  \[
    \deg(y\star x)= \lambda\mu\deg\left(\frac{a^{d}}{(d-1)!}\right)-\deg\left(pq\frac{a^{d-2}}{(d-2)!}\right).
  \]
  Swapping \(x\) and \(y\) gives exactly the same formula.

  We next verify that it is positive semidefinite.

  Take \(x\in A^1(\Sigma)_\R\); we need to show that
  \[
    (x,x)=\deg(x\star x)\geq 0.
  \]
  Write \(x=\lambda a+p\), where \(\deg(pa^{d-1})=0\). When \(d=1\),
  \[
    \deg(x\star x)=\lambda^2\deg(a)\geq 0.
  \]
  We assume \(d\geq 2\) for the rest of the proof. Then
  \[
    \star x=\lambda \frac{a^{d-1}}{(d-1)!}-p\frac{a^{d-2}}{(d-2)!}.
  \]
  Thus, since \(\deg(pa^{d-1})=0\), we have
  \[
    (x,x)=\lambda^2\frac{\deg(a^d)}{(d-1)!}-\frac{\deg(p^2a^{d-2})}{(d-2)!}.
  \]

  The first quantity is nonnegative since \(a\) is ample.

  For the second, we use the fact that the form
  \[
    Q(x,y)=\deg(a^{d-2}xy)
  \]
  has at most one positive eigenvalue. Since \(a\) is a positive direction, the restriction of \(Q\) to the orthogonal complement of \(\R a\) is negative semidefinite, so the quantity \(Q(p,p)\) is non-positive.
\end{proof}

\getkeytheorem{lem:adjoint-relation}
\begin{proof}
  (1) We first prove \(d^\dagger=[\Lambda,\delta]\). We need to show that, for \(x\in C_0^{i+1}\) and \(y\in C_0^i\),
  \[
    (x, dy)=([\Lambda,\delta]x,y)=(\Lambda\delta x,y).
  \]

  By definition, the left-hand side is
  \[
    \sum_{\sigma\in \Sigma_+(i+1)} V_\sigma x(\sigma)(dy)(\sigma)=\sum_{\substack{\sigma\in \Sigma_+(i+1)\\\tau\lessdot \sigma}} V_\sigma [\sigma:\tau] x(\sigma)y(\tau).
  \]

  Let us compute the right-hand side step by step. First,
  \[
    \delta x(\tau) = \sum_{\sigma\gtrdot \tau} [\sigma:\tau]G_{\sigma\tau}(x(\sigma)).
  \]
  Then we apply \(\Lambda\):
  \[
    \Lambda \delta x(\tau)=\frac{1}{(s-1)!V_\tau}\sum_{\sigma\gtrdot \tau} [\sigma:\tau]\deg_\tau\bigl(G_{\sigma\tau}(x(\sigma))a_\tau^{s-1}\bigr),\qquad s=d-i.
  \]
  By the projection formula, the Gysin map and the restriction map are adjoint with respect to the degree maps:
  \[
    \deg_\tau\bigl(G_{\sigma\tau}(x(\sigma))a_\tau^{s-1}\bigr)=\deg_\sigma\bigl(x(\sigma)R_{\tau\sigma}(a_\tau^{s-1})\bigr)=x(\sigma)\deg_\sigma(a_\sigma^{s-1}).
  \]
  Note that the right-hand side is exactly \(x(\sigma)(s-1)!V_\sigma\). Thus,
  \[
    \Lambda \delta x(\tau)=\frac{1}{V_\tau}\sum_{\sigma\gtrdot \tau} [\sigma:\tau]V_\sigma x(\sigma).
  \]
  Pairing with \(y\), we get
  \[
    (\Lambda\delta x,y)=\sum_{\substack{\tau\in \Sigma_+(i)\\\sigma\gtrdot \tau}}[\sigma:\tau]V_\sigma x(\sigma)y(\tau).
  \]

  Exchanging the order of summation finishes the proof.

  (2) We next prove \(\delta^\dagger=[d,\Lambda]\). We need to show that, for any \(x\in C_1^i\) and \(y\in C_0^{i+1}\),
  \[
    (x,\delta y)=([d,\Lambda]x, y).
  \]

  We first compute the left-hand side. By definition,
  \[
    (x,\delta y)=\sum_{\tau\in \Sigma_+(i)} \bigl(x(\tau),\delta y(\tau)\bigr),
  \]
  and
  \[
    \delta y(\tau)=\sum_{\sigma\gtrdot \tau} [\sigma:\tau]G_{\sigma\tau}(y(\sigma)),
  \]
  so
  \[
    \bigl(x(\tau),\delta y(\tau)\bigr)=\bigl(\delta y(\tau),x(\tau)\bigr)=\sum_{\sigma\gtrdot \tau} [\sigma:\tau]\deg_\tau\bigl(G_{\sigma\tau}(y(\sigma))\star x(\tau)\bigr).
  \]
  By the projection formula again,
  \[
    \bigl(x(\tau),\delta y(\tau)\bigr)=\sum_{\sigma\gtrdot \tau} [\sigma:\tau]\deg_\sigma\bigl(y(\sigma)R_{\tau\sigma}(\star x(\tau))\bigr).
  \]
  Therefore,
  \[
    (x,\delta y)=\sum_{\substack{\tau\in \Sigma_+(i)\\\sigma\gtrdot \tau}} [\sigma:\tau]\deg_\sigma\bigl(y(\sigma)R_{\tau\sigma}(\star x(\tau))\bigr),
  \]
  so it suffices to prove
  \begin{equation}\label{eq:delta-adjoint-reduction}
    [d,\Lambda]x(\sigma)=\sum_{\tau\lessdot\sigma}[\sigma:\tau]\frac{1}{V_\sigma}\deg_\sigma\bigl(R_{\tau\sigma}(\star x(\tau))\bigr).
  \end{equation}

  We next compute \([d,\Lambda] x\). To do that, we write down the primitive decomposition of each \(x(\tau)\). With \(s=d-i\), we have
  \[
    x(\tau)=\lambda(\tau)a_\tau+p(\tau),\qquad \deg_\tau(p(\tau) a_\tau^{s-1})=0.
  \]
  We regard \(\lambda\) as an element of \(C_0^i\) and \(p\) as an element of \(C_1^i\), so that \(x=L\lambda+p\). We have
  \[
    \Lambda L \lambda(\tau)=\Lambda(\lambda(\tau)a_\tau)=s\lambda(\tau),
  \]
  and
  \[
    dL \lambda(\sigma)=\sum_{\tau\lessdot \sigma}[\sigma:\tau] R_{\tau\sigma}(\lambda(\tau)a_\tau)=\sum_{\tau\lessdot \sigma}[\sigma:\tau] \lambda(\tau)a_\sigma.
  \]

  Hence,
  \[
    [d,\Lambda]L\lambda(\sigma)=\sum_{\tau\lessdot\sigma}[\sigma:\tau]\bigl(s\lambda(\tau)-(s-1)\lambda(\tau)\bigr)=(d\lambda)(\sigma).
  \]

  Since
  \[
    \deg_\sigma\bigl(R_{\tau\sigma}(\star (\lambda(\tau) a_\tau))\bigr)=\lambda(\tau)\frac{\deg_\sigma(a_\sigma^{s-1})}{(s-1)!}=\lambda(\tau)V_\sigma,
  \]
  \cref{eq:delta-adjoint-reduction} is proved for \(L\lambda\).

  It remains to prove \cref{eq:delta-adjoint-reduction} for \(p\). If \(s=1\), then both sides of \cref{eq:delta-adjoint-reduction} vanish, so we may assume \(s>1\). Since \(\deg_\tau(p(\tau) a_\tau^{s-1})=0\), we have
  \[
    \Lambda p=0.
  \]
  Thus
  \[
    [d,\Lambda]p(\sigma)=-\Lambda dp(\sigma)=-\sum_{\tau\lessdot\sigma}[\sigma:\tau] \frac{\deg_\sigma\bigl(R_{\tau\sigma}(p(\tau))a_\sigma^{s-2}\bigr)}{(s-2)!V_\sigma}.
  \]
  Note that
  \[
    \star p(\tau)=-p(\tau)\frac{a_\tau^{s-2}}{(s-2)!}.
  \]
  Applying \(R_{\tau\sigma}\) to both sides, we have
  \[
    R_{\tau\sigma}(\star p(\tau))=-R_{\tau\sigma}(p(\tau))\frac{a_\sigma^{s-2}}{(s-2)!}.
  \]
  Plugging this into the formula above gives exactly \cref{eq:delta-adjoint-reduction}.
\end{proof}

\getkeytheorem{lem:Cartan-identity}
\begin{proof}
  Take any \(x\in C_0^i\). In the following proof, we use \(\sigma\) for \((i+1)\)-dimensional cones, \(\tau\) for \(i\)-dimensional cones, and \(\eta\) for \((i-1)\)-dimensional cones. By definition, we have
  \[
    dx(\sigma)=\sum_{\tau\lessdot \sigma}[\sigma:\tau]x(\tau)
  \]
  and
  \[
    \delta x(\eta)=\sum_{\tau\gtrdot\eta}[\tau:\eta]G_{\tau\eta}(x(\tau)).
  \]

  Hence,
  \[
    (d\delta x)(\tau)=\sum_{\substack{\eta\lessdot \tau\\\tau'\gtrdot \eta}}[\tau:\eta][\tau':\eta]R_{\eta\tau}G_{\tau'\eta}(x(\tau'))
  \]
  and
  \[
    (\delta d x)(\tau)=\sum_{\substack{\sigma\gtrdot \tau\\\tau'\lessdot \sigma}}[\sigma:\tau][\sigma:\tau']G_{\sigma \tau}R_{\tau' \sigma}(x(\tau')).
  \]

  We write \(R_{\tau' \sigma}\) explicitly to emphasize the path from \(\tau'\) to \(\tau\), even though this map is merely the identity map.

  We claim that only the paths from \(\tau\) to \(\tau\) can have a nonzero contribution. The key observation is that the Gysin maps commute with the restriction maps. For \(\rho\in\Sigma_+(1)\setminus\tau(1)\) and \(\rho'\in \tau(1)\), write
  \[
    \eta=\tau\setminus \rho',\qquad \tau'=\eta+\rho,\qquad \sigma=\tau+\rho.
  \]
  If \(\tau'\notin\Sigma_+\), there is no such path. If \(\tau'\in\Sigma_+\) but \(\sigma\notin\Sigma_+\), then \(\sigma\notin\Sigma\) since \(\Sigma_+\) is a full subfan. Thus \(R_{\eta\tau}(x_{\rho/\eta})=0\) by \cref{lem:restriction-map}.

  We now assume \(\sigma\in \Sigma_+\). Then
  \[
    G_{\sigma \tau}R_{\tau' \sigma}=R_{\eta\tau}G_{\tau'\eta}.
  \]

  Moreover, for the incidence numbers, we have
  \[
    [\tau:\eta][\tau':\eta]=-[\sigma:\tau][\sigma:\tau'].
  \]
  Hence all non-diagonal paths contribute zero.

  For the diagonal paths, i.e., \(\tau=\tau'\), there are again two kinds of paths: for \(\rho\in \tau(1)\), one can go from \(\tau\) to \(\eta=\tau\setminus\rho\) and then back to \(\tau\); for \(\rho\not\in \tau(1)\), one can go from \(\tau\) to \(\sigma=\tau+\rho\) and then back to \(\tau\). Either way, we use the following two facts: the incidence number part is
  \[
    [\tau:\eta]^2=1\qquad ([\sigma:\tau]^2=1),
  \]
  and the composition of the Gysin map and the restriction map is
  \[
    G_{\sigma \tau}R_{\tau \sigma}x=x_\rho x\qquad (R_{\eta\tau}G_{\tau\eta}x=x_\rho x).
  \]

  Summing over the positive rays, we obtain multiplication by \(B\).
\end{proof}

\subsection{An injectivity theorem}

\getkeytheorem{thm:kernel-injection}
\begin{proof}
  We again use the estimates for harmonic cochains established in the previous subsections. We first construct a nonnegative PL convex function \(b\) on \(V\) such that \(\{b=0\}=\phi^{-1}(K)\). Write
  \[
    K=\{w\in W\mid \ell_i(w)\geq 0,\ i=1,\ldots,m\},
  \]
  where the \(\ell_i\) are the generators of the dual cone of \(K\). Then take
  \[
    b(x)=\sum_{i=1}^m \max\{0,-\ell_i(\phi(x))\}.
  \]
  It is clear that \(b\) is nonnegative and convex, and
  \[
    \phi^{-1}(K)=\{b=0\}.
  \]

  To compare both complements on the same fan, repeat the construction with \(K=\{0\}\) to obtain \(b_0\) with \(\{b_0=0\}=\ker\phi\). Take a quasi-projective subdivision on which both \(b\) and \(b_0\) are linear on each cone. We normalize the marking using \(b\), so that \(b(u_\rho)\in\{0,1\}\) for every ray.

  Let \(\Sigma_+\) be the full subfan on the rays where \(b\) is positive. The corresponding subfan for \(b_0\) is
  \[
    \Sigma_0\coloneqq \text{the full subfan of }\Sigma\text{ spanned by the rays outside }\ker \phi.
  \]
  Since \(\ker\phi\subseteq\phi^{-1}(K)\), we have \(\Sigma_+\subseteq\Sigma_0\). Applying \cref{lem:positive-fan-reduction} to both functions, it remains to establish the injection
  \[
    \widetilde{H}_j(\Sigma_+\cap \mathbb{S};\Q)\hookrightarrow \widetilde{H}_j(\Sigma_0\cap \mathbb{S};\Q)
  \]
  for each \(j\). Equivalently, by the universal coefficient theorem, we will show that the restriction induces a surjection
  \[
    \widetilde{H}^j(\Sigma_0\cap \mathbb{S};\R)\twoheadrightarrow \widetilde{H}^j(\Sigma_+\cap \mathbb{S};\R)
  \]
  for each \(j\).

  Fix any ample divisor \(A\) on \(\Sigma\). Recall that an element of the right-hand side has a unique harmonic representative \(f\in C_0^{j+1}(\Sigma_+)\). The harmonic cochain \(f\) takes values only on the cones \(\sigma\in \Sigma_+\). The inclusion map induces a restriction map on the cochain level. We claim that the extension of \(f\) by zero is a closed cochain \(\overline{f}\in C_0^{j+1}(\Sigma_0)\), which proves the surjectivity.

  In the proof of \cref{thm:local-vanishing}, for a harmonic cochain \(f\), we established the following facts (neither of which uses WKD):
  \begin{enumerate}
    \item For \(\rho\not\in \Sigma_+(1)\),
      \[
        (Lf,x_\rho f)=\sum_{\substack{\sigma\in \Sigma_+(j+1)\\\sigma+\rho\in \Sigma}}V_{\sigma+\rho}f(\sigma)^2\geq 0.
      \]
    \item For \(\rho\in \Sigma_+(1)\), \((Lf,x_\rho f)=0\).
  \end{enumerate}

  From these facts, we claim that if \(\sigma+\rho\in \Sigma\) with \(\sigma\in \Sigma_+\) and \(\rho\in \Sigma_0(1)\setminus\Sigma_+(1)\), then \(f(\sigma)=0\). This is sufficient to show that \(\overline{f}\) is closed. Assume this claim for the moment. By definition,
  \[
    d\overline{f}(\sigma)=\sum_{\tau\lessdot \sigma}[\sigma:\tau]\overline{f}(\tau),
  \]
  where \(\sigma\) and \(\tau\) are now cones of \(\Sigma_0\).

  \begin{enumerate}
    \item If \(\sigma\in \Sigma_+\), then every face of \(\sigma\) is in \(\Sigma_+\), and in this case \(d\overline{f}(\sigma)=df(\sigma)=0\).
    \item If \(\sigma\not\in \Sigma_+\) and \(\tau\not\in \Sigma_+\), then by the definition of the zero extension, \(\overline{f}(\tau)=0\).
    \item If \(\sigma\not\in \Sigma_+\) and \(\tau\in \Sigma_+\), then \(\sigma=\tau+\rho\) with \(\rho\in \Sigma_0(1)\setminus\Sigma_+(1)\), and \(f(\tau)=0\) by the claim.
  \end{enumerate}

  It remains to prove the claim. Choose any linear functional \(\ell\in W^\vee\) such that \(\ell\) is strictly positive on \(K\setminus 0\). Then
  \[
    \sum_{\rho\in \Sigma(1)}\ell(\phi(u_\rho)) x_\rho=0,
  \]
  which is the linear relation in the Chow ring associated with \(\ell\circ \phi\). Multiplying by \(f\) and pairing with \(Lf\), we obtain
  \begin{align*}
    0&=\left(Lf,\sum_{\rho\in \Sigma(1)}\ell(\phi(u_\rho)) x_\rho f\right)\\&=\sum_{\rho\not\in\Sigma_+(1)}\ell(\phi(u_\rho))(Lf, x_\rho f)\\
    &=\sum_{\rho\not\in\Sigma_+(1)}\ell(\phi(u_\rho))\sum_{\substack{\sigma\in \Sigma_+(j+1)\\\sigma+\rho\in \Sigma}}V_{\sigma+\rho}f(\sigma)^2\geq 0.
  \end{align*}
  Every ray in the outer sum satisfies \(\phi(u_\rho)\in K\), so every summand is nonnegative and must vanish. For \(\rho\in\Sigma_0(1)\setminus\Sigma_+(1)\), we have \(\phi(u_\rho)\in K\setminus\{0\}\). Both \(\ell(\phi(u_\rho))\) and \(V_{\sigma+\rho}\) are then positive, forcing \(f(\sigma)=0\) whenever \(\sigma+\rho\in\Sigma\).
\end{proof}

\section{From local vanishing to global vanishing}
In this section, we show that local vanishing implies global vanishing. This implication is unconditional and of independent interest.

\getkeytheorem{thm:local-to-global}

\begin{remark}
  Together with \cref{thm:kernel-injection}, for a Lorentzian fan \(\Sigma\) we obtain a fourth equivalent condition:
  \begin{center}
    (4) \(\widetilde{H}_j(\Sigma\setminus\ker\phi;\Q)=0\) for all \(j<s-1\).
  \end{center}
\end{remark}

The proof of \cref{thm:local-to-global} is surprisingly easy, but lengthy, so we split it into several lemmas. We will establish a chain-level comparison for these two spaces.

Throughout this section, \(\Sigma\), \(V\), \(W\), and \(\phi\) are as in \cref{thm:local-to-global}. By passing to a suitable subdivision of \(\Sigma\), we may assume that \(\Sigma\) is simplicial. To simplify the notation, for a polyhedron \(Q\subset W\) we write
\[
  X_Q=\Sigma\cap \phi^{-1}( Q),\qquad X_{\partial Q}=\Sigma\cap \phi^{-1}(\partial Q).
\]
For a pointed polyhedral cone \(K\subset W\), define
\[
  \Sigma_K=\{\sigma\in \Sigma\mid \sigma\cap \phi^{-1}(K)=\{0\}\}.
\]
This is a subfan of \(\Sigma\). We choose an orientation by choosing a linear order on \(\Sigma(1)\).

For a pointed full-dimensional polyhedron \(Q\subset W\) with recession cone \(K=\operatorname{rec}(Q)\), define
\[
  C_j=\bigoplus_{\substack{\sigma\in\Sigma_K(j)\\\phi(\sigma)\cap \operatorname{int}(Q)\neq \varnothing}}\Q[\sigma\cap \phi^{-1}(Q)].
\]

\begin{lemma}\label{lem:relative-chain-complex}
  Let \(Q\subset W\) be a pointed full-dimensional polyhedron. Then \(H_j(X_Q,X_{\partial Q};\Q)\) can be computed by the chain complex \(C_\bullet\), whose differential \(\partial:C_i\to C_{i-1}\) is given by
  \[
    \partial [\sigma\cap \phi^{-1}(Q)]=\sum_{\substack{\tau\lessdot \sigma\\\phi(\tau)\cap \operatorname{int}(Q)\neq \varnothing}}[\sigma:\tau][\tau\cap \phi^{-1}(Q)].
  \]
\end{lemma}

\begin{proof}
  The polyhedral structure of \(X_Q\) consists of the cells of the form
  \[
    \sigma\cap \phi^{-1}(F),\qquad \sigma\in\Sigma,\ F\leq Q,
  \]
  and \(X_{\partial Q}\) consists of the cells with \(F\neq Q\). Then, in the cellular chain complex of the pair \((X_Q,X_{\partial Q})\), we only need to count the cells
  \[
    \sigma\cap \phi^{-1}(Q),\qquad \phi(\sigma)\cap \operatorname{int} Q\neq \varnothing,
  \]
  since every other cell lies in \(X_{\partial Q}\).

  Since a pointed polyhedral complex is homotopy equivalent to its bounded subcomplex (\cref{cor:bounded-subcomplex,rem:retraction-pairs}), the pair \((X_Q,X_{\partial Q})\) is homotopy equivalent to its bounded subcomplex pair. Boundedness is equivalent to the triviality of the recession cone of \(\sigma\cap \phi^{-1}(Q)\). Write \(K=\operatorname{rec}(Q)\). The recession cone of \(\sigma\cap \phi^{-1}(Q)\) is
  \[
    \sigma\cap \phi^{-1}(K).
  \]
  We conclude that \(H_j(X_Q,X_{\partial Q})\) can be computed by the chain complex \(C_\bullet\).

  We index by \(j\)-dimensional cones \(\sigma\) here because \(Q\) is full-dimensional and \(\phi(\sigma)\cap \operatorname{int}(Q)\neq \varnothing\); hence \(\sigma\cap \phi^{-1}(Q)\) has the same dimension as \(\sigma\) and inherits its orientation.

  More importantly, the differential map \(\partial:C_i\to C_{i-1}\) only involves \(\sigma\). More precisely, the formula for \(\partial\) in the statement holds because there are only two types of facets of \(\sigma\cap \phi^{-1}(Q)\):
  \begin{itemize}
    \item those of the form \(\tau\cap \phi^{-1}(Q)\), which appear in the sum above;
    \item those of the form \(\sigma\cap \phi^{-1}(F)\) with \(F< Q\), which all lie in \(X_{\partial Q}\) and contribute \(0\) to the sum.
  \end{itemize}
\end{proof}

\begin{corollary}\label{cor:origin-interior}
  In the setting of \cref{lem:relative-chain-complex}, if \(0\in\operatorname{int}(Q)\), then \(C_\bullet\) is precisely the augmented cellular chain complex of \(\Sigma_K\cap \mathbb{S}\), shifted by \(1\).
\end{corollary}

\begin{proof}
  If we rename \(\sigma\cap \phi^{-1}(Q)\) as \(\sigma\), the complex \(C_\bullet\) is precisely the augmented cellular chain complex of \(\Sigma_K\cap \mathbb{S}\). Indeed, if \(0\in\operatorname{int}(Q)\), then \(0\in\phi(\sigma)\cap\operatorname{int}(Q)\); in this case the second condition in the sums above is vacuous.
\end{proof}

\begin{lemma}\label{lem:cone-J}
  Let \(Q\subset W\) be a pointed full-dimensional polyhedron with recession cone \(K\), and suppose \(0\not\in\operatorname{int}(Q)\). Then there is a pointed polyhedral cone \(J\supseteq K\) such that
  \[
    \Sigma_J=\{\sigma\in \Sigma_K\mid\phi(\sigma)\cap \operatorname{int}(Q)= \varnothing\}.
  \]
\end{lemma}

\begin{proof}
  For each \(\sigma\in \Sigma_K\) such that
  \[
    \phi(\sigma)\cap \operatorname{int}(Q)\neq\varnothing,
  \]
  we choose \(y_\sigma\in\phi(\sigma)\cap \operatorname{int}(Q)\). We claim that
  \[
    J=K+\operatorname{cone}\{y_\sigma\}
  \]
  is the desired cone.

  First, \(J\) is pointed. Suppose, on the contrary, that there is a nontrivial linear relation
  \[
    k+\sum c_\sigma y_\sigma=0,\qquad k\in K,\ c_\sigma\geq 0.
  \]
  Since \(K\) is pointed, some \(c_\sigma\) is nonzero. Rescale so that \(\sum c_\sigma=1\).
  Since every \(y_\sigma\) is an interior point of \(Q\), and \(K\) is the recession cone of \(Q\), we conclude that
  \[
    0\in K+\operatorname{int}Q=\operatorname{int}Q,
  \]
  a contradiction.

  We also need to show that for \(\sigma\in\Sigma_K\),
  \[
    \phi(\sigma)\cap \operatorname{int}(Q)=\varnothing\Longleftrightarrow \sigma\cap \phi^{-1}(J)=\{0\}.
  \]

  Suppose \(\phi(\sigma)\cap \operatorname{int}(Q)=\varnothing\). Since \(\sigma\in \Sigma_K\), we have
  \[
    \sigma\cap\phi^{-1}(K)=\{0\}.
  \]
  Hence for any nonzero
  \[
    x\in\sigma\cap \phi^{-1}(J),
  \]
  we have
  \[
    \phi(x)\in J\setminus K,
  \]
  or equivalently,
  \[
    \phi(x)=k+\sum_\sigma c_\sigma y_\sigma, \qquad k\in K,\ c_\sigma\geq 0,\text{ some }c_\sigma\neq 0.
  \]
  As in the proof of pointedness, rescale \(x\) so that \(\sum c_\sigma=1\); this shows that \(\phi(x)\in K+\operatorname{int}(Q)=\operatorname{int}(Q)\), a contradiction. Thus \(\sigma\cap \phi^{-1}(J)=\{0\}\).

  Conversely, if
  \[
    \sigma\cap \phi^{-1}(J)=\{0\},
  \]
  we claim that \(\phi(\sigma)\cap\operatorname{int}(Q)=\varnothing\). Otherwise, \(y_\sigma\in \phi(\sigma)\cap\operatorname{int}(Q)\), hence there is an \(x_\sigma\in\sigma\) such that \(\phi(x_\sigma)=y_\sigma\). But then
  \[
    x_\sigma\in\sigma\cap \phi^{-1}(J),
  \]
  and \(x_\sigma\neq 0\) since \(0\notin\operatorname{int}(Q)\). This contradicts \(\sigma\in \Sigma_J\).
\end{proof}

For the last lemma, let \(Q\subset W\) be a pointed polyhedron of positive codimension. Choose a vector \(e\) which is not parallel to the affine span of \(Q\), and consider
\[
  R_\pm=Q+[0,1](\pm e).
\]
We also set \(R=R_+\cup R_-\). We will use the vanishing from \(R_\pm\) to control \(Q\). To do that, we will prove a statement similar to the Mayer--Vietoris sequence.

\begin{lemma}\label{lem:prism-sequence}
  There is a long exact sequence
  \[
    \cdots\to
    H_{j+1}(X_{R_+},X_{\partial R_+})\oplus H_{j+1}(X_{R_-},X_{\partial R_-})\to H_{j}(X_{Q},X_{\partial Q})\to H_{j}(X_{R},X_{\partial R})
    \to\cdots.
  \]
  Here we omit the coefficients \(\Q\).
\end{lemma}

\begin{proof}
  Clearly we have \(R_+\cap R_-=Q\). Also, note that
  \[
    \partial R_{\pm}=Q\cup (Q\pm e)\cup \bigl(\partial Q+[0,1](\pm e)\bigr),
  \]
  hence \(Q\subseteq \partial R_{\pm}\) and \(Q\cap \partial R=\partial Q\).

  To prove the long exact sequence, we consider the triple
  \[
    X_{\partial R}\subseteq X_{\partial R}\cup X_Q\subseteq X_R.
  \]
  The long exact sequence of the triple gives
  \[
    \cdots\to H_{j+1}(X_R,X_{\partial R}\cup X_Q)\to H_j(X_{\partial R}\cup X_Q, X_{\partial R}) \to H_{j}(X_R,X_{\partial R}) \to \cdots.
  \]
  Now, the middle term is isomorphic to \(H_j(X_Q,X_{\partial Q})\) by excision (\(X_Q\cap X_{\partial R}=X_{\partial Q}\)). To identify the first term, we express the pair as a union of two pairs
  \[
    (X_R,X_{\partial R}\cup X_Q)=(X_{R_+},X_{\partial R_+})\cup (X_{R_-},X_{\partial R_-}).
  \]
  The intersection of these two pairs is the trivial pair \((X_Q,X_{Q})\). The relative Mayer--Vietoris sequence \cite[Section~2.2]{hatcher2002algebraic} gives an isomorphism
  \[
    H_{j+1}(X_R,X_{\partial R}\cup X_Q)\cong H_{j+1}(X_{R_+},X_{\partial R_+})\oplus H_{j+1}(X_{R_-},X_{\partial R_-}).\qedhere
  \]
\end{proof}

\begin{proof}[Proof of \cref{thm:local-to-global}]
  Suppose (1) holds. We want to show (2), that is,
  \[
    H_j\bigl(\Sigma\cap \phi^{-1}(Q),\Sigma\cap \phi^{-1}(\partial Q);\Q\bigr)=0 \qquad \text{for all } j<s.
  \]
  Write \(K=\operatorname{rec}(Q)\). By \cref{lem:relative-chain-complex}, \(H_j(X_Q,X_{\partial Q})\) can be computed by the chain complex \(C_\bullet\). If \(0\in\operatorname{int}(Q)\), this is precisely the augmented cellular chain complex for \(\Sigma_K\), shifted by \(1\), by \cref{cor:origin-interior}. Then \cref{cor:fan-minus-cone}, applied to \(\phi^{-1}(K)\), shows that
  \[
    \Sigma_K\cap \mathbb{S}\simeq \Sigma\setminus \phi^{-1}(K).
  \]
  Indeed, \(\sigma\cap \phi^{-1}(K)\) is a closed convex cone contained in \(\sigma\).

  Suppose \(0\not\in\operatorname{int}(Q)\). Let \(J\supseteq K\) be the pointed cone given by \cref{lem:cone-J}. Then we have a chain-level isomorphism
  \[
    C_j\cong C_{j-1}(\Sigma_K\cap \mathbb{S},\Sigma_J\cap \mathbb{S}).
  \]

  As for \(\Sigma_K\) above, we also have
  \[
    \Sigma_J\cap \mathbb{S}\simeq \Sigma\setminus \phi^{-1}(J).
  \]

  The long exact sequence then gives
  \[
    \cdots \to \widetilde{H}_{j-1}\bigl(\Sigma\setminus\phi^{-1}(K);\Q\bigr)\to H_j(X_Q,X_{\partial Q};\Q)\to \widetilde{H}_{j-2}\bigl(\Sigma\setminus\phi^{-1}(J);\Q\bigr)\to \cdots,
  \]
  hence (2) follows.

  Now suppose (2) holds; we need to show (3). We proceed by induction on the codimension \(k\). When \(k=0\), this is exactly (2). Suppose now (3) is proved for every codimension smaller than \(k\), and \(k>0\). Let \(e\), \(R_\pm\), and \(R\) be as above. By the long exact sequence of \cref{lem:prism-sequence}, (3) follows, since the codimensions of \(R\) and \(R_\pm \) are strictly smaller. Note that the vanishing for \(H_j(X_Q,X_{\partial Q})\) uses the vanishing for \(H_{j+1}(X_{R_\pm},X_{\partial R_{\pm}})\), so the range of the vanishing decreases by \(1\).

  It remains to show that (3) implies (1). Given a pointed polyhedral cone \(K\), we can take any full-dimensional polytope \(P\subset W\) such that \(0\in\operatorname{int}(P)\). Take \(Q=K+P\) in the statement of (3). Then \(Q\) is full-dimensional, pointed, \(\operatorname{rec}(Q)=K\), and \(0\in\operatorname{int}(Q)\). By \cref{lem:relative-chain-complex,cor:origin-interior,cor:fan-minus-cone},
  \[
    H_j(X_Q,X_{\partial Q};\Q)\cong \widetilde{H}_{j-1}(\Sigma_K\cap \mathbb{S};\Q)\cong \widetilde{H}_{j-1}\bigl(\Sigma\setminus \phi^{-1}(K);\Q\bigr).
  \]
  Since \(Q\) here is full-dimensional, (1) follows.
\end{proof}

\begin{remark}
  The proof does not use any special property of the coefficients \(\Q\). In fact, the proof works for any cellular cosheaf \(\mathcal{F}\), if we replace the reduced homology in condition (1) by
  \[
    \text{(1) }H_j(\Sigma,\Sigma\setminus \phi^{-1}(K);\mathcal{F})=0\qquad\text{for all }j<s.
  \]
\end{remark}

\section{WKD implies Speyer's conjecture}\label{sec:wkd-implies-speyer}

In this section, we prove that WKD for all Bergman fans implies Speyer's conjecture on the positivity of the \(g\)-polynomial.

Fix a nonempty proper subset \(S\subsetneq E\). Since the vectors \(\bar e_i\) for \(i\in S\) are linearly independent in \(N_\R\), the polyhedron \(Q=C_S-w\) is pointed of codimension \(n-1-|S|\), with \(\partial Q=\partial C_S-w\). Thus condition~(3) of \cref{thm:local-to-global} for \(\phi=\mu\) and \(s=n-2\) gives the vanishing in \cref{cor:X_S-vanishing} for \(i<|S|-1\). The vanishing for \(i>|S|-1\) follows from \cref{lem:X_S-dimension}.

Thus, by \cref{thm:kernel-injection,thm:local-to-global}, to prove \cref{cor:X_S-vanishing} it remains to show the following.

\getkeytheorem{thm:topology-vanishing-additive-map}

Consider the following convex PL function on the conormal fan of \(\M\):
\[
  b_e(v)=\mu(v)_e-\min_{i\in E}\mu(v)_i.
\]
For any \(e\in E\), this PL function is a representative of the class \(\delta\) defined in \cite[Section~1.2]{ardila2023lagrangian}. The average of all the \(b_e\),
\[
  b(v)\coloneqq \frac{1}{n}\sum_{e\in E}b_e(v),
\]
is still a representative of \(\delta\), and we claim the following.
\begin{lemma}
  The function \(b\) is a nonnegative convex PL function that is linear on each cone of the conormal fan of \(\M\), and
  \[
    \{b=0\}=\ker \mu.
  \]
\end{lemma}
\begin{proof}
  The first three assertions are already in \cite{ardila2023lagrangian}. We only need to show the last one. By the explicit formula above, for \(v=(x,y)\) we have
  \[
    b(x,y)=\frac{1}{n}\sum_{e\in E}(x_e+y_e)-\min_{i\in E}(x_i+y_i),
  \]
  so \(b(x,y)=0\) if and only if the average of the \(x_e+y_e\) equals their minimum. This happens exactly when all the \(x_e+y_e\) are equal, in other words, \((x,y)\in\ker\mu\).
\end{proof}

Finally, note that \(\Sigma_\M\times \Sigma_{\M^*}\) is a product of two Lorentzian fans (\cref{thm:bergman-lorentzian}), hence Lorentzian \cite[Proposition~5.1]{ross2023lorentzian}, and that the Lorentzian property depends only on the support of the fan \cite[Theorem~7.2]{ross2023lorentzian}. By \cref{thm:local-vanishing}, we conclude the following.

\begin{remark}\label{thm:wkd-implies-speyer}
  Let \(\M\) be a connected matroid of rank at least \(2\), and write \(\Sigma_{\M,\M^*}\) for the conormal fan of \(\M\) defined in \cite{ardila2023lagrangian}.
  Then the weak Kodaira decomposition for \(\delta\in A^1(\Sigma_{\M,\M^*})\) implies
  \[
    g_{\M}(t)\in \Z_{\geq 0}[t].
  \]
\end{remark}

\section{Weak Kodaira decomposition for realizable matroids}\label{sec:wkd-realizable}

To construct a weak Kodaira decomposition on a realizable Bergman fan, we will use a toric compactification. This requires a rational fan. The coefficients of the divisor may still be real.

Throughout this section, we assume that \(\M\) is a loopless matroid of rank \(r\) on \(E=[n]\), realized by \(L\subseteq \Bbbk^n\). After extending the base field, we may assume that \(\Bbbk\) is algebraically closed. We denote by \(T=(\Bbbk^\times)^n\) the torus and by \(U_L=\mathbb{P}(L\cap T)\) the complement of the hyperplane arrangement.

\getkeytheorem{thm:wkd-realizable}

The proof uses the classical Kodaira lemma, which we recall in the following form.

\begin{lemma}[Kodaira lemma {\cite[Proposition~2.2.6 and Theorem~2.2.16]{lazarsfeld2004positivity}; see also \cite[Theorem~1.5 of the arXiv version]{birkar2017augmented} for the stated generality}]\label{lem:kodaira}
  Let \(X\) be a projective variety of dimension \(d\) over a field, and let \(B\) be a nef \(\R\)-Cartier divisor on \(X\). Then \(B\) is big if and only if \(B^d>0\). Here \(B\) is \emph{big} if \(B\sim_\R A+D\), where \(A\) is an ample \(\R\)-Cartier divisor and \(D\) is an effective \(\R\)-Cartier divisor.
\end{lemma}

\begin{remark}
  In the statement of the Kodaira lemma, it is equivalent to say ``there exists an ample divisor \(A\)'' or ``for \(\varepsilon A\), where \(A\) is any ample divisor and \(\varepsilon>0\) is sufficiently small''. The same applies to the weak Kodaira decomposition, with nearly the same proof, which we omit.
\end{remark}

\begin{proof}[Proof of \cref{thm:wkd-realizable}]
  Set \(d=r-1\). Since WKD allows a further subdivision and the top self-intersection of \([b]\) is unchanged by pullback, we may subdivide \(\Sigma\) to obtain a smooth toric ambient variety. We take a quasi-projective unimodular subdivision on which the closure of \(U_L\) is a tropical compactification \cite[Theorem~1.2 and Proposition~2.5]{tevelev2007compactifications}. We again denote the fan by \(\Sigma\) and use its primitive marking.

  Denote this closure by \(W_L\). When \(\M\) is connected, \(U_L\) is sch\"on by \cite[Theorem~1.5]{tevelev2007compactifications}. In general, normalize one coordinate in each of the \(c\) connected components. This identifies \(U_L\) and its ambient projective torus with the products of the corresponding complements and tori for the components, each with an extra factor \((\Bbbk^\times)^{c-1}\). Taking products of sch\"on compactifications preserves smoothness of the multiplication map, so \(U_L\) is again sch\"on by \cite[Definition~1.3]{tevelev2007compactifications}.

  By \cite[Theorem~1.4]{tevelev2007compactifications}, the multiplication map for \(W_L\) is smooth. Since the ambient toric variety is smooth, \(W_L\) is smooth and \(W_L\setminus U_L\) is a simple normal crossing divisor.

  Write \(D_\rho=W_L\cap V(\rho)\) for the boundary divisor of \(W_L\) corresponding to \(\rho\in \Sigma(1)\). Then we define
  \[
    D_b=\sum_{\rho\in \Sigma(1)}b(u_\rho)D_\rho.
  \]
  The linear equivalence class of the divisor \(D_b\) depends only on the class \([b]\in A^1(\Sigma)_\R\). In fact, it is the pullback of \([b]\), as a divisor on the toric variety, to \(W_L\).

  We claim that \(D_b\) is nef. Let \(C\) be any irreducible curve in \(W_L\), and suppose that the generic point of \(C\) lies in the torus orbit \(O(\sigma)\). Since \([b]\) is nef in \(A^1(\Sigma)_\R\), we may change the representative \(b\) so that \(b\) is zero on \(\sigma\) and nonnegative on all rays \(\rho\) not contained in \(\sigma\) such that \(\sigma+\rho\in\Sigma\). For these rays \(\rho\),
  \[
    D_\rho\cdot C\geq 0,
  \]
  and for the other rays \(\rho\) not contained in \(\sigma\) we have \(D_\rho\cdot C=0\): since \(C\subset V(\sigma)\), the curve \(C\) does not meet those \(V(\rho)\). We conclude that
  \[
    D_b\cdot C\geq 0.
  \]
  Since this holds for every \(C\), \(D_b\) is nef.

  Since \(V(\rho)\) and \(D_\rho\) have exactly the same intersection numbers by the projection formula, we have \(\deg(D_b^d)=\deg([b]^d)>0\); hence \(D_b\) is big and nef in the sense of classical algebraic geometry. We also choose a nonnegative strictly convex PL function \(a\) such that \(a(v)>0\) for all \(v\neq 0\). The corresponding divisor \(D_a\) is ample. (Here nef, ample, and big are all understood in the sense of \(\R\)-divisors.)

  By the Kodaira lemma (\cref{lem:kodaira}), there is an effective divisor \(G\) on \(W_L\) such that
  \[
    D_b\sim_\R \varepsilon D_a+ G,\qquad \varepsilon>0.
  \]

  Write \(G^\circ=G|_{U_L}\). By \cite[Definition~2.1 and the discussion following it]{tevelev2007compactifications} (see also \cite[Theorem~2.2.5 and Corollary~2.2.6]{einsiedler2006nonarchimedean}), the tropicalization of \(\operatorname{supp}G^\circ\) is a finite union of rational polyhedral cones. Subdividing along the hyperplanes defining these cones and then taking a projective toric resolution, we obtain a quasi-projective unimodular subdivision \(\pi:\Sigma' \to \Sigma\) such that
  \[
    \operatorname{Trop}(\operatorname{supp} G^\circ)
  \]
  is the support of a subfan of \(\Sigma'\). Let \(X'\) be the closure of \(U_L\) in the toric variety with fan \(\Sigma'\), and let \(Y\) be the closure of \(\operatorname{supp}(G^\circ)\). Applying \cite[Lemma~2.2]{tevelev2007compactifications} to each irreducible component of \(\operatorname{supp}G^\circ\), we obtain
  \[
    Y\cap O(\gamma)\neq \varnothing\Longleftrightarrow \operatorname{Trop}(\operatorname{supp} G^\circ)\cap \operatorname{relint}(\gamma)\neq \varnothing.
  \]
  Since \(\operatorname{Trop}(\operatorname{supp} G^\circ)\) has codimension at least 1, we conclude that \(Y\) does not contain the points \(O(\sigma)\cap X'\) with maximal \(\sigma\).

  Now, write
  \[
    \pi^* G=\sum_{\rho\in \Sigma'(1)}c_\rho D_\rho+H, \qquad c_\rho\geq 0.
  \]
  Here \(H\) corresponds to the closure of \(G^\circ\), and the \(D_\rho=X'\cap V(\rho)\) are irreducible boundary divisors, since \(U_L\) is linear; see \cite[Lemma~3.3 and Proposition~3.5]{gross2015intersection}.

  Define
  \[
    F=\pi^* [b]-\varepsilon \pi^* [a]-\sum_{\rho\in \Sigma'(1)}c_\rho x_\rho\in A^1(\Sigma')_\R,
  \]
  so that \(F\) corresponds to \(H\). We claim that \(\deg(Fx_\tau)\geq 0\) for every \(\tau\in \Sigma'(d-1)\).

  The Chow ring element \(x_\tau\) corresponds to a boundary curve \(X_\tau=X'\cap V(\tau)\). Let \(C\) be an irreducible curve contained in \(X_\tau\). We claim that no such curve \(C\) is contained in the support of \(H\), and hence \(H\cdot X_\tau\geq 0\). This is because any such curve \(C\) must contain a point \(X'\cap O(\sigma)\) with \(\sigma\in \Sigma'(d)\); otherwise \(C\) would be a complete curve contained in the affine torus \(O(\tau)\), a contradiction. But we have argued before that \(H\) does not contain any of these points, and hence \(C\) is not contained in the support of \(H\).

  Finally, to deal with the fact that \(\pi^*[a]\) might not be ample, we choose \(a'\) to be any strictly convex PL function, so that \([a']\) is an ample divisor in \(A^1(\Sigma')_\R\). If \(\varepsilon'\) is small enough, then
  \[
    \varepsilon a(u_\rho)-\varepsilon' a'(u_\rho)\geq 0\qquad\text{for all }\rho\in \Sigma'(1).
  \]
  Putting everything together, we let \(A=\varepsilon'[a']\), so that
  \[
    D=\pi^*[b]-A-F=\sum_{\rho\in \Sigma'(1)}\bigl(c_\rho+\varepsilon a(u_\rho)-\varepsilon' a'(u_\rho)\bigr)x_\rho.
  \]
  Hence WKD holds for \([b]\).
\end{proof}

\part{General case}\label{part:general}
\section{Overview of the proof}\label{sec:general-overview}
We aim to prove the following statement for a general connected matroid.

\getkeytheorem{thm:topology-vanishing-additive-map}

We continue to use the notation and the results of \cref{sec:local-vanishing}. Note that \(\Sigma_\M\times \Sigma_{\M^*}\) is a product of Bergman fans, hence Lefschetz in the sense of \cite[Definition~1.5]{ardila2023lagrangian} (see \cite{adiprasito2018hodge} and \cite[Lemma~5.27]{ardila2023lagrangian}), and for Lefschetz fans, the Hodge--Riemann bilinear pairing is nondegenerate. In particular, a harmonic cochain \(f\in C_0^i\) must satisfy \(\delta f=0\).

We find that the space \(\ker \delta\) is of independent interest.
Recall that if \(\M\) is realized by \(L\subset \mathbb{C}^n\), then \(\delta\) corresponds to the Gysin maps in Deligne's weight spectral sequence \cite[Section~3.2]{deligne1971hodge}, as described in \cite[Section~2]{morgan1978algebraic}. Since the spectral sequence degenerates at \(E_2\) by \cite[Corollary~3.2.13(i)]{deligne1971hodge}, we have \((\ker \delta)^i\simeq \operatorname{Gr}_{2i}^WH^i(U_L;\R)\cong H^i(U_L;\R)\cong \rOS^i(\M;\R)\).

The first step of the proof in the general case is to establish the following identification. Let \((\Sigma,u)\) be a simplicial marked \(d\)-fan, and let \(C_0^\bullet(\Sigma)\) and \(C_1^\bullet(\Sigma)\) be the cochain complexes for the \emph{full fan} \(\Sigma\), with \(\delta:C_0^i\to C_1^{i-1}\) the Gysin map. Let
\[
  \Omega^i(\Sigma)=\ker\bigl(\delta:C_0^i(\Sigma)\to C_1^{i-1}(\Sigma)\bigr)
\]
and
\[
  \Omega^\bullet(\Sigma)=\bigoplus_{i\geq 0} \Omega^i(\Sigma).
\]
As usual, we choose a linear order on \(\Sigma(1)\). We define a ring structure on \(\Omega^\bullet(\Sigma)\) as follows. Note that if we consider the full \(C_0^\bullet\) with the standard shuffle product, it is exactly the \emph{exterior Stanley--Reisner ring}, also called the \emph{exterior face ring} \cite[proof of Theorem~1.2]{stanley1993combinatorial}; see also \cite[Section~3]{duval2000iterated}:
\[
  C_0^\bullet(\Sigma)\cong\frac{\bigwedge^\bullet\bigl(e_\rho\mid \rho\in \Sigma(1)\bigr)}{\langle e_{\rho_1}\wedge\cdots\wedge e_{\rho_k}\mid \{\rho_1,\ldots, \rho_k\} \text{ is not a cone of }\Sigma \rangle}.
\]
Here \(e_\rho\) is the indicator cochain of \(\rho\).

More precisely, for \(f\in C_0^p\) and \(g\in C_0^q\),
\[
  (f\wedge g)(\sigma)=\sum_{\substack{\alpha(1)\sqcup \beta(1)=\sigma(1)\\\alpha\in \Sigma(p),\beta\in \Sigma(q)}} \sgn(\alpha,\beta)f(\alpha)g(\beta).
\]
Here
\(
  \sgn(\alpha,\beta)
\)
is the standard shuffle sign. If we write \(\alpha(1)=\{\rho_1<\cdots <\rho_p\}\), \(\beta(1)=\{\eta_1<\cdots<\eta_q\}\), then
\[
  \sgn(\alpha,\beta)=(-1)^{|\{(\rho,\eta)\in \alpha(1)\times \beta(1)\mid \rho>\eta\}|}.
\]

\begin{theorem}\label{thm:top-weight-algebra}
  The subspace \(\Omega^\bullet(\Sigma)\) is closed under the multiplication defined above. In other words, \(\Omega^\bullet(\Sigma)\) is a graded commutative \(\R\)-algebra. Every subdivision \(\pi:\Sigma'\to \Sigma\) induces a canonical isomorphism of graded algebras
  \[
    \Omega^\bullet(\Sigma)\xrightarrow{\sim}\Omega^\bullet(\Sigma').
  \]
\end{theorem}

\begin{remark}
  We call the algebra \(\Omega^\bullet(\Sigma)\) the \emph{top-weight} algebra of \(\Sigma\). When \(\M\) is realized by \(L\subset \mathbb{C}^n\), the top-weight algebra actually comes from the top weight part of the cohomology of \(U_L\). Here the ``top weight part'' refers to the weight \(2i\) part of \(H^i(U_L)\) itself, rather than the weight \(2d\) part in the sense of \cite[Section~5.3]{chan2021tropical}.
\end{remark}

Recall that \[\OS^\bullet(\M)\cong \bigwedge^\bullet(x_i\mid {i\in E})/(\partial x_C\mid C \text{ a circuit of }\M),\] where \(\partial\) is the boundary operator, and that \(\rOS(\M)=\ker \partial\). An element \(z\in \rOS^i(\M)\) can be represented by an alternating \(i\)-form on \(\R^E/\R \mathbf{1}\). Let \(u=(u_\rho)_{\rho\in \Sigma_\M(1)}\) be the primitive marking of \(\Sigma_\M\). By a result of Zharkov \cite[Theorem~1.4]{zharkov2013orlik}, \(z\) is uniquely determined by its evaluations at \(u_\sigma=u_{\rho_1}\wedge\cdots\wedge u_{\rho_i}\), where \(\sigma(1)=\{\rho_1<\cdots< \rho_i\}\).

\begin{theorem}\label{thm:os-top-weight}
  For \(\Sigma=\Sigma_\M\), there is a canonical isomorphism of graded \(\R\)-algebras
  \[
    \operatorname{ev}: \rOS^\bullet(\M)\cong \Omega^\bullet(\Sigma_\M)
  \]
  defined by
  \[
    \operatorname{ev}(z)(\sigma)=z(u_\sigma)
  \]
  for \(\sigma\in \Sigma_\M\).
\end{theorem}

The following proposition is the key result connecting cohomology vanishing with the Orlik--Solomon algebra.
\getkeytheorem{prop:cohomology-to-ann}

To prove \cref{thm:topology-vanishing-additive-map}, we need the following statement about Orlik--Solomon algebras.

\getkeytheorem{thm:OS-partition}

Assuming all the statements above, we are able to prove \cref{thm:topology-vanishing-additive-map}.
\begin{proof}[Proof of \cref{thm:topology-vanishing-additive-map}]
  By the universal coefficient theorem, it suffices to prove the vanishing of the cohomology with \(\R\) coefficients.
  Fix an element \(o\in E\), and let \(\mathsf{P}\) be the parallel connection of \(\M\) and \(\M^*\) along \(o\). Denote the two copies of \(E\) by \(E_1\) and \(E_2\). Let
  \[
    \Phi:N_{\mathsf{P},\R}\xrightarrow{\sim} N_{\R}\oplus N_\R, \qquad \Phi([v])=([v|_{E_1}],[v|_{E_2}]).
  \]

  The map \(\Phi\) induces isomorphisms
  \[
    |\Sigma_\mathsf{P}| = |\Sigma_\M\times \Sigma_{\M^*}|, \qquad \Phi^*: \rOS^\bullet(\M)\otimes \rOS^\bullet(\M^*)\cong \rOS^\bullet(\mathsf{P}).
  \]
  The second isomorphism is induced by pulling back linear forms, as in \cite[Theorem~8]{denham2016higher}.

  Note that \(\mu^*:\bigwedge^\bullet N_\R^\vee \to \rOS^\bullet(\M)\otimes \rOS^\bullet(\M^*)\) is the map pulling back linear functionals on \(N_\R\). Then we have
  \[
    (\mu\circ\Phi)^*(x_i-x_o)=\Phi^*\bigl((x_i-x_o)\otimes 1+1\otimes (y_i-y_o)\bigr)=(x_i-x_o)+(y_i-y_o).
  \]

  Suppose that \(\widetilde{H}^{p-1}\bigl(\Sigma_\mathsf{P}\setminus\ker(\mu\circ \Phi);\R\bigr)\neq 0\) for some \(p<n-2\). Then, by \cref{prop:cohomology-to-ann} applied to \(\mathsf{P}\) and \(\phi=\mu\circ\Phi\), there is a nonzero element \(z\in \rOS^p(\mathsf{P})\) such that
  \[
    \bigl((x_i-x_o)+(y_i-y_o)\bigr)z=0\qquad\text{for every }i\in E.
  \]
  Applying the automorphism of \(\rOS^\bullet(\M)\otimes \rOS^\bullet(\M^*)\) that multiplies the degree \(q\) part of the second factor by \((-1)^q\), we obtain a nonzero element, still denoted by \(z\), such that
  \[
    \bigl((x_i-x_o)-(y_i-y_o)\bigr)z=0,
  \]
  or \((x_i-y_i)z=0\). Thus each block of \(\mathcal P_z\) is the union of the two copies of some nonempty subset \(S\subseteq E\), with the two copies of \(o\) identified. Denote this block by \(B_S\).

  If there is only one block in \(\mathcal{P}_z\), then \cref{thm:OS-partition} gives
  \[
    p\geq \rk(\mathsf{P})-1=n-2.
  \]

  Suppose there is more than one block. We claim that for each block \(B_S\in \mathcal{P}_z\),
  \[
    \rk_\mathsf{P}(B_S)=\rk_\M(S)+\rk_{\M^*}(S)-\mathbf{1}_{o\in S}.
  \]
  When \(o\in S\), this is clear from the rank function of \(\mathsf{P}\):
  \[
    \rk_\mathsf{P}(B_S)=\min\{\rk_\M(S)+\rk_{\M^*}(S),\rk_\M(S\cup o)+\rk_{\M^*}(S\cup o)-1\}.
  \]
  When \(o\not\in S\), since \(B_S\) is a flat by \cref{thm:OS-partition}, adding \(o\) to \(B_S\) increases the rank, and applying the above formula to \(B_S\cup o\) gives \(\rk_\mathsf{P}(B_S)=\rk_\M(S)+\rk_{\M^*}(S)\).

  Since \(\M\) is connected and \(S\) is nonempty and proper,
  \[
    \rk_\M(S)+\rk_{\M^*}(S)=|S|+\rk_\M(S)+\rk_\M(E\setminus S)-\rk_\M(E)\geq |S|+1,
  \]
  hence \(\rk_\mathsf{P}(B_S)-1\geq |S|-\mathbf{1}_{o\in S}\).

  Exactly one \(B_S\) contains \(o\); hence, by \cref{thm:OS-partition},
  \[
    p\geq \sum_{B_S\in \mathcal{P}_z} (|S|-\mathbf{1}_{o\in S})=n-1\geq n-2.
  \]
  Both cases contradict \(p<n-2\).
\end{proof}

\begin{proof}[Proof of \cref{prop:Y_S-vanishing,cor:X_S-vanishing,thm:Speyer-conjecture}]
  As discussed in \cref{sec:topological-reduction,sec:symmetric-model}, \cref{cor:X_S-vanishing} implies \cref{prop:Y_S-vanishing}, which in turn implies \cref{thm:Speyer-conjecture}. \Cref{cor:X_S-vanishing} is proved by combining \cref{thm:topology-vanishing-additive-map,lem:X_S-dimension,thm:kernel-injection,thm:local-to-global}; see the beginning of \cref{sec:wkd-implies-speyer}.
\end{proof}

\section{The top-weight algebra of a simplicial fan}\label{sec:top-weight-algebra}
Throughout this section, \((\Sigma,u)\) will be a marked simplicial fan in a real vector space \(V\). As usual, we will fix the marking \(u\) and omit it in the description. We will see from the statements below that the results do not depend on the choice of the marking. We aim to prove \cref{thm:top-weight-algebra} in this section.

Recall that \(C_0^\bullet(\Sigma)\) can be viewed as the exterior face ring of \(\Sigma\). Similarly, we define
\[
  C_1^\bullet(\Sigma)=\bigoplus_{\sigma\in \Sigma}A^1(\Sigma^\sigma)_\R e_\sigma,
\]
with a differential \(d\) given by the restriction maps.

We first give \(C_0^\bullet\) and \(C_1^\bullet\) an intrinsic description. Let \(\operatorname{PL}(\Sigma)\) denote the vector space of (positively homogeneous) piecewise linear functions on the support of \(\Sigma\) that are linear on each cone.

\begin{lemma}\label{lem:exterior-face-ring-pl}
  There is a canonical isomorphism
  \[
    C_0^\bullet(\Sigma)\cong \frac{\bigwedge^
    \bullet \operatorname{PL}(\Sigma)}{\langle f_1\wedge\cdots \wedge f_k\mid f_1\cdots f_k=0 \rangle}.
  \]
\end{lemma}
\begin{proof}
  Given \(\rho\in \Sigma(1)\), let \(\varphi_\rho\in \operatorname{PL}(\Sigma)\) be determined by
  \[
    \varphi_\rho(u_\eta)=\mathbf{1}_{\eta=\rho}.
  \]
  We call it the \emph{Courant function} of \(\rho\). It is well known that these functions generate \(\operatorname{PL}(\Sigma)\). We map \(e_\rho\) to \(\varphi_\rho\) on the right-hand side, and this extends to a map of free exterior algebras. We claim that this map descends to the isomorphism in the statement.

  Since mapping \(e_\rho\) to \(\varphi_\rho\) is an isomorphism \(\oplus_\rho \R e_\rho\cong \operatorname{PL}(\Sigma)\), it remains to verify that the ideal
  \[
    J={\langle f_1\wedge\cdots \wedge f_k\mid f_1\cdots f_k=0 \rangle}
  \]
  is exactly the exterior Stanley--Reisner ideal.

  We want to prove that \(S=\{\rho_1,\ldots, \rho_k\}\) is a non-face of \(\Sigma\) if and only if
  \[
    \varphi_{\rho_1}\cdots \varphi_{\rho_k}=0.
  \]
  Take any \(v\) in the support of \(\Sigma\), and let \(\sigma\in \Sigma\) be the unique cone such that \(v\) is in the relative interior of \(\sigma\). Then
  \[
    v=\sum_{\rho\in \sigma(1)}c_\rho u_\rho, \qquad c_\rho>0.
  \]
  Hence \(\varphi_\eta(v)\neq 0\) if and only if \(\eta\in \sigma(1)\), and
  \[
    \varphi_{\rho_1}(v)\cdots \varphi_{\rho_k}(v)\neq0
  \]
  if and only if \(\rho_1,\ldots, \rho_k\) span a face of \(\sigma\).

  Suppose that \(S\) is a non-face. Then for each \(v\) there is some \(\rho_s\in S\) such that \(\rho_s\not\in \sigma(1)\), so the product is zero. Conversely, if the product is zero, the argument above shows that for any \(\sigma\in\Sigma\), there is a \(\rho_s\in S\) that is not in \(\sigma\); that is, \(S\) is a non-face of \(\Sigma\).

  This proves that the Stanley--Reisner relations are contained in \(J\). Conversely, if \(f_1\cdots f_k=0\), then for any \(\sigma\in \Sigma\), \(\prod_{i=1}^k f_i|_{\sigma}=0\). Since a polynomial ring is an integral domain, some \(f_i|_{\sigma}=0\), hence
  \[
    (f_1\wedge f_2\wedge\cdots\wedge f_k)|_\sigma=0.
  \]
  This shows that in the expression of \(f_1\wedge f_2\wedge\cdots\wedge f_k\), the coefficients of the face monomials are zero. In other words, \(f_1\wedge f_2\wedge\cdots\wedge f_k\) must be in the Stanley--Reisner ideal.
\end{proof}

\begin{lemma}\label{lem:gysin-module}
  The space \(C_1^\bullet(\Sigma)\) is a \(C_0^\bullet(\Sigma)\)-module with the following multiplication: for any two cones \(\alpha\) and \(\tau\), if \(\sigma=\alpha+\tau\in \Sigma\) and \(\alpha(1)\cap \tau(1)=\varnothing\), we define
  \[
    e_\alpha(a e_\tau)=\sgn(\alpha,\tau)R_{\tau\sigma}(a)e_\sigma,
  \]
  otherwise the multiplication is zero.
\end{lemma}

For a more intrinsic description of the module structure, see \cref{lem:gysin-module-pl} below.

\begin{proof}
  To verify that this is a valid module structure, we only need to establish the following equality:
  \[
    (e_\alpha \wedge e_\beta)(a e_\tau)=e_\alpha\bigl(e_\beta(ae_\tau)\bigr).
  \]

  If \(\alpha(1), \beta(1), \tau(1)\) are not pairwise disjoint, or \(\alpha+\beta+\tau\not\in \Sigma\), then both sides are clearly zero. Let us assume \(\alpha(1), \beta(1), \tau(1)\) are pairwise disjoint and \(\gamma=\alpha+\beta+\tau\in \Sigma\).

  In this case, write \(\sigma=\alpha+\beta\) and \(\eta=\beta+\tau\). The left-hand side is
  \[
    (e_\alpha \wedge e_\beta)(a e_\tau)=\sgn(\alpha,\beta)e_\sigma(a e_\tau)=\sgn(\alpha,\beta)\sgn(\sigma, \tau)R_{\tau\gamma}(a)e_\gamma,
  \]
  while the right-hand side is
  \[
    e_\alpha\bigl(e_\beta(ae_\tau)\bigr)=e_\alpha\bigl(\sgn(\beta,\tau)R_{\tau\eta}(a)e_{\eta}\bigr)=\sgn(\beta,\tau)\sgn(\alpha,\eta)R_{\eta\gamma}\circ R_{\tau\eta}(a)e_\gamma.
  \]

  Since \(R_{\eta\gamma}\circ R_{\tau\eta}=R_{\tau\gamma}\) and
  \[
    \sgn(\beta,\tau)\sgn(\alpha,\eta)=\sgn(\alpha,\beta)\sgn(\sigma, \tau),
  \]
  as both sides equal \(\sgn(\alpha,\beta)\sgn(\beta,\tau)\sgn(\alpha,\tau)\), the equality holds.
\end{proof}

We equip \(C_1^\bullet(\Sigma)\) with the induced graded right module structure given by \(ag=(-1)^{kq}ga\) for \(a\in C_1^k(\Sigma)\) and \(g\in C_0^q(\Sigma)\).

Define the Gysin operator \(\delta:C_0^i(\Sigma)\to C_1^{i-1}(\Sigma)\) as in \cref{sec:local-vanishing}:
\[
  \delta f(\tau) = \sum_{\sigma\gtrdot \tau} [\sigma:\tau]G_{\sigma\tau}(f(\sigma)).
\]

\begin{lemma}\label{lem:gysin-derivation}
  The map \(\delta:C_0^\bullet\to C_1^\bullet\) is a graded derivation of degree \(-1\). Specifically, it satisfies the graded Leibniz rule: for any \(f\in C_0^p\) and \(g\in C_0^q\),
  \[
    \delta(f\wedge g)=(\delta f) g+(-1)^{p}f (\delta g).
  \]
\end{lemma}
\begin{proof}
  Note that
  \[
    \delta(e_\rho)=G_{\rho0}(1)=x_\rho\in A^1(\Sigma)=C_1^0(\Sigma).
  \]
  Let \(D\) be the unique graded derivation on the free exterior algebra, determined by \(D(e_\rho)=x_\rho\). We aim to prove that \(D\) descends to a derivation on the exterior face ring and that \(\delta=D\).

  First, we show that \(D\) is well-defined on the exterior face ring of \(\Sigma\). If \(S\) is a non-cone, then by the Leibniz rule,
  \[
    D\Bigl(\bigwedge_{\rho\in S} e_\rho\Bigr)=\sum_{\rho\in S}\pm x_\rho e_{S\setminus \rho}.
  \]
  Each term must be zero. Indeed,
  \begin{itemize}
    \item If \(S\setminus \rho\) still does not span a cone in \(\Sigma\), then \(e_{S\setminus \rho}=0\).
    \item If \(S\setminus \rho\) forms a cone \(\tau\) in \(\Sigma\), then \(x_\rho e_\tau=R_{0\tau}(x_\rho) e_\tau\). But since \(\rho+\tau\not\in \Sigma\), the restriction must be zero.
  \end{itemize}
  Hence \(D\) is well-defined. Finally, if \(\sigma\in \Sigma\),
  \begin{align*}
    D(e_\sigma)&=D(e_{\rho_1}\wedge\cdots\wedge e_{\rho_k})\\&=\sum_{i}(-1)^{i-1}D(e_{\rho_i})e_{\rho_1}\wedge\cdots\wedge\widehat{e_{\rho_i}}\wedge\cdots\wedge e_{\rho_k}\\
    &=\sum_{\tau\lessdot \sigma}[\sigma:\tau]R_{0\tau}(x_{\sigma\setminus \tau})e_\tau\\
    &=\sum_{\tau\lessdot \sigma}[\sigma:\tau]G_{\sigma\tau}(1)e_\tau\\
    &=\delta(e_\sigma).
  \end{align*}
  Hence \(D=\delta\), and \(\delta\) is a graded derivation.
\end{proof}

\begin{corollary}\label{cor:top-weight-subalgebra}
  The kernel \(\Omega^\bullet(\Sigma)=\ker \delta\) is a graded subalgebra of \(C_0^\bullet(\Sigma)\).
\end{corollary}
\begin{proof}
  If \(\delta(f)=\delta(g)=0\) and \(f\) has degree \(p\), then
  \[
    \delta(f\wedge g)= (\delta f) g+(-1)^p f (\delta g)=0.\qedhere
  \]
\end{proof}

\begin{lemma}\label{lem:gysin-module-pl}
  With the \(C_0^\bullet(\Sigma)\)-module structure defined above, there is a canonical module isomorphism
  \[
    C_1^\bullet(\Sigma)\cong \frac{\operatorname{PL}(\Sigma)/L(\Sigma)\otimes \bigwedge^\bullet \operatorname{PL}(\Sigma)}{\langle [f_0]\otimes f_1\wedge \cdots \wedge f_k\mid f_0f_1\cdots f_k=0 \rangle}.
  \]
  Here \(L(\Sigma)=\operatorname{Im}\bigl(V^\vee\to \operatorname{PL}(\Sigma)\bigr)\) is the space of global linear functions.
\end{lemma}
\begin{proof}
  Again, we use \(\varphi_\rho\) as a basis of \(\operatorname{PL}(\Sigma)\). The map \[\Phi:{\operatorname{PL}(\Sigma)/L(\Sigma)\otimes \bigwedge^\bullet \operatorname{PL}(\Sigma)}\to C_1^\bullet(\Sigma)\] is defined by sending \([f]\otimes \varphi_\tau\) to
  \[
    R_{0\tau}([f])e_\tau,
  \]
  where \(\varphi_\tau=\bigwedge_{\rho\in \tau(1)}\varphi_\rho\).

  We verify that the kernel is exactly the submodule quotiented out in the statement. First, all Stanley--Reisner relations are in the kernel, using the fact that \([\varphi_\rho]=x_\rho\) and
  \[
    \ker(R_{0\tau})=\spn\{x_\rho:\rho+\tau\not\in \Sigma\}.
  \]
  Quotienting out by the Stanley--Reisner relations, we obtain a map
  \[
    \bigoplus A^1(\Sigma)\varphi_\tau\to C_1^\bullet(\Sigma).
  \]
  On the summand indexed by \(\tau\), it is \(R_{0\tau}\). The map is surjective since each restriction map \(R_{0\tau}\) is surjective.
  Using the kernel of \(R_{0\tau}\) again, we know that the kernel is generated by
  \[
    [\varphi_\rho]\otimes \varphi_\tau,\qquad \rho+\tau\not\in \Sigma.
  \]
  As in the proof of \cref{lem:exterior-face-ring-pl}, \(f_0\cdots f_k=0\) implies \(f_0\otimes f_1\wedge\cdots\wedge f_k\) is a linear combination of \(\varphi_\rho\otimes \varphi_\tau, \rho+\tau\not\in \Sigma.\) We omit the details here. Note that here we have not yet taken the equivalence class of \(f_0\). Passing to the quotient in the first factor, we get that \([f_0]\otimes f_1\wedge\cdots\wedge f_k\) is a linear combination of \([\varphi_\rho]\otimes \varphi_\tau\).

  Finally, \(\Phi\) is clearly a module homomorphism since the module structure in \cref{lem:gysin-module} is given by the restriction maps, and \(\Phi\) is defined by the same restriction maps.
\end{proof}

\begin{remark}
  Under the two identifications established above, \(\delta\) is nothing but a Koszul differential:
  \[
    \delta(f_1\wedge\cdots\wedge f_k)=\sum_{i=1}^k (-1)^{i-1} [f_i]\otimes f_1\wedge\cdots\wedge\widehat{f_i}\wedge\cdots\wedge f_k.
  \]
  This is clearly a derivation, and it sends \(\varphi_\rho\) to \([\varphi_\rho]=x_\rho\), hence it must coincide with \(\delta\).

  One can study the full Koszul resolution for \(\operatorname{PL}(\Sigma)/L(\Sigma)\) and whether \(\ker\delta\) is invariant under subdivision. We omit the details for the general case, as they are not needed in the proof. We establish below the invariance needed here.
\end{remark}

\begin{lemma}\label{lem:subdivision-pullback}
  If \(\pi:\Sigma'\to \Sigma\) is a subdivision, then it induces a canonical algebra homomorphism
  \[
    \pi^*:C_0^\bullet(\Sigma)\to C_0^\bullet(\Sigma').
  \]
  Similarly, \(\pi\) induces a canonical module homomorphism
  \[
    \pi^*:C_1^\bullet(\Sigma)\to C_1^\bullet(\Sigma').
  \]
  Moreover, \(\delta\) commutes with \(\pi^*\).
\end{lemma}
\begin{proof}
  Under the two identifications established above, this is purely formal. Any subdivision \(\pi:\Sigma'\to \Sigma\) induces a map
  \[
    \pi^*:\operatorname{PL}(\Sigma)\to \operatorname{PL}(\Sigma')
  \]
  and it commutes with the quotient maps \(\operatorname{PL}(\Sigma)\to \operatorname{PL}(\Sigma)/L(\Sigma)\) as well as \( \operatorname{PL}(\Sigma')\to \operatorname{PL}(\Sigma')/L(\Sigma')\). Note that \(L(\Sigma)=L(\Sigma')\). Moreover, the vanishing conditions do not depend on the subdivision, so \(\pi^*\) induces canonical maps and commutes with \(\delta\).
\end{proof}

\begin{remark}
  The intrinsic descriptions established above also show that \(\pi^*\) and \(\delta\) do not depend on the choice of the marking \(u\). The cochain coordinates nevertheless change. If we change the marking \(u\) to \(\lambda u\), where \(\lambda:\Sigma(1)\to \mathbb{R}_{>0}\), the Courant function \(\varphi_\rho\) becomes \(\varphi_\rho/\lambda(\rho)\); hence a cochain \(f\) becomes
  \[
    f'(\sigma)=\Bigl(\prod_{\rho\in \sigma(1)}\lambda(\rho)\Bigr)f(\sigma).
  \]

  Such a change of marking is an algebra isomorphism of \(C_0^\bullet(\Sigma)\), compatible with the module structure of \(C_1^\bullet(\Sigma)\) and with \(\delta\). Even the criterion in \cref{lem:top-weight-local-criterion} below does not depend on the choice of the marking; hence it is intrinsic.
\end{remark}

Since \(\delta\) commutes with \(\pi^*\), it is clear that \(\pi^*\) induces a map \(\Omega^\bullet(\Sigma)\to \Omega^\bullet(\Sigma')\). We need additional lemmas connecting the tropical holomorphic forms with our top-weight algebra. Recall that
\[
  \mathcal{F}^\bullet(\Sigma)=\operatorname{im}\Bigl(\bigwedge^\bullet L(\Sigma)\to C_0^\bullet(\Sigma)\Bigr)
\]
is the algebra of tropical holomorphic forms (compare \cite[Definition~13]{itenberg2019tropical} for rational fans). By the Koszul differential description of \(\delta\), it is clear that
\begin{equation}\label{eq:tropical-forms-in-top-weight}
  \mathcal{F}^\bullet(\Sigma)\subseteq \Omega^\bullet(\Sigma).
\end{equation}

\begin{lemma}\label{lem:top-weight-local-criterion}
  Let \(f\in C_0^p(\Sigma)\), \(p\geq 1\). Then \(f\in \Omega^p(\Sigma)\) if and only if for every \(\tau\in \Sigma(p-1)\), there exists \(g\in \mathcal{F}^p(\Sigma)\) such that
  \[
    f(\sigma)=g(\sigma)\qquad \text{for all }\sigma\gtrdot \tau.
  \]
\end{lemma}
\begin{proof}
  Assume that such a \(g\) exists for every \(\tau\). Since \((\delta f)(\tau)\) only depends on the values of \(f\) on the cones \(\sigma\gtrdot \tau\), we have
  \[
    (\delta f)(\tau)=(\delta g)(\tau)=0.
  \]

  Conversely, suppose \(\delta f=0\). Fix \(\tau\in \Sigma(p-1)\); we aim to find \(g\in \mathcal{F}^p(\Sigma)\) such that \(g\) has the same values as \(f\) on the cones \(\sigma\gtrdot \tau\). Any such cone \(\sigma\) is of the form \(\sigma=\tau+\rho\) for some \(\rho\in \Sigma(1)\). Recall that
  \[
    \delta f(\tau)=\sum_{\substack{\rho\in \Sigma(1)\\\tau+\rho\gtrdot \tau}}[\tau+\rho:\tau] G_{(\tau+\rho)\tau}(f(\tau+\rho))=0.
  \]
  Note that \(G_{(\tau+\rho)\tau}(f(\tau+\rho))=f(\tau+\rho)x_{\rho/\tau}\in A^1(\Sigma^\tau)\), so it can also be rewritten as
  \[
    \sum_{\substack{\rho\in \Sigma(1)\\\tau+\rho\gtrdot \tau}}[\tau+\rho:\tau] f(\tau+\rho) x_{\rho/\tau}=0.
  \]

  By the presentation of the Chow ring of \(\Sigma^\tau\), every linear relation among the \(x_{\rho/\tau}\) is induced by a linear functional on \(V/\spn \tau\). Equivalently, there exists \(m\in V^\vee\) such that \(m|_\tau=0\), and
  \[
    m(u_\rho)=[\tau+\rho:\tau]f(\tau+\rho)\qquad\text{for all }\tau+\rho\gtrdot \tau.
  \]

  To get an explicit formula for \(g\), write \(\tau=\{\rho_1<\cdots<\rho_{p-1}\}\). Choose \(m_1,\ldots, m_{p-1}\in V^\vee\) such that \(m_i(u_{\rho_j})=\mathbf{1}_{i=j}\). Then
  \[
    g=m\wedge m_1\wedge\cdots\wedge m_{p-1}
  \]
  has the desired property. Indeed,
  \[
    g(\tau+\rho)=(m\wedge m_1\wedge\cdots\wedge m_{p-1})(\tau+\rho)=[\tau+\rho:\tau]m(u_\rho)=f(\tau+\rho).
  \]
  The incidence sign is precisely the sign when we move \(u_{\rho}\) to the front.
\end{proof}

\begin{corollary}\label{cor:top-weight-restriction}
  For any subfan \(\Sigma_0\subseteq \Sigma\), the restriction map
  \[
    C_0^p(\Sigma)\to C_0^p(\Sigma_0)
  \]
  maps \(\Omega^p(\Sigma)\) to \(\Omega^p(\Sigma_0)\).
\end{corollary}
\begin{proof}
  Let \(f\in \Omega^p(\Sigma)\). By \cref{lem:top-weight-local-criterion}, for every \(\tau\in \Sigma(p-1)\), there exists \(g\in \mathcal{F}^p(\Sigma)\) such that \(f\) and \(g\) coincide on the cones \(\eta\gtrdot \tau\). Then, for every \(\tau\in \Sigma_0(p-1)\), \(f|_{\Sigma_0}\) and \(g|_{\Sigma_0}\) coincide on the cones \(\eta\gtrdot \tau\) with \(\eta\in \Sigma_0\). Hence \(f|_{\Sigma_0}\in \Omega^p(\Sigma_0)\), again by \cref{lem:top-weight-local-criterion}.
\end{proof}

For the rational case of the following lemma, compare \cite[Section~2.9]{amini2021homology}. We include the proof here for the sake of completeness.

\begin{lemma}\label{lem:tropical-forms-subdivision}
  If \(\pi:\Sigma'\to \Sigma\) is a subdivision, then the canonical map \(\pi^*:\mathcal{F}^\bullet(\Sigma)\to \mathcal{F}^\bullet(\Sigma')\) is an isomorphism.
\end{lemma}
\begin{proof}
  Recall that, by definition,
  \[
    \mathcal{F}^\bullet(\Sigma)=\operatorname{im}\Bigl(\bigwedge^\bullet V^\vee\to C_0^\bullet(\Sigma)\Bigr).
  \]

  The source space clearly does not depend on \(\Sigma\). We show that the kernel is the same for \(\Sigma\) and \(\Sigma'\). An element \(g\in \bigwedge^\bullet V^\vee\) is in the kernel if and only if \(g|_\sigma=0\) for each \(\sigma\in \Sigma\). Since each \(\sigma'\in \Sigma'\) is contained in some \(\sigma\in \Sigma\), and each \(\sigma\in \Sigma\) contains some \(\sigma'\in \Sigma'\) of the same dimension, hence with the same linear span, \(g\) is in the kernel for \(\Sigma\) if and only if \(g\) is in the kernel for \(\Sigma'\).
\end{proof}

\begin{lemma}\label{lem:restriction-to-maximal-cone}
  Let \(\sigma\in \Sigma\) be a maximal cone.
  \begin{enumerate}
    \item The restriction map \(\mathcal{F}^\bullet(\Sigma)\to C_0^\bullet(\sigma)\) is surjective.
    \item If \(\Sigma\) has convex support, then the restriction map \(\Omega^p(\Sigma)\to C_0^p(\sigma)\) is injective for every \(p\geq 1\).
  \end{enumerate}
\end{lemma}
\begin{proof}
  (1) By definition, an element of
  \[
    C_0^1(\sigma)=\bigoplus_{\rho\in \sigma(1)} \R e_\rho
  \]
  is just a collection of values on its rays. Since \(\sigma\) is simplicial, any such collection can be extended to a linear functional on \(V\), hence the restriction map is surjective in degree \(1\). Since \(C_0^\bullet(\sigma)\) is generated by its degree \(1\) part, the surjectivity follows.

  (2) Without loss of generality, suppose \(\spn \Sigma=V\) and set \(d=\dim V\). Fix \(p\geq 1\). Let \(f\in \Omega^p(\Sigma)\) such that \(f|_\sigma=0\). We claim that \(f=0\). Since the support of \(\Sigma\) is convex, it is pure of dimension \(d\), and its maximal cones are connected through facets. It suffices to prove that if \(\sigma\cap \sigma'=\tau\in \Sigma(d-1)\), then \(f|_{\sigma'}=0\). Equivalently, we want to show that for any \(\eta\in \sigma'(p)\), \(f(\eta)=0\).

  If \(\eta\leq \tau\), then \(f(\eta)=0\) by the assumption \(f|_{\sigma}=0\). Otherwise, we may write
  \[
    \eta=\gamma+\rho',\qquad \gamma\in \tau(p-1),\  \rho'\in \sigma'(1).
  \]

  By \cref{lem:top-weight-local-criterion}, there exists \(g\in \mathcal{F}^{p}(\Sigma)\) such that
  \[
    g(\gamma+\rho)=f(\gamma+\rho)\qquad\text{for all }\rho \text{ such that }\rho+\gamma\in \Sigma.
  \]
  Recall that in the proof of \cref{lem:top-weight-local-criterion} we have an explicit formula for \(g\):
  \[
    g=m\wedge m_1\wedge \cdots\wedge m_{p-1},
  \]
  where \(m|_\gamma=0\) and \(m(u_\rho)=[\gamma+\rho:\gamma]f(\gamma+\rho)\). Hence \(m(u_\rho)=0\) for all \(\rho\) such that \(\rho+\gamma\in \sigma(p)\). Since \(\sigma\) is full-dimensional, together with \(m|_\gamma=0\), we conclude that \(m=0\), hence \(g=0\), so \(f(\eta)=g(\eta)=0\). Letting \(\eta\) range over all \(p\)-faces of \(\sigma'\), we conclude that \(f|_{\sigma'}=0\).
\end{proof}

\begin{lemma}\label{lem:top-weight-convex-support}
  Suppose that \(\Sigma\) has convex support. Then the inclusion
  \[
    \mathcal{F}^\bullet(\Sigma)\hookrightarrow \Omega^\bullet(\Sigma)
  \]
  is an isomorphism.
\end{lemma}
\begin{proof}
  Choose a maximal cone \(\sigma\in \Sigma\) and fix \(p\geq 1\). Consider the restriction map
  \[
    \Omega^p(\Sigma)\to C_0^p(\sigma).
  \]
  By \cref{lem:restriction-to-maximal-cone}, this restriction map is injective. Then
  \[
    \mathcal{F}^\bullet(\Sigma)\hookrightarrow \Omega^\bullet(\Sigma)\hookrightarrow C_0^\bullet(\sigma).
  \]
  However, the composition is surjective, again by \cref{lem:restriction-to-maximal-cone}. Therefore the first inclusion map must also be surjective, hence an isomorphism.
\end{proof}

\begin{proposition}\label{prop:top-weight-subdivision}
  If \(\pi:\Sigma'\to \Sigma\) is a subdivision, then the canonical map \(\pi^*:\Omega^\bullet(\Sigma)\to \Omega^\bullet(\Sigma')\) is an isomorphism.
\end{proposition}
\begin{proof}
  Fix \(p\geq 1\). Let \(f\in \Omega^p(\Sigma)\). We first show injectivity of \(\pi^*\).

  For each \(\sigma\in \Sigma\), let \(\Sigma'|_{\sigma}\) denote the subdivision of \(\sigma\) induced by \(\Sigma'\). By the previous lemmas, we have a canonical isomorphism
  \[
    C_0^p(\sigma)=\mathcal{F}^p(\sigma)\xrightarrow{\sim} \mathcal{F}^p(\Sigma'|_\sigma)=\Omega^p(\Sigma'|_\sigma),
  \]
  where the first equality follows from the simpliciality of \(\sigma\), as we showed in \cref{lem:restriction-to-maximal-cone}. Hence \(\pi^*\) is an isomorphism \(\Omega^p(\sigma)\cong \Omega^p(\Sigma'|_\sigma)\).

  In particular, if \(\pi^* f=0\), then for each \(\sigma\in \Sigma\),
  \[
    \pi^*(f|_\sigma)=(\pi^*f)|_{\Sigma'|_\sigma}=0,
  \]
  hence \(f|_\sigma=0\) for each \(\sigma\), so \(f=0\).

  To show surjectivity, we show that the local lifts from the isomorphism \(\pi^*:\Omega^p(\sigma)\cong \Omega^p(\Sigma'|_\sigma)\) can be patched into one global lift. Let \(g\in\Omega^p(\Sigma')\). For each \(\sigma\in \Sigma\), let \(f_\sigma\in \Omega^p(\sigma)=C_0^p(\sigma)\) be the unique element such that
  \[
    \pi^*(f_\sigma)=g|_{\Sigma'|_\sigma}.
  \]
  Here \(g|_{\Sigma'|_\sigma}\in \Omega^p(\Sigma'|_\sigma)\) by \cref{cor:top-weight-restriction}. Since the \(f_\sigma\) are cochains, patching \(\{f_\sigma\}\) only requires compatibility. It suffices to show that
  \[
    f_\sigma|_\tau=f_\tau\qquad\text{for all }\tau<\sigma.
  \]
  But this follows from the fact that \(\pi^*\) commutes with the restrictions, so
  \[
    \pi^*(f_\sigma|_\tau)=\pi^*(f_\sigma)|_\tau=g|_{\Sigma'|_\sigma}|_{\Sigma'|_\tau}=g|_{\Sigma'|_\tau}=\pi^*(f_\tau).
  \]
  Since \(\pi^*\) is an isomorphism when restricted to \(\tau\), the equality follows.

  Let \(f\) be the unique global lift in \(C_0^p(\Sigma)\). It remains to show that \(\delta f=0\). By \cref{lem:top-weight-local-criterion}, it is equivalent to construct, for each \(\tau\in \Sigma(p-1)\), an \(h\in \mathcal{F}^p(\Sigma)\) such that
  \[
    f(\sigma)=h(\sigma)\quad\text{for all }\sigma\gtrdot \tau.
  \]

  Fix any \(\tau\in \Sigma(p-1)\) and choose \(\tau'\in \Sigma'(p-1)\) contained in \(\tau\). By \cref{lem:top-weight-local-criterion,lem:tropical-forms-subdivision}, there exists \(h\in \mathcal{F}^p(\Sigma)\cong\mathcal{F}^p(\Sigma')\) such that
  \[
    (\pi^*h)(\sigma')=g(\sigma')\qquad\text{for all }\sigma'\gtrdot \tau'.
  \]
  We claim that this is our desired \(h\).

  For each \(\sigma\gtrdot \tau\), choose \(\sigma'\in \Sigma'(p)\) that is contained in \(\sigma\) and contains \(\tau'\). This is possible because \(\Sigma'|_\sigma\) is pure of dimension \(p\), so \(\tau'\) is contained in some maximal \(\sigma'\in \Sigma'|_\sigma\). Now, since \(g=\pi^*f\), we have
  \[
    (\pi^*h)(\sigma')=(\pi^*f)(\sigma').
  \]
  By the injectivity established in \cref{lem:restriction-to-maximal-cone}, the restriction map \(\Omega^p(\Sigma'|_\sigma)\to C_0^p(\sigma')\) is injective, and both \(\pi^*h\) and \(\pi^*f\) are in \(\Omega^\bullet\), and so are their restrictions to \(\Sigma'|_\sigma\) by \cref{cor:top-weight-restriction}; hence \(\pi^*h\) and \(\pi^*f\) coincide on \(\Sigma'|_\sigma\).
  Consequently, \(h(\sigma)=f(\sigma)\), hence the result.
\end{proof}

\begin{proof}[Proof of \cref{thm:top-weight-algebra}]
  Combine \cref{cor:top-weight-subalgebra}, \cref{lem:subdivision-pullback} and \cref{prop:top-weight-subdivision}.
\end{proof}

\section{The top-weight algebra of Bergman fans}
Throughout this section, let \(\M\) be a loopless matroid of rank \(r\) on \(E=[n]\), and let \(V=\R^n/\R \mathbf{1}\). Let \(\Sigma_\M\subseteq V\) be the Bergman fan of \(\M\), with the primitive marking \(u\). Choose a linear order on \(\Sigma_\M(1)\). For a cone \(\sigma\in \Sigma_\M\) with \(\sigma(1)=\{\rho_1<\cdots< \rho_k\}\), we write
\[
  u_\sigma=u_{\rho_1}\wedge\cdots \wedge u_{\rho_k}\in \bigwedge^k V.
\]

Now \cref{thm:os-top-weight} follows from the following two results.

\begin{theorem}[{\cite[Theorem~1.4]{zharkov2013orlik}}]\label{thm:zharkov-evaluation}
  The evaluation map
  \[
    \operatorname{ev}:\rOS^\bullet(\M)\to \mathcal{F}^\bullet(\Sigma_\M)
  \]
  defined by
  \[
    \operatorname{ev}(z)(\sigma)=z(u_\sigma)
  \]
  is an isomorphism of graded \(\R\)-algebras.
\end{theorem}
\begin{proof}
  The identification in \cite[Section~3]{zharkov2013orlik} is obtained by embedding \(e_I\) into \(V\) and choosing the dual basis for that, which is exactly the primitive marking here. Thus the identification is merely the evaluation map.

  Moreover, the projective Orlik--Solomon algebra used in the cited paper is the subalgebra generated by \(x_i-x_j\), which coincides with our \(\rOS^\bullet(\M)\) \cite[Lemma~1]{denham2016higher}.
\end{proof}

\begin{theorem}\label{thm:tropical-forms-top-weight}
  We have \(\mathcal{F}^\bullet(\Sigma_\M)=\Omega^\bullet(\Sigma_\M)\).
\end{theorem}
\begin{proof}
  By \cref{eq:tropical-forms-in-top-weight}, \(\mathcal{F}^\bullet(\Sigma_\M)\subseteq \Omega^\bullet(\Sigma_\M)\).
  We only need to show that both sides have the same dimension.
  This follows from the exactness of the tropical Deligne resolution \cite[Theorem~5.9]{amini2020hodge} at the second term. Note that in their notation, \(H^0(\sigma)=A^0(\Sigma^\sigma)\) and \(H^2(\sigma)=A^1(\Sigma^\sigma)\), and their maps are exactly given by Gysin maps. The first term \(\mathbf{F}^p(0)\) is exactly our \(\mathcal{F}^p(\Sigma_\M)\).
\end{proof}

We are in a position to prove \cref{prop:cohomology-to-ann}.

\begin{proof}[Proof of \cref{prop:cohomology-to-ann}]
  As in the proof of \cref{thm:kernel-injection}, we construct a nonnegative PL convex function \(b\) such that
  \[
    \{b=0\}=\ker \phi.
  \]
  Let \(\pi:\Sigma\to \Sigma_\M\) be a unimodular quasi-projective subdivision of \(\Sigma_\M\), such that \(b\) is linear on each cone. We choose a marking \(u\) on \(\Sigma\) such that \(b(u_\rho)=1\) for \(\rho\) outside \(\ker \phi\), as in \cref{sec:local-vanishing}. Choose any ample divisor \(a\in A^1(\Sigma)\). Let \(\Sigma_0\) be the full subfan of \(\Sigma\) generated by rays outside \(\ker\phi\). An element of \(\widetilde{H}^{i-1}(\Sigma\setminus \ker \phi;\R)\) is represented by a harmonic cochain \(f\in C_0^i(\Sigma_0)\). Let \(\tilde{f}\) be the zero extension of \(f\) to the full \(\Sigma\).

  There is a notation conflict here. In this proof, \(C_1^i(\Sigma_0)\) and \(\delta\) are as in \cref{sec:local-vanishing}:
  \[
    C_1^i(\Sigma_0)=\bigoplus_{\sigma\in \Sigma_0(i)}A^1(\Sigma^\sigma),
  \]
  that is, we use the star fans of \(\Sigma\), not of \(\Sigma_0\). The notation \(C_1^i(\Sigma_0)\) in \cref{sec:top-weight-algebra} uses the star fans of \(\Sigma_0\) itself.

  We first note that \(\Sigma\) is a Lorentzian \(d\)-fan, where \(d=r-1\), since the Lorentzian property only depends on the support \cite[Theorem~7.2]{ross2023lorentzian}. The Hodge--Riemann form of any star fan of \(\Sigma\) is nondegenerate. In fact, \(\Sigma_\M\) is a Lefschetz fan and the Lefschetz property also only depends on the support; see \cite[Definition~1.5 and Theorem~1.6]{ardila2023lagrangian}.

  The nondegeneracy of the Hodge--Riemann form implies that the inner product \((-,-)\) on \(C_1^\bullet\) used in \cref{sec:local-vanishing} is nondegenerate.
  When \(i<d\), the Bochner argument in \cref{sec:local-vanishing} shows that \(\delta f=0\). When \(i=d\), \(Bf=0\) for dimension reasons; hence
  \[
    (\delta f,\delta f)=-(\Lambda Bf,f)=0.
  \]
  Hence \(\delta f=0\) by the nondegeneracy of the inner product.

  We claim that \(\delta \tilde{f}=0\). This is clear from the fact that the operator \(\delta\) goes from higher-dimensional cones to lower-dimensional cones:
  \[
    (\delta \tilde{f})(\tau)=\sum_{\sigma\gtrdot \tau} [\sigma:\tau]G_{\sigma\tau}(\tilde{f}(\sigma)).
  \]

  If \(\tau\in \Sigma_0\), the nonzero terms in the above summation give exactly \((\delta f)(\tau)=0\). If \(\tau\not\in \Sigma_0\), then every \(\sigma\gtrdot \tau\) is also not in \(\Sigma_0\), hence every term vanishes. In fact, we have shown that \(\delta\) commutes with the zero extension.
  Hence \(\tilde{f}\in \Omega^i(\Sigma)\cong \Omega^i(\Sigma_\M)\), where the isomorphism is that of \cref{prop:top-weight-subdivision}. The zero extension map is clearly injective.

  Next we show that \(\phi^*W^\vee\) annihilates \(\tilde{f}\). Let \(m\in \phi^*W^\vee\). Since \(m\) is linear, \(m\in \Omega^1(\Sigma)\). Thus, by \cref{cor:top-weight-subalgebra},
  \[
    m\wedge \tilde{f}\in \Omega^{i+1}(\Sigma).
  \]

  Since \(m\) vanishes on \(\ker \phi\), \(m\wedge \tilde{f}\) is also the zero extension of \(m\wedge f\). Hence \(\delta(m\wedge f)=0\).

  To show that \(m\) annihilates \(\tilde{f}\), it suffices to show that \(m\wedge f=0\). Since \(d^\dagger=\Lambda \delta\) by \cref{lem:adjoint-relation}, \(d^\dagger (m\wedge f)=0\). We claim that \(m\wedge f\) is \(d\)-exact. Assuming this for the moment, write \(m\wedge f=d h\); then
  \[
    (m\wedge f, m\wedge f)=\bigl(h, d^\dagger(m\wedge f)\bigr)=0.
  \]
  Hence \(m\wedge f=0\).

  To show that \(m\wedge f\) is \(d\)-exact, we need a ``Cartan identity'' for \(m\). Let \(D_m:C_0^\bullet(\Sigma_0)\to C_0^\bullet(\Sigma_0)\) be a degree zero operator such that
  \[
    (D_m c)(\sigma)=\Bigl(\sum_{\rho\in \sigma(1)}m(u_\rho)\Bigr)c(\sigma).
  \]
  We claim that
  \[
    [D_m, d] c=m\wedge c.
  \]

  On the left-hand side,
  \begin{align*}
    [D_m,d]c(\sigma)&=\Bigl(\sum_{\rho\in \sigma(1)}m(u_\rho)\Bigr)\Bigl(\sum_{\tau\lessdot \sigma}[\sigma:\tau] c(\tau)\Bigr)-\sum_{\tau\lessdot \sigma}[\sigma:\tau]\Bigl(\sum_{\rho\in \tau(1)}m(u_\rho)\Bigr) c(\tau)\\
    &= \sum_{\tau\lessdot \sigma}[\sigma:\tau] m(u_{\sigma\setminus \tau})c(\tau)\\
    &= (m\wedge c)(\sigma).
  \end{align*}
  The last line is by the definition of the shuffle product.

  Since \(f\) is \(d\)-closed,
  \[
    m\wedge f = -dD_m f,
  \]
  so \(m\wedge f\) is \(d\)-exact.
\end{proof}

\begin{remark}
  We sketch a more conceptual proof of \([D_m,d]=m\wedge(-)\) here. Note that \(D_m\) is the unique degree 0 derivation on \(C_0^\bullet(\Sigma_0)\) such that
  \[
    D_m(e_\rho)=m(u_\rho)e_\rho.
  \]
  The proof is very similar to that of \cref{lem:gysin-derivation}.

  Note also that \(d\) is just a left multiplication:
  \[
    dc=\Bigl(\sum_{\rho\in \Sigma_0(1)} e_\rho\Bigr)\wedge c.
  \]

  Hence \([D_m,d]=m\wedge(-)\) is merely a consequence of the Leibniz rule.
\end{remark}

\section{An Orlik--Solomon partition theorem}
The goal of this section is to prove \cref{thm:OS-partition}. Throughout this section, \(\M\) is a loopless matroid on \(E=[n]\) with rank function \(\rk\). We fix a base field \(\Bbbk\).
\subsection{The Orlik--Solomon algebra}
The \emph{Orlik--Solomon algebra} \(\OS(\M;\Bbbk)\) is defined as
\[
  \OS(\M;\Bbbk)=\frac{\bigwedge^\bullet\bigl(\bigoplus_{i\in E}\Bbbk x_i\bigr)}{\langle \partial x_C\mid C \text{ is a circuit of }\M\rangle}.
\]
Here \(\partial\) is the unique degree \(-1\) derivation such that
\[
  \partial x_i=1,\qquad i\in E.
\]
The \emph{reduced Orlik--Solomon algebra} \(\rOS^\bullet(\M)\) is the subalgebra \(\ker \partial\).

We will omit the base field in the rest of the section.
We need the following standard facts in the proof; see \cite[Chapter~3]{orlik1992arrangements} and \cite{denham2016higher}.

\subsection*{Cartan identity}
Let \(L_i\) be the multiplication by \(x_i\) on the left. Then
\[
  \partial L_i+L_i \partial=\operatorname{id}.
\]
This follows from the Leibniz rule and \(\partial x_i=1\):
\[
  \partial(x_i z)=\partial(x_i)z-x_i\partial z.
\]

\subsection*{Flat decomposition}
For a subset \(I\subset E\), we write \(x_I=\prod_{i\in I}x_i\).
\begin{lemma}
  If \(I\) is dependent, then \(x_I=0\).
\end{lemma}

Let \(\mathcal{L}^p(\M)\) be the set of all rank-\(p\) flats of \(\M\). For \(F\in\mathcal{L}^p(\M)\), write
\[
  A_F=\spn\{x_I\mid |I|=p, \operatorname{cl}_\M(I)=F\}.
\]
\begin{lemma}[{\cite[Proposition~2.10]{orlik1980combinatorics}; see also \cite[Proposition~4.3]{lam2024matroids}}]
  \[
    \OS^p(\M)=\bigoplus_{F\in \mathcal{L}^p(\M)}A_F.
  \]
\end{lemma}
For \(w\in \OS^p(\M)\), let \(w_F\) be the \(F\)-component of \(w\).
\begin{corollary}\label{cor:os-annihilator-flats}
  Let \(w\in\OS^p(\M)\) and \(i\in E\). Then \(x_iw=0\) if and only if
  \[
    i\in F \qquad\text{for all }F\in \mathcal{L}^p(\M)\text{ such that } w_F\neq 0.
  \]
\end{corollary}
\begin{proof}
  If \(i\in F\) for all \(F\) such that \(w_F\neq 0\), then \(x_i w_F=0\), hence \(x_iw=0\). Conversely, suppose \(x_i w=0\). Then \(0=\partial(x_i w)=w-x_i\partial w\), that is, \(w=x_i \partial w\). Decomposing \(\partial w\) according to flats gives the desired result.
\end{proof}

\subsection*{Deletion--contraction}
For any nonloop \(e\), there is a short exact sequence of \(\Bbbk\)-vector spaces (see \cite[(14)]{denham2016higher} and, for arrangements, \cite[Theorem~3.65]{orlik1992arrangements})
\[
  0\to \OS^p(\M\setminus e)\to \OS^p(\M)\xrightarrow{\Res_e}\OS^{p-1}(\M/e)\to 0,
\]
where the map \(\Res_e\) is defined on monomials by
\[
  \Res_e(x_ex_I)=x_I,
\]
and \(\Res_e(x_I)=0\) if \(e\not\in I\). Moreover, the residue map has the following two properties:
\[
  \Res_e\partial+\partial\Res_e=0,\qquad \Res_e(x_iw)=-x_i\Res_e(w),\qquad i\neq e.
\]
Both identities can be verified directly on monomials.

\subsection*{Simplification invariance}
If \(i\) and \(j\) are parallel, then \(x_i=x_j\). Moreover, the simplification induces an isomorphism \cite[Section~2.3]{denham2016higher}
\[
  \OS(\M)\cong \OS(\operatorname{si}\M).
\]

\subsection{The proof}
Let \(0\neq z\in \rOS^p(\M)\). Recall that the partition \(\mathcal{P}_z\) is defined by
\[
  i\sim j\Longleftrightarrow (x_i-x_j)z=0.
\]

\begin{proposition}\label{prop:os-block-flat}
  Each block \(S\) of \(\mathcal{P}_z\) is a flat of rank at most \(p+1\).
\end{proposition}
\begin{proof}
  Write \(y=x_i z\) for \(i\in S\). By the definition of \(\mathcal{P}_z\), this element does not depend on the choice of \(i\). Since \(\partial z=0\), we have
  \[
    \partial y=z.
  \]
  Since \(y=x_i z\), each flat \(F\) such that \(y_F\neq 0\) contains \(i\) by \cref{cor:os-annihilator-flats}. As \(i\in S\) is arbitrary, \(S\subseteq F\) for every such \(F\).

  Suppose \(S\) is not a flat. Take \(a\) in the closure of \(S\) but not in \(S\). Let \(F\) be a flat such that \(y_F\neq 0\). Since \(F\) is a flat containing \(S\), we have \(a\in F\). Hence
  \[
    x_a y_F=0.
  \]
  Since this is true for every \(F\) such that \(y_F\neq 0\), we have \(x_a y=0\). But then \(x_i z=y=\partial(x_a y)+x_a \partial y=x_a z\), so \(a\in S\), a contradiction.

  Hence \(S\) must be a flat contained in \(F\), for every \(F\) such that \(y_F\neq 0\). Since \(y\) has degree \(p+1\), each such \(F\) has rank at most \(p+1\), so \(S\) has rank at most \(p+1\).
\end{proof}

\begin{lemma}\label{lem:nonzero-residue}
  Suppose \(\M\) is simple. Let \(0\neq w\in\rOS^q(\M)\) with \(q\geq 1\). For every subset \(S\subseteq E\) of rank at most \(q\), there exists \(e\in E\setminus \operatorname{cl}_{\M}(S)\) such that
  \[
    \Res_e(w)\neq 0.
  \]
\end{lemma}
\begin{proof}
  Without loss of generality, we may assume that \(S\) is a flat.
  Suppose, for contradiction, that \(\Res_e(w)=0\) for every \(e\in E\setminus S\). For such an \(e\), the exactness of the deletion--contraction sequence gives \(w\in \OS^q(\M\setminus e)\).

  For \(f\in E\setminus (S\cup\{e\})\), we claim that \(\Res_f(w)=0\) still holds when we view \(w\) as an element of \(\OS^q(\M\setminus e)\). Indeed, the following diagram commutes by the definition of the residue maps:
  \[
    \begin{array}{ccc}
      \OS^q(\M\setminus e)&\hookrightarrow&
      \OS^q(\M)\\
      \downarrow{\scriptstyle\Res_f}&&
      \downarrow{\scriptstyle\Res_f}\\
      \OS^{q-1}\bigl((\M/f)\setminus e\bigr)&\hookrightarrow&
      \OS^{q-1}(\M/f)
    \end{array}
  \]
  The bottom map is injective since simplicity of \(\M\) implies that \(e\) is a nonloop of \(\M/f\). This proves the claim. Deleting the elements outside \(S\) one at a time, we obtain \(w\in\OS^q(\M|_S)\). Since \(w\neq 0\) and \(q\geq 1\), \(S\) is nonempty. Pick any \(i\in S\). Then \(x_i w=0\) since \(q\geq \rk_\M(S)\). As \(\partial w=0\) by hypothesis, Cartan's identity gives
  \[
    w=\partial(x_i w)+x_i \partial w=0,
  \]
  a contradiction.
\end{proof}

We can iterate the preceding lemma several times.
\begin{lemma}\label{lem:iterated-residue}
  Let \(\M\) be a simple matroid.
  Let \(S\subseteq E\) with \(\rk_\M(S)=s\geq 1\), and let
  \[
    0\neq w\in\rOS^{s-1+k}(\M),\qquad k\geq 0.
  \]
  Then there exist a simple matroid \(\mathsf{N}\) with \(\mathsf{N}|_S=\M|_S\) and a linear map
  \[
    \varphi:\rOS^\bullet(\M)\to \rOS^{\bullet-k}(\mathsf{N})
  \]
  obtained by composing \(k\) residue maps outside \(S\) and simplification isomorphisms retaining \(S\), such that
  \[
    \varphi(w)\neq 0.
  \]
\end{lemma}
\begin{proof}
  We proceed by induction on \(k\). When \(k=0\), take \(\mathsf{N}=\M\) and \(\varphi\) to be the identity map. Suppose \(k>0\). Since \(s-1+k\geq s\), \cref{lem:nonzero-residue} gives \(e\notin\operatorname{cl}_\M(S)\) such that
  \[
    w'=\Res_e(w)\neq 0.
  \]

  For every \(X\subseteq S\), we have \(e\notin\operatorname{cl}_\M(X)\), so
  \[
    \rk_{\M/e}(X)=\rk_\M(X\cup\{e\})-1=\rk_\M(X).
  \]
  Thus \((\M/e)|_S=\M|_S\) is simple, and we may retain every element of \(S\) when simplifying \(\M/e\). Apply the induction hypothesis with \(k-1\) to the image of \(w'\) under this simplification. Composing \(\Res_e\), the simplification isomorphism, and the resulting map in that order gives the required \(\varphi\).
\end{proof}

For a partition \(\mathcal{P}\) of a subset of \(E\), we define
\[
  q_\M(\mathcal{P})=\sum_{S\in \mathcal{P}} (\rk_{\M}(S)-1).
\]
We will omit \(\M\) and simply write \(q\) if the matroid is clear from the context.

For a subset \(S\subset E\), \(\mathcal{P}\) induces a partition of \(S\) by intersecting each block with \(S\) and removing the empty blocks. We denote it by \(\mathcal{P}|_S\).

\begin{proposition}\label{prop:os-partition-bound}
  Suppose \(\M\) is a loopless matroid on \(E\), with its reduced Orlik--Solomon algebra \(\rOS^\bullet(\M)\).
  For any \(0\neq z\in \rOS^p(\M)\), we have
  \[
    q_\M(\mathcal{P}_z)\leq p.
  \]
  Moreover, \(q_\M(\mathcal{Q})>q_\M(\mathcal{P}_z)\) for every proper coarsening \(\mathcal{Q}\) of \(\mathcal{P}_z\).
\end{proposition}
\begin{proof}
  We may assume that \(\M\) is simple, since parallel elements lie in the same block of \(\mathcal P_z\) and simplification preserves the ranks of all blocks and their unions. We proceed by induction on \(p\).

  When \(p=0\), \(z\) is a nonzero constant. For distinct \(i,j\), we have \((x_i-x_j)z=0\) if and only if \(i\) is parallel to \(j\). Since \(\M\) is simple, each block is a singleton and \(q(\mathcal{P}_z)=0\). Any proper coarsening increases \(q\).

  Suppose \(p\geq 1\) and the degree bound holds in all lower degrees.

  \emph{Step 1.}
  We first prove the following key statement. If \(S\) is a union of at least two blocks of \(\mathcal{P}_z\) and \(\rk(S)\leq p+1\), then there exists a coarsening \(\mathcal{Q}\) of \(\mathcal{P}_z|_S\) such that
  \[
    q(\mathcal{Q})\leq \rk(S)-2.
  \]
  In other words, replacing the single block \(S\) by the blocks of \(\mathcal Q\) decreases \(q\) by at least one.

  Take \(a,b\) from distinct blocks in \(S\). By definition,
  \[
    0\neq (x_a-x_b)z\in \rOS^{p+1}(\M).
  \]
  Set \(s=\rk(S)\), so \(2\leq s\leq p+1\). Applying \cref{lem:iterated-residue} to \((x_a-x_b)z\) with \(k=p+2-s\geq 1\), we obtain a simple matroid \(\mathsf{N}\) and a map \(\varphi\) such that \(\mathsf{N}|_S=\M|_S\) and
  \[
    0\neq\varphi\bigl((x_a-x_b)z\bigr)\in \rOS^{s-1}(\mathsf{N}).
  \]
  Set \(w=\varphi(z)\in\rOS^{s-2}(\mathsf{N})\). Each of the \(k\) residue maps contributes a sign when we move \(x_i-x_j\) past it, and each simplification retains \(S\). Thus
  \[
    \varphi\bigl((x_i-x_j)z\bigr)=(-1)^k(x_i-x_j)w,\qquad\text{for all }i,j\in S.
  \]
  Taking \(i=a\) and \(j=b\) shows that \(w\neq 0\). The same identity shows that \(\mathcal{Q}=\mathcal{P}_w|_S\) coarsens \(\mathcal{P}_z|_S\). Hence
  \[
    q_{\M}(\mathcal{Q})=q_{\mathsf{N}}(\mathcal{Q})\leq q_{\mathsf{N}}(\mathcal{P}_w)\leq s-2.
  \]
  The equality follows from \(\mathsf{N}|_S=\M|_S\). The first inequality follows since intersecting a block with \(S\) cannot increase its rank, and the second follows by induction since \(s-2<p\).

  \emph{Step 2.} We construct a coarsening \(\mathcal{R}\) of \(\mathcal{P}_z\) such that \(q(\mathcal{R})\leq p\). By \cref{lem:nonzero-residue} with \(S=\varnothing\), choose \(e\) such that \(z'=\Res_e(z)\neq 0\). Since \(\M\) is simple, \(\M/e\) is loopless. By the induction hypothesis applied to \(z'\in\rOS^{p-1}(\M/e)\),
  \[
    \sum_{S\in \mathcal{P}_{z'}}(\rk_{\M/e}(S)-1)\leq p-1.
  \]

  We first lift \(\mathcal{P}_{z'}\) to \(E\). Since
  \[
    \Res_e\bigl((x_i-x_j)z\bigr)=(x_j-x_i)z',\qquad\text{for all }i,j \neq e,
  \]
  the partition \(\mathcal{P}_{z'}\) coarsens \(\mathcal{P}_z|_{E\setminus\{e\}}\).

  Let \(S_0\) be the block of \(\mathcal{P}_z\) containing \(e\). If \(S_0\neq\{e\}\), add \(e\) to the unique block of \(\mathcal{P}_{z'}\) containing \(S_0\setminus\{e\}\). If \(S_0=\{e\}\), add the singleton block \(\{e\}\), which contributes zero to \(q\). Either way, the lifted partition coarsens \(\mathcal{P}_z\). We now adjust its blocks to obtain \(\mathcal R\).

  Let \(R\in\mathcal{P}_{z'}\) and let \(T\) be its lift. Since \(R\subseteq T\subseteq R\cup\{e\}\), \cref{prop:os-block-flat} applied to \(z'\) gives
  \[
    \rk_\M(T)\leq\rk_{\M/e}(R)+1\leq p+1.
  \]
  If \(T\) is a block of \(\mathcal{P}_z\), we keep it. Since \(T\) is a flat of \(\M\), the contraction rank formula gives
  \[
    \rk_\M(T)-\rk_{\M/e}(R)=\mathbf 1_{e\in T}.
  \]

  Otherwise, \(T\) is a union of at least two blocks of \(\mathcal{P}_z\). By Step~1, there exists a coarsening \(\mathcal{Q}\) of \(\mathcal{P}_z|_T\) such that
  \[
    q_\M(\mathcal{Q})\leq \rk_\M(T)-2\leq\rk_{\M/e}(R)-1.
  \]
  We replace \(T\) by the blocks of \(\mathcal{Q}\).

  The resulting partition \(\mathcal R\) still coarsens \(\mathcal P_z\). Since at most one lift contains \(e\), summing the above bounds gives
  \[
    q_\M(\mathcal R)\leq q_{\M/e}(\mathcal P_{z'})+1\leq p.
  \]

  \emph{Step 3.} Let \(\mathcal P\) be any minimizer of \(q\) among the coarsenings of \(\mathcal P_z\). By Step~2, \(q(\mathcal P)\leq p\). If \(\mathcal P\neq\mathcal P_z\), some block \(T\) of \(\mathcal P\) contains at least two blocks of \(\mathcal P_z\). Since \(\rk_\M(T)-1\leq q(\mathcal P)\leq p\), Step~1 gives a coarsening of \(\mathcal P_z|_T\) with \(q\) at most \(\rk_\M(T)-2\). Replacing \(T\) by its blocks yields a coarsening of \(\mathcal P_z\) with strictly smaller \(q\), a contradiction. Thus \(\mathcal P_z\) is the unique minimizer and \(q(\mathcal P_z)\leq p\).
\end{proof}

\begin{proof}[Proof of \cref{thm:OS-partition}]
  Combine \cref{prop:os-block-flat} and \cref{prop:os-partition-bound}.
\end{proof}

\printbibliography

\end{document}